\documentclass[10pt]{article}
\usepackage{float}
\floatstyle{ruled}
\newfloat{algorithm}{htbp}{loa}
\floatname{algorithm}{Algorithm}
\floatstyle{plain}
\usepackage[a4paper,left=24mm,right=24mm,top=24mm,bottom=24mm,headheight=15pt]{geometry}
\usepackage{amsmath,amssymb,amsthm,booktabs,fancyhdr,xcolor,graphicx}
\definecolor{ink}{RGB}{19,47,67}
\definecolor{sea}{RGB}{1,95,96}
\definecolor{pale}{RGB}{184,202,214}
\definecolor{umber}{RGB}{151,74,0}
\usepackage[colorlinks=true,linkcolor=sea,citecolor=sea,urlcolor=sea]{hyperref}

\allowdisplaybreaks[2]
\newtheorem{thm}{Theorem}[section]
\newtheorem{lem}[thm]{Lemma}
\newtheorem{prop}[thm]{Proposition}
\newtheorem{cor}[thm]{Corollary}
\newtheorem{thmA}{Theorem}

\newtheorem{thmB}{Theorem}

\theoremstyle{definition}
\newtheorem{defn}{Definition}
\numberwithin{equation}{section}
\newcommand{\E}{\mathbb E}
\newcommand{\R}{\mathbb R}
\newcommand{\ind}{\mathbf 1}
\DeclareMathOperator{\Var}{Var}
\DeclareMathOperator{\Cov}{Cov}
\DeclareMathOperator{\supp}{supp}

\newcommand{\companionlabel}[2]{\expandafter\def\csname companion@#1\endcsname{#2}}
\newcommand{\extref}[1]{\ifcsname companion@#1\endcsname
  \csname companion@#1\endcsname
  \else\PackageWarning{companion}{Refresh the number for #1}??\fi}
\newcommand{\exteqref}[1]{\textup{(\extref{#1})}}

\usepackage{tikz}
\renewenvironment{abstract}
  {\begin{center}\begin{minipage}{0.86\textwidth}
   {\centering\large\bfseries\color{ink}Abstract\par}\vspace{9pt}%
   \fontsize{10.95}{14.25}\selectfont\hyphenpenalty=500\relax
   \parfillskip=0pt plus 0.5\linewidth\relax
   \noindent\ignorespaces}
  {\par\end{minipage}\end{center}}
\newcommand{\papertitle}{Optimal Transport, Signaling Structure and Global Bounds for Witsenhausen's Counterexample}
\title{\papertitle}
\newcommand{\paperbyline}[1]{%
  Thanin Quartz#1{\textdagger}, Ivan O. Shevchenko#1{\textdaggerdbl},
  Hans De Sterck#1{\S} and Jun Liu#1{\P}}
\newcommand{\omitmark}[1]{}
\newcommand{\paperauthors}{\paperbyline{\omitmark}}
\newcommand{\authoremail}[2]{%
  \textsuperscript{#1}\,\href{mailto:#2}{\texttt{#2}}}
\author{%
  \paperbyline{\textsuperscript}\\[2pt]
  {\small University of Waterloo, Department of Applied Mathematics}%
  \begingroup
    \footnotetext[0]{\small\mbox{%
      \authoremail{\textdagger}{tquartz@uwaterloo.ca},
      \authoremail{\textdaggerdbl}{i3shevch@uwaterloo.ca},
      \authoremail{\S}{hans.desterck@uwaterloo.ca},
      \authoremail{\P}{j.liu@uwaterloo.ca}}}%
  \endgroup
}
\date{}

\companionlabel{eq:distant-quadratic}{S1.5}
\companionlabel{eq:mean-gap}{S3.7}
\companionlabel{eq:mills-tests}{S1.3}
\companionlabel{eq:one-wall}{S1.4}
\companionlabel{eq:passing}{S3.4}
\companionlabel{eq:physical-odds}{S5.2}
\companionlabel{eq:site-binary}{S1.7}
\companionlabel{prop:balance}{S1.1}
\companionlabel{sup:arithmetic}{S3.2}
\companionlabel{sup:bellman}{S3}
\companionlabel{sup:binary}{S1.1}
\companionlabel{sup:coefficients}{S5.2}
\companionlabel{sup:costs}{S5}
\companionlabel{sup:curvature}{S5.5}
\companionlabel{sup:derivative}{S4.1}
\companionlabel{sup:gain}{S5.7}
\companionlabel{sup:gaps}{S1.2}
\companionlabel{sup:mass}{S4.3}
\companionlabel{sup:means}{S4.4}
\companionlabel{sup:nominal}{S5.3}
\companionlabel{sup:pairs}{S5.6}
\companionlabel{sup:paths}{S3.3}
\companionlabel{sup:policy}{S2}
\companionlabel{sup:refit}{S5.1}
\companionlabel{sup:slopes}{S4.2}
\companionlabel{sup:spacing}{S3.4}
\companionlabel{sup:terminal}{S5.4}
\companionlabel{sup:weighted}{S3.1}
\companionlabel{app:passage}{D}
\companionlabel{cor:retained-spacing}{E.1}
\companionlabel{cor:stop}{5.4}
\companionlabel{def:restricted-measures}{2}
\companionlabel{eq:bellman}{4.12}
\companionlabel{eq:bellman-terminal}{E.12}
\companionlabel{eq:binary-support}{E.6}
\companionlabel{eq:center-spacing}{6.3}
\companionlabel{eq:contact-envelope}{4.9}
\companionlabel{eq:cut-loss}{E.14}
\companionlabel{eq:damp}{C.2}
\companionlabel{eq:failed-step}{D.8}
\companionlabel{eq:initial-intervals}{4.14}
\companionlabel{eq:intermediate-action}{4.6}
\companionlabel{eq:localsite}{A.1}
\companionlabel{eq:major}{4.1}
\companionlabel{eq:mass-stop}{E.5}
\companionlabel{eq:one-sign}{D.4}
\companionlabel{eq:one-test}{4.4}
\companionlabel{eq:ortho}{2.1}
\companionlabel{eq:pair-matrix}{E.15}
\companionlabel{eq:pair-support}{4.3}
\companionlabel{eq:path-probability}{6.2}
\companionlabel{eq:pooled-band}{4.7}
\companionlabel{eq:posterior-derivative}{F.1}
\companionlabel{eq:posterior-shift}{E.1}
\companionlabel{eq:ray-credit}{E.7}
\companionlabel{eq:recon-33}{D.5}
\companionlabel{eq:risk-comparison}{4.5}
\companionlabel{eq:rounding-margin}{C.3}
\companionlabel{eq:rounding-moment}{C.1}
\companionlabel{eq:short-spacing-cost}{E.16}
\companionlabel{eq:site-mismatch}{E.4}
\companionlabel{eq:slow-loss}{D.1}
\companionlabel{eq:tail-overlap}{E.11}
\companionlabel{eq:two-mills}{D.3}
\companionlabel{eq:weight-transfer}{B.1}
\companionlabel{lem:binary-comparison}{4.4}
\companionlabel{lem:binary-end}{E.4}
\companionlabel{lem:cubic-minorant}{E.9}
\companionlabel{lem:cut-motion}{E.6}
\companionlabel{lem:forced-switch}{D.5}
\companionlabel{lem:gaussian-separation}{6.1}
\companionlabel{lem:pair-test}{E.10}
\companionlabel{lem:point-addition}{D.4}
\companionlabel{lem:project-binary}{4.2}
\companionlabel{lem:recognize}{D.7}
\companionlabel{lem:reference-continuation}{E.7}
\companionlabel{lem:refit}{E.2}
\companionlabel{lem:separation-test}{4.6}
\companionlabel{lem:slope-separated}{D.3}
\companionlabel{lem:switch-mass}{D.6}
\companionlabel{lem:tilted-tail}{D.2}
\companionlabel{lem:weight-change}{4.5}
\companionlabel{prop:contact-moments}{D.1}
\companionlabel{prop:retain}{D.8}
\companionlabel{prop:translation}{4.7}
\companionlabel{sec:accurate-actions}{6.2}
\companionlabel{sec:central-switches}{6.4}
\companionlabel{sec:contact-slopes}{D.1}
\companionlabel{sec:continuum}{4.3}
\companionlabel{sec:curvature}{4.2}
\companionlabel{sec:depart}{D.4}
\companionlabel{sec:even-kernel}{F.2}
\companionlabel{sec:final}{6.5}
\companionlabel{sec:graph-application}{C}
\companionlabel{sec:localization}{6.3}
\companionlabel{sec:means-cost}{E.1}
\companionlabel{sec:path-gap}{B}
\companionlabel{sec:risk-coefficients}{E.3}
\companionlabel{sec:risk-diagnostics}{4.1}
\companionlabel{sec:short}{D.2}
\companionlabel{sec:site-choices}{A}
\companionlabel{sec:stability}{E.7}
\companionlabel{sec:terminal-cost}{E.5}
\companionlabel{sec:three-cuts}{E.6}
\companionlabel{sec:upper}{6.1}
\companionlabel{thm:mistakes}{4.9}
\companionlabel{thm:neighbors}{2.1}
\companionlabel{thm:path-localization}{6.3}
\companionlabel{thm:single-switch}{6.5}
\companionlabel{thm:spacing-surplus}{E.11}

\hypersetup{pdftitle={\papertitle},pdfauthor={\paperauthors}}
\renewcommand{\sectionmark}[1]{}
\renewcommand{\subsectionmark}[1]{}
\begin{document}
\thispagestyle{plain}
\pdfbookmark[1]{Abstract}{abstract}
\vspace*{0.10\textheight}
\makeatletter
\begin{center}
{\LARGE\bfseries\color{ink}Optimal Transport, Signaling Structure and\\[3pt]
Global Bounds for Witsenhausen's Counterexample\par}
\vspace{13pt}
{\large\@author\par}
\@date
\end{center}
\makeatother
\vspace{22pt}

\begin{abstract}
In Witsenhausen's counterexample, one controller (the sender) moves
the state and the other (the receiver) estimates it from a noisy
observation. The receiver's estimation problem depends only on the
distribution of the state after the sender acts. While optimal
transport determines the minimum control cost for any prescribed
distribution, choosing the distribution itself is more difficult
because even a small change can alter the receiver's best estimate
at every observation. To study such changes, we develop a variational
framework based on a calculus for Gaussian mixtures. At its core
is a bilinear form that quantifies how perturbations in different
parts of the sender's policy interact when the receiver refits its
estimator. Combining this form with an exact transport identity, we
show that refitting cannot fully offset the second-order cost of
moving any finite set of thresholds at which an optimal sender's
action jumps. From the tradeoff between a single estimator's errors
at different actions, we derive lower bounds on the cost without
assuming symmetry or limiting the number of thresholds.
At Witsenhausen's original parameters $k=1/5$ and $\sigma=5$, we use
these bounds in a Bellman comparison to show that every optimal
sender has a version with gently rising steps separated by large
upward jumps near the origin. Comparing the costs on either side
of each jump then certifies a global lower bound of
$0.1669091$, placing the cost of an explicit policy within
$0.01\%$ of the minimum.
\end{abstract}
\clearpage
\thispagestyle{plain}
\pdfbookmark[1]{Contents}{contents}
\begingroup
\makeatletter
\c@tocdepth=2\relax
\hypersetup{linktoc=all,linkcolor=ink}
\setlength{\parskip}{0pt}
\renewcommand{\contentsname}{\textcolor{ink}{Contents}}
\renewcommand*{\l@section}[2]{%
  \addvspace{3.5pt}%
  {\fontsize{10}{11}\selectfont\bfseries\@dottedtocline{1}{0em}{1.8em}{#1}{#2}}}
\renewcommand*{\l@subsection}{\@dottedtocline{2}{1.8em}{2.6em}}
\renewcommand*{\@dotsep}{7}
\fontsize{9}{10.8}\selectfont
\color{pale!72!ink}
\tableofcontents
\makeatother
\endgroup

\vfill
\begingroup
\setlength{\parskip}{0pt}
\noindent{\color{pale}\rule{\linewidth}{0.5pt}}\par
\smallskip
\noindent{\normalsize\bfseries\color{ink}Supplementary material and proofs}\hfill
\href{https://github.com/UnicornMayo/witsenhausen-counterexample}%
{\small\texttt{github.com/UnicornMayo/witsenhausen-counterexample}}\par
\smallskip
\noindent
A separate computer-assisted argument in the repository sharpens
the lower bound in Theorem~\ref{thm:main}. Under its stated hypotheses,
the minimum cost exceeds $0.166922310095540647682618176$. Combined
with the more precise upper bound in Section~\extref{sup:policy} of the
supplement, this gives an absolute gap of less than $9.21\times10^{-26}$
between the explicit policy's cost and the minimum. The supplementary
PDF and the full Lean proof files will also be available there.
\par
\endgroup

\clearpage
\markright{Optimal transport and signaling structure}

\section{Introduction}\label{sec:intro}

In standard linear-quadratic-Gaussian (LQG) control, a single controller
with access to the full history of observations can minimize the expected
cost using a linear strategy. Witsenhausen~\cite{wit} showed in 1968
that this conclusion can fail when two controllers share the same
objective but act on different information. The first controller in
his two-stage counterexample can influence what the second observes
and can therefore convey information through its control action.
Neither controller can improve on the best pair of linear strategies
by changing its strategy alone, yet the two can lower the cost by
adopting nonlinear strategies together. For more than half a century,
researchers in decentralized control have sought to determine how
large this reduction in cost can be.

\subsection{Formulation and background}

\begin{defn}[Controllers, actions and costs]
The first controller, or \emph{sender}, observes the initial state
$X\sim N(0,\sigma^2)$ and chooses the controlled state $V$. We call
$V$ the sender's \emph{action} and $V-X$ the control input.
The second controller, or \emph{receiver}, estimates $V$ from
$Y=V+Z$, where $Z\sim N(0,1)$ is independent of $(X,V)$.
Keeping $V$ close to $X$ reduces the control effort but may make
$V$ harder to estimate. With $a=k^2>0$ weighting the control
effort and $g(Y)$ denoting the receiver's estimate, the two
controllers seek to minimize
\[
 J(V,g)=\E\big[a(V-X)^2+(V-g(Y))^2\big].
\]
We write $J_*=\inf_{V,g}J(V,g)$, where the infimum is over all
measurable policies of finite cost, including randomized choices
of $V$ given $X$. For a fixed sender policy, only the second term
depends on the receiver, and the conditional mean
$g_V(y)=\E[V\mid Y=y]$ minimizes it~\cite{wit,doob}.
We call this minimum mean-square error (MMSE) estimator the
\emph{fitted estimator}. Fitting the receiver to each sender gives
$J_*=\inf_V J(V)$, where $J(V)=J(V,g_V)$. For a deterministic
sender $V=f(X)$, we also write $J(f,g)$ and $J(f)$. In Witsenhausen's
original formulation~\cite{wit}, $U_1=V-X$ is the first control input,
$X_1=V=X+U_1$ is the controlled state and $U_2=g(Y)$ is the second
control, so a deterministic sender policy $V=f(X)$ corresponds to the
control law $u_1(x)=f(x)-x$.
\end{defn}

For Witsenhausen's original parameters $k=1/5$ and $\sigma=5$, the best
affine policies are linear and have cost $0.96$~\cite[Lemmas~11--12]{wit}.
Both controllers use the same gain $\alpha$, so $V=\alpha X$ and
$g(y)=\alpha y$, where $\alpha$ is either root of $\alpha(1-\alpha)=1/25$.
For each root, Gaussian regression gives
$g_V(y)=25\alpha^2 y/(1+25\alpha^2)=\alpha y$, so the receiver already
uses the conditional mean. With this receiver fixed, the expected
cost of choosing $s$ at state $x$ is $a(s-x)^2+(1-\alpha)^2s^2+\alpha^2$,
which is minimized at $s=\alpha x$.
Thus each controller is already a best response to the
other~\cite[Lemma~13]{wit}. To determine the largest possible
saving $0.96-J_*$, we must allow the receiver to adapt to changes
in the sender's policy.

\paragraph{Optimal transport and estimation.}
Two senders that induce the same distribution $\nu$ of $V$
give the receiver the same estimation problem. Since $Y=V+Z$
with independent noise, $\nu$ determines the joint distribution
of $(V,Y)$ and hence the minimum estimation error
$\mathcal R(\nu)=\E[(V-g_V(Y))^2]$. For fixed $\nu$, we therefore
need only minimize the control cost. If $P_X$ is the distribution
of $X$, the minimum of $\E[(V-X)^2]$ over joint distributions
with marginals $P_X$ and $\nu$ is the squared Wasserstein distance~$W_2^2(P_X,\nu)$. Minimizing the sum of the two costs over the
set $\mathcal P_2(\R)$ of distributions with finite second moment
gives the optimal transport formulation~\cite[(24)--(25) and Theorem~1]{wu}
\begin{equation}\label{eq:action-distribution}
 J_*=\min_{\nu\in\mathcal P_2(\R)}
 \big\{aW_2^2(P_X,\nu)+\mathcal R(\nu)\big\}.
\end{equation}

In one dimension the sender minimizes the control cost by matching
quantiles of equal rank~\cite{wu,dallaglio}. Let $G$ and $F_\nu$
be the distribution functions of $X$ and $V$, with quantile
functions $G^{-1}$ and $F_\nu^{-1}$. Since $X$ has a continuous
distribution, its rank $G(X)$ is uniform on $(0,1)$, so
$V=F_\nu^{-1}(G(X))$ has distribution $\nu$. The resulting
sender policy is nondecreasing.
For a mixture of two action distributions, choosing at random
between the corresponding nondecreasing policies incurs the weighted average
of their control costs. Matching quantiles for the mixture may cost
less. A receiver told which sender was chosen could attain the
weighted average of the two minimum errors by using the corresponding
fitted estimator. With only $Y$ available, it must use one estimator
for both senders, so its error is at least this large~\cite{guo,wv}.
Thus the control cost is convex under mixtures and the estimation
error is concave. The increase in estimation error can outweigh the
saving in control cost, making \eqref{eq:action-distribution} nonconvex.\footnote{For
$k=1/5$ and $\sigma=5$, mix the constant actions
$-1/2$ and $1/2$ in equal proportions. Matching quantiles gives
$V=\tfrac12\operatorname{sgn}(X)$, saving $a\E|X|<0.16$ relative
to the average control cost. Either constant alone is known exactly.
For the mixture, $\Var(V\mid Y=y)=1/(4\cosh^2(y/2))$, so the
estimation error is $\tfrac14 e^{-1/8}\E[1/\cosh(Z/2)]
\ge e^{-1/8}/(2\sqrt{5})>0.19$, using $\cosh t\le e^{t^2/2}$.}

\paragraph{Prior work.}
At Witsenhausen's original parameters, both searches for low-cost
policies~\cite{lee,karlsson,anneal,tseng,subra} and numerical solutions
of the person-by-person optimality equations~\cite{telsang} yield
sender policies with gently sloping steps separated by jumps.
As Figure~\ref{fig:policy} illustrates, the jumps help the receiver
distinguish successive steps despite the noise, while the slope lets
the sender keep $V$ closer to $X$ within each step. For sufficiently
large $\sigma$ and suitable $k$, there exist locally optimal
policies with nearly piecewise-linear steps~\cite{ajor}. As
$\sigma$ grows with $k=1/\sigma$, even quantizers that assign
a single value to each step can outperform the best affine policies
by an arbitrarily large factor~\cite{mitter}.
Increasing $k$ at fixed $\sigma$, however, makes changes to the state
more expensive, and a recent preprint~\cite{lu-li} identifies the
threshold in $k$ at which linear policies become optimal. Changing
the cost can also restore linear optimality, as in the related problem
that omits the cross term between $V-X$ and $g(Y)$~\cite{bansal}.

For $k=1/5$ and $\sigma=5$, policies with sloping steps achieve
costs near $0.16692$~\cite{anneal}, less than a fifth of the best linear cost.
A feasible policy gives an upper bound $J(V,g)$ on $J_*$, and
the gap $J(V,g)-J_*$ is the largest further saving the two
controllers can achieve. Iteratively updating the sender's
quantile function and the receiver's estimate can improve the upper
bound~\cite{mh}, but a small decrease in one iteration need not
mean that the gap is small. To approximate $J_*$ arbitrarily
closely, one can solve a sequence of finite problems by quantizing
both controllers' observations and actions~\cite{saldi} or restrict
$V$ in
\eqref{eq:action-distribution} to a growing number of values~\cite{wu,zhu-transport}.
For the latter approximation, explicit error bounds allow one to
enclose $J_*$ to any prescribed accuracy by enumerating
distributions on a finite grid~\cite{he}.

A lower bound $L\le J_*$ limits the possible improvement over
$(V,g)$ to $J(V,g)-L$.
Such bounds follow from rate-distortion and sphere-packing
arguments in finite dimensions~\cite{grover} and from information
embedding as the dimension tends to infinity~\cite{gws}.
For the scalar problem, Kulkarni and Coleman~\cite{kc} obtain a
convex relaxation by replacing the information constraints on the
two controllers with a data-processing inequality. Another way to
relax these constraints is to reveal part of $X$ to the receiver,
who can always ignore the extra information. Revealing $|X|$ leaves only the sign
unknown~\cite[Theorem~3]{wit} and gives a bound of about $0.021$
at the original parameters~\cite[Table~I]{mergen}. More generally, one can
decompose the law of $X$ into a mixture of two-point distributions
and reveal which one generated $X$~\cite[Theorem~4]{wu}. Revealing
$X$ modulo a fixed spacing leaves an infinite sequence of possible
states and gives the stronger bound $0.151612$~\cite[Theorem~1]{mergen}.
Such information lets the receiver fit a separate estimator to each
pair or sequence of states. A receiver observing only $Y$ must
use one estimator for all actions. Where two observation densities
overlap, an estimate close to one action may be far from the other.

\subsection{Main results}

We use this tradeoff between estimation errors to locate the
jumps of an optimal sender. Comparing the costs on the two sides
of each jump then gives a lower bound on $J_*$ that nearly matches
the cost of the policy in Figure~\ref{fig:policy}.

\begin{thmA}[Informal optimal value bounds]
For $k=1/5$ and $\sigma=5$, the minimum $J_*$ is attained.
The sender policy $f_0$ in Figure~\ref{fig:policy} and its fitted
estimator $g_{f_0}$ satisfy\label{thm:main}
\[
 0.1669091\le J_*\le J(f_0,g_{f_0})<0.166922310095540648 .
\]
Thus the cost of $(f_0,g_{f_0})$ is within $0.01\%$ of the minimum over
all measurable policies of finite cost.
\end{thmA}

The sender policy $f_0$ comes this close to the minimum even though it
differs from every optimal sender at almost every initial state
(Proposition~\ref{prop:rigidity} and Section~\ref{sec:final}).
How much of its shape is forced by optimality? The gently sloping
steps and large jumps seen in numerical searches turn out to be
necessary features of every optimal sender near the origin.

\begin{thmB}[Informal description of optimal senders]\label{thm:optimal-shape}
For $k=1/5$ and $\sigma=5$, every optimal sender has a nondecreasing
version with four or five consecutive steps near the origin.
On each step the sender's action increases with slope less than
$1/20$. Between successive steps it jumps upward by more than
six standard deviations of the observation noise.
\end{thmB}

We obtain these conclusions without assuming symmetry or prescribing
the number of jumps. Section~\ref{sec:central-switches} specifies
the central interval on which we count the steps, and
Section~\ref{sec:final} gives sharper bounds on their slopes and
the jumps between them.

\begingroup
\setlength{\textfloatsep}{6pt}
\setlength{\abovecaptionskip}{5pt}
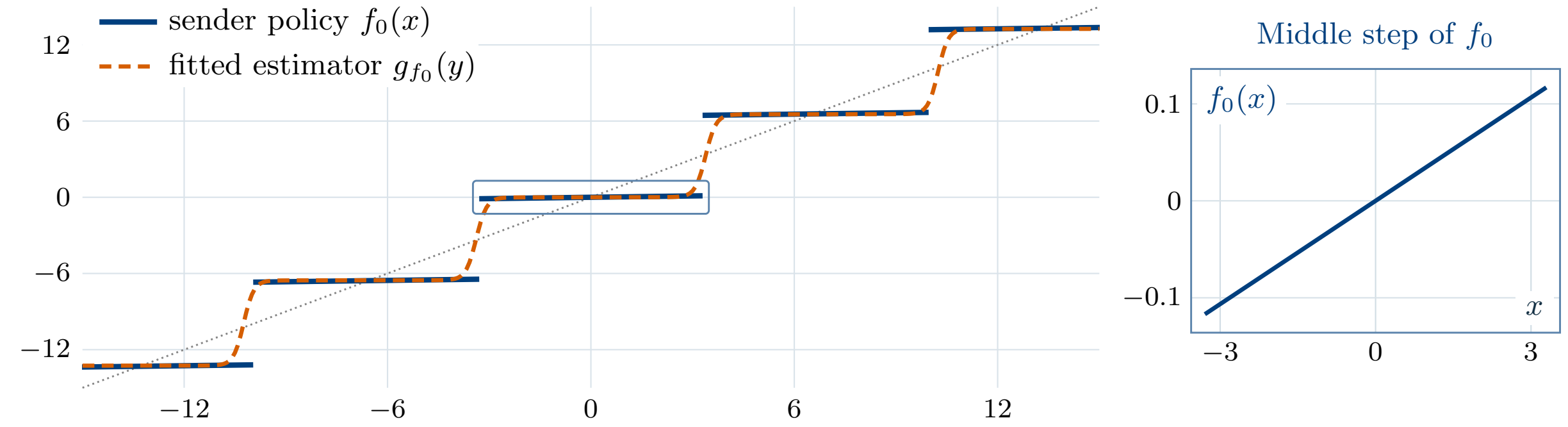
\begin{figure}[htbp]
\centering
\definecolor{senderblue}{RGB}{0,63,126}
\definecolor{estimateorange}{RGB}{213,94,0}
\begin{tikzpicture}[x=.350cm,y=.131cm]
\foreach \t in {-12,-6,0,6,12}{
 \draw[pale!52] (-15,\t)--(15,\t);
 \draw[pale!52] (\t,-15)--(\t,15);
 \node[below,font=\footnotesize] at (\t,-15) {$\t$};
 \node[left,font=\footnotesize] at (-15,\t) {$\t$};
}
\draw[black!48,line width=.55pt,densely dotted] (-15,-15)--(15,15);
\begin{scope}
\clip (-15,-15) rectangle (15,15);
\draw[senderblue,line width=1.58pt] plot coordinates {(-3.2946,-0.1170) (-2.9286,-0.1040) (-2.5625,-0.0910) (-2.1964,-0.0780) (-1.8303,-0.0650) (-1.4643,-0.0520) (-1.0982,-0.0390) (-0.7321,-0.0260) (-0.3661,-0.0130) (0.0000,0.0000) (0.3661,0.0130) (0.7321,0.0260) (1.0982,0.0390) (1.4643,0.0520) (1.8303,0.0650) (2.1964,0.0780) (2.5625,0.0910) (2.9286,0.1040) (3.2946,0.1170)};
\draw[senderblue,line width=1.58pt] plot coordinates {(3.2946,6.4516) (3.6651,6.4644) (4.0356,6.4773) (4.4061,6.4901) (4.7766,6.5030) (5.1471,6.5159) (5.5176,6.5289) (5.8881,6.5418) (6.2586,6.5548) (6.6291,6.5678) (6.9996,6.5808) (7.3701,6.5939) (7.7406,6.6069) (8.1111,6.6200) (8.4816,6.6331) (8.8521,6.6462) (9.2226,6.6593) (9.5931,6.6724) (9.9636,6.6856)};
\draw[senderblue,line width=1.58pt] plot coordinates {(-3.2946,-6.4516) (-3.6651,-6.4644) (-4.0356,-6.4773) (-4.4061,-6.4901) (-4.7766,-6.5030) (-5.1471,-6.5159) (-5.5176,-6.5289) (-5.8881,-6.5418) (-6.2586,-6.5548) (-6.6291,-6.5678) (-6.9996,-6.5808) (-7.3701,-6.5939) (-7.7406,-6.6069) (-8.1111,-6.6200) (-8.4816,-6.6331) (-8.8521,-6.6462) (-9.2226,-6.6593) (-9.5931,-6.6724) (-9.9636,-6.6856)};
\draw[senderblue,line width=1.58pt] plot coordinates {(9.9636,13.1955) (10.3474,13.2082) (10.7312,13.2210) (11.1151,13.2339) (11.4989,13.2467) (11.8827,13.2596) (12.2665,13.2726) (12.6503,13.2856) (13.0341,13.2986) (13.4180,13.3117) (13.8018,13.3248) (14.1856,13.3379) (14.5694,13.3511) (14.9532,13.3643) (15.3370,13.3775) (15.7209,13.3908) (16.1047,13.4041) (16.4885,13.4175) (16.8723,13.4309)};
\draw[senderblue,line width=1.58pt] plot coordinates {(-9.9636,-13.1955) (-10.3474,-13.2082) (-10.7312,-13.2210) (-11.1151,-13.2339) (-11.4989,-13.2467) (-11.8827,-13.2596) (-12.2665,-13.2726) (-12.6503,-13.2856) (-13.0341,-13.2986) (-13.4180,-13.3117) (-13.8018,-13.3248) (-14.1856,-13.3379) (-14.5694,-13.3511) (-14.9532,-13.3643) (-15.3370,-13.3775) (-15.7209,-13.3908) (-16.1047,-13.4041) (-16.4885,-13.4175) (-16.8723,-13.4309)};
\draw[estimateorange,line width=1.22pt,dash pattern=on 3.5pt off 2.15pt] plot coordinates {(-15.0000,-13.2594) (-14.9167,-13.2592) (-14.8333,-13.2590) (-14.7500,-13.2587) (-14.6667,-13.2585) (-14.5833,-13.2583) (-14.5000,-13.2580) (-14.4167,-13.2578) (-14.3333,-13.2576) (-14.2500,-13.2574) (-14.1667,-13.2571) (-14.0833,-13.2569) (-14.0000,-13.2567) (-13.9167,-13.2565) (-13.8333,-13.2563) (-13.7500,-13.2560) (-13.6667,-13.2558) (-13.5833,-13.2556) (-13.5000,-13.2554) (-13.4167,-13.2552) (-13.3333,-13.2550) (-13.2500,-13.2547) (-13.1667,-13.2545) (-13.0833,-13.2543) (-13.0000,-13.2541) (-12.9167,-13.2539) (-12.8333,-13.2537) (-12.7500,-13.2535) (-12.6667,-13.2533) (-12.5833,-13.2531) (-12.5000,-13.2529) (-12.4167,-13.2527) (-12.3333,-13.2525) (-12.2500,-13.2523) (-12.1667,-13.2521) (-12.0833,-13.2518) (-12.0000,-13.2516) (-11.9167,-13.2514) (-11.8333,-13.2511) (-11.7500,-13.2508) (-11.6667,-13.2504) (-11.5833,-13.2498) (-11.5000,-13.2490) (-11.4167,-13.2477) (-11.3333,-13.2456) (-11.2500,-13.2420) (-11.1667,-13.2359) (-11.0833,-13.2255) (-11.0000,-13.2074) (-10.9167,-13.1761) (-10.8333,-13.1224) (-10.7500,-13.0308) (-10.6667,-12.8767) (-10.5833,-12.6246) (-10.5000,-12.2292) (-10.4167,-11.6494) (-10.3333,-10.8776) (-10.2500,-9.9725) (-10.1667,-9.0566) (-10.0833,-8.2580) (-10.0000,-7.6472) (-9.9167,-7.2251) (-9.8333,-6.9535) (-9.7500,-6.7867) (-9.6667,-6.6870) (-9.5833,-6.6284) (-9.5000,-6.5943) (-9.4167,-6.5745) (-9.3333,-6.5629) (-9.2500,-6.5561) (-9.1667,-6.5521) (-9.0833,-6.5497) (-9.0000,-6.5481) (-8.9167,-6.5471) (-8.8333,-6.5464) (-8.7500,-6.5458) (-8.6667,-6.5454) (-8.5833,-6.5449) (-8.5000,-6.5446) (-8.4167,-6.5442) (-8.3333,-6.5439) (-8.2500,-6.5435) (-8.1667,-6.5432) (-8.0833,-6.5429) (-8.0000,-6.5425) (-7.9167,-6.5422) (-7.8333,-6.5419) (-7.7500,-6.5416) (-7.6667,-6.5412) (-7.5833,-6.5409) (-7.5000,-6.5406) (-7.4167,-6.5403) (-7.3333,-6.5400) (-7.2500,-6.5396) (-7.1667,-6.5393) (-7.0833,-6.5390) (-7.0000,-6.5387) (-6.9167,-6.5384) (-6.8333,-6.5381) (-6.7500,-6.5377) (-6.6667,-6.5374) (-6.5833,-6.5371) (-6.5000,-6.5368) (-6.4167,-6.5365) (-6.3333,-6.5362) (-6.2500,-6.5359) (-6.1667,-6.5356) (-6.0833,-6.5353) (-6.0000,-6.5350) (-5.9167,-6.5346) (-5.8333,-6.5343) (-5.7500,-6.5340) (-5.6667,-6.5337) (-5.5833,-6.5334) (-5.5000,-6.5331) (-5.4167,-6.5328) (-5.3333,-6.5325) (-5.2500,-6.5322) (-5.1667,-6.5319) (-5.0833,-6.5315) (-5.0000,-6.5312) (-4.9167,-6.5308) (-4.8333,-6.5302) (-4.7500,-6.5296) (-4.6667,-6.5286) (-4.5833,-6.5273) (-4.5000,-6.5251) (-4.4167,-6.5215) (-4.3333,-6.5156) (-4.2500,-6.5057) (-4.1667,-6.4889) (-4.0833,-6.4604) (-4.0000,-6.4121) (-3.9167,-6.3309) (-3.8333,-6.1961) (-3.7500,-5.9772) (-3.6667,-5.6351) (-3.5833,-5.1301) (-3.5000,-4.4453) (-3.4167,-3.6157) (-3.3333,-2.7382) (-3.2500,-1.9334) (-3.1667,-1.2863) (-3.0833,-0.8189) (-3.0000,-0.5067) (-2.9167,-0.3089) (-2.8333,-0.1878) (-2.7500,-0.1150) (-2.6667,-0.0718) (-2.5833,-0.0463) (-2.5000,-0.0312) (-2.4167,-0.0223) (-2.3333,-0.0169) (-2.2500,-0.0137) (-2.1667,-0.0116) (-2.0833,-0.0103) (-2.0000,-0.0094) (-1.9167,-0.0087) (-1.8333,-0.0081) (-1.7500,-0.0077) (-1.6667,-0.0072) (-1.5833,-0.0068) (-1.5000,-0.0065) (-1.4167,-0.0061) (-1.3333,-0.0057) (-1.2500,-0.0054) (-1.1667,-0.0050) (-1.0833,-0.0047) (-1.0000,-0.0043) (-0.9167,-0.0039) (-0.8333,-0.0036) (-0.7500,-0.0032) (-0.6667,-0.0029) (-0.5833,-0.0025) (-0.5000,-0.0021) (-0.4167,-0.0018) (-0.3333,-0.0014) (-0.2500,-0.0011) (-0.1667,-0.0007) (-0.0833,-0.0004) (0.0000,0.0000) (0.0833,0.0004) (0.1667,0.0007) (0.2500,0.0011) (0.3333,0.0014) (0.4167,0.0018) (0.5000,0.0021) (0.5833,0.0025) (0.6667,0.0029) (0.7500,0.0032) (0.8333,0.0036) (0.9167,0.0039) (1.0000,0.0043) (1.0833,0.0047) (1.1667,0.0050) (1.2500,0.0054) (1.3333,0.0057) (1.4167,0.0061) (1.5000,0.0065) (1.5833,0.0068) (1.6667,0.0072) (1.7500,0.0077) (1.8333,0.0081) (1.9167,0.0087) (2.0000,0.0094) (2.0833,0.0103) (2.1667,0.0116) (2.2500,0.0137) (2.3333,0.0169) (2.4167,0.0223) (2.5000,0.0312) (2.5833,0.0463) (2.6667,0.0718) (2.7500,0.1150) (2.8333,0.1878) (2.9167,0.3089) (3.0000,0.5067) (3.0833,0.8189) (3.1667,1.2863) (3.2500,1.9334) (3.3333,2.7382) (3.4167,3.6157) (3.5000,4.4453) (3.5833,5.1301) (3.6667,5.6351) (3.7500,5.9772) (3.8333,6.1961) (3.9167,6.3309) (4.0000,6.4121) (4.0833,6.4604) (4.1667,6.4889) (4.2500,6.5057) (4.3333,6.5156) (4.4167,6.5215) (4.5000,6.5251) (4.5833,6.5273) (4.6667,6.5286) (4.7500,6.5296) (4.8333,6.5302) (4.9167,6.5308) (5.0000,6.5312) (5.0833,6.5315) (5.1667,6.5319) (5.2500,6.5322) (5.3333,6.5325) (5.4167,6.5328) (5.5000,6.5331) (5.5833,6.5334) (5.6667,6.5337) (5.7500,6.5340) (5.8333,6.5343) (5.9167,6.5346) (6.0000,6.5350) (6.0833,6.5353) (6.1667,6.5356) (6.2500,6.5359) (6.3333,6.5362) (6.4167,6.5365) (6.5000,6.5368) (6.5833,6.5371) (6.6667,6.5374) (6.7500,6.5377) (6.8333,6.5381) (6.9167,6.5384) (7.0000,6.5387) (7.0833,6.5390) (7.1667,6.5393) (7.2500,6.5396) (7.3333,6.5400) (7.4167,6.5403) (7.5000,6.5406) (7.5833,6.5409) (7.6667,6.5412) (7.7500,6.5416) (7.8333,6.5419) (7.9167,6.5422) (8.0000,6.5425) (8.0833,6.5429) (8.1667,6.5432) (8.2500,6.5435) (8.3333,6.5439) (8.4167,6.5442) (8.5000,6.5446) (8.5833,6.5449) (8.6667,6.5454) (8.7500,6.5458) (8.8333,6.5464) (8.9167,6.5471) (9.0000,6.5481) (9.0833,6.5497) (9.1667,6.5521) (9.2500,6.5561) (9.3333,6.5629) (9.4167,6.5745) (9.5000,6.5943) (9.5833,6.6284) (9.6667,6.6870) (9.7500,6.7867) (9.8333,6.9535) (9.9167,7.2251) (10.0000,7.6472) (10.0833,8.2580) (10.1667,9.0566) (10.2500,9.9725) (10.3333,10.8776) (10.4167,11.6494) (10.5000,12.2292) (10.5833,12.6246) (10.6667,12.8767) (10.7500,13.0308) (10.8333,13.1224) (10.9167,13.1761) (11.0000,13.2074) (11.0833,13.2255) (11.1667,13.2359) (11.2500,13.2420) (11.3333,13.2456) (11.4167,13.2477) (11.5000,13.2490) (11.5833,13.2498) (11.6667,13.2504) (11.7500,13.2508) (11.8333,13.2511) (11.9167,13.2514) (12.0000,13.2516) (12.0833,13.2518) (12.1667,13.2521) (12.2500,13.2523) (12.3333,13.2525) (12.4167,13.2527) (12.5000,13.2529) (12.5833,13.2531) (12.6667,13.2533) (12.7500,13.2535) (12.8333,13.2537) (12.9167,13.2539) (13.0000,13.2541) (13.0833,13.2543) (13.1667,13.2545) (13.2500,13.2547) (13.3333,13.2550) (13.4167,13.2552) (13.5000,13.2554) (13.5833,13.2556) (13.6667,13.2558) (13.7500,13.2560) (13.8333,13.2563) (13.9167,13.2565) (14.0000,13.2567) (14.0833,13.2569) (14.1667,13.2571) (14.2500,13.2574) (14.3333,13.2576) (14.4167,13.2578) (14.5000,13.2580) (14.5833,13.2583) (14.6667,13.2585) (14.7500,13.2587) (14.8333,13.2590) (14.9167,13.2592) (15.0000,13.2594)};
\end{scope}
\fill[white] (-15,8.7) rectangle (-3.33,15.4);
\draw[senderblue,line width=1.58pt] (-14.5,13.8)--(-12.8,13.8);
\node[right,font=\small] at (-12.8,13.8) {sender policy $f_0(x)$};
\draw[estimateorange,line width=1.22pt,dash pattern=on 3.5pt off 2.15pt] (-14.5,10.3)--(-12.8,10.3);
\node[right,font=\small] at (-12.8,10.3) {fitted estimator $g_{f_0}(y)$};
\draw[senderblue!64,line width=.55pt,rounded corners=1pt] (-3.48,-1.3) rectangle (3.48,1.3);
\begin{scope}[shift={(23.15,-.28)},x=.535cm,y=10.0cm]
\node[font=\small,text=senderblue] at (0,.17) {Middle step of $f_0$};
\foreach \i in {-3,0,3}{
 \draw[pale!65,thin] (\i,-.136)--(\i,.136);
 \node[below,inner sep=2.8pt,font=\footnotesize] at (\i,-.136) {$\i$};
}
\foreach \j in {-0.1,0,0.1}{
 \draw[pale!55,thin] (-3.56,\j)--(3.56,\j);
 \node[left,inner sep=2.6pt,font=\footnotesize] at (-3.56,\j) {$\j$};
}
\draw[senderblue!64,line width=.55pt] (-3.56,-.136) rectangle (3.56,.136);
\draw[senderblue,line width=1.26pt,line join=round] plot coordinates {
(-3.2946246,-0.11695854) (-3.1115899,-0.11046930) (-2.9285552,-0.10397862)
(-2.7455205,-0.09748658) (-2.5624858,-0.09099326) (-2.3794511,-0.08449875)
(-2.1964164,-0.07800313) (-2.0133817,-0.07150648) (-1.8303470,-0.06500890)
(-1.6473123,-0.05851046) (-1.4642776,-0.05201124) (-1.2812429,-0.04551134)
(-1.0982082,-0.03901084) (-0.9151735,-0.03250982) (-0.7321388,-0.02600837)
(-0.5491041,-0.01950658) (-0.3660694,-0.01300453) (-0.1830347,-0.00650231)
(0.0000000,0.00000000) (0.1830347,0.00650231) (0.3660694,0.01300453)
(0.5491041,0.01950658) (0.7321388,0.02600837) (0.9151735,0.03250982)
(1.0982082,0.03901084) (1.2812429,0.04551134) (1.4642776,0.05201124)
(1.6473123,0.05851046) (1.8303470,0.06500890) (2.0133817,0.07150648)
(2.1964164,0.07800313) (2.3794511,0.08449875) (2.5624858,0.09099326)
(2.7455205,0.09748658) (2.9285552,0.10397862) (3.1115899,0.11046930)
(3.2946246,0.11695854)
};
\node[font=\small,anchor=north west,inner sep=2.5pt,fill=white,text=senderblue] at (-3.45,.129) {$f_0(x)$};
\node[font=\small,anchor=south east,inner sep=3pt,fill=white,text=ink] at (3.45,-.129) {$x$};
\end{scope}
\end{tikzpicture}
\caption{Central portions of the sender policy $f_0$ and its fitted
estimator $g_{f_0}$ used for the upper bound in Section~\ref{sec:upper}.
The policy $f_0$ has nineteen polynomial pieces and two affine tails.
The horizontal axis gives the state $x$ or the observation $y$. The dotted line
is the identity. The inset magnifies the middle step of $f_0$, whose average
slope on $[-3,3]$ is about $0.0355$.}
\label{fig:policy}
\end{figure}

\subsection{Overview of the proof}
\setlength{\parskip}{0pt}
\setlength{\abovedisplayskip}{6pt plus 2pt minus 4pt}
\setlength{\belowdisplayskip}{6pt plus 2pt minus 4pt}

We call a threshold at which a nondecreasing sender policy jumps a \emph{switch}
and its restriction to a maximal open interval of continuity, corresponding to
one sloping step of Theorem~\ref{thm:optimal-shape}, a \emph{branch}. To isolate
the effect of moving one switch, consider two fixed actions $\ell<h$.
For $0<t<1$, let the sender choose $\ell$ below $x_t=G^{-1}(t)$ and
$h$ above it. Write $\nu_t=t\delta_\ell+(1-t)\delta_h$ for the action
distribution, $p_t$ for the observation density and $g_t$ for the
fitted estimator. For a continuous positive initial-state density
$\gamma$, we have
\begin{equation}\label{eq:binary-curvature-intro}
 \frac12\frac{d^2}{dt^2}\big[aW_2^2(P_X,\nu_t)+\mathcal R(\nu_t)\big]
 =\underbrace{\frac{a(h-\ell)}{\gamma(x_t)}}_{\text{transport curvature}}
 -\underbrace{\int_{\R} p_t(y)\big(\partial_t g_t(y)\big)^2\,dy}
              _{\text{second-order cost reduction from refitting}} .
\end{equation}
Where the density is low, the switch must move farther to transfer
the same mass. For a piecewise constant sender, the transport
curvatures add over switches, but the effects on the fitted
estimate can reinforce or offset one another. On sloping branches, matching equal ranks in
the full distribution as in McCann's Wasserstein interpolation~\cite{mccann}
can pair actions across a jump. Matching ranks \emph{within each
branch} lets us move the switches without changing the conditional
distribution of actions on any branch.

\paragraph{Locating the switches.}
The calculation above starts with a given switch. To locate the
switches of an optimal sender, we examine the risk
$e_g(s)=\E[(s-g(s+Z))^2]$ of its fitted estimator $g$ at action $s$.
We select one \emph{test action} from each maximal interval on which
the risk is at most a fixed threshold. The sender need not use these
actions. When we project an estimate onto each gap between test
actions, only the left projection can underestimate a shared endpoint
and only the right can overestimate it. Thus the pairwise error
bounds add without counting any error twice. Fixing a consecutive
pair lets us minimize the cost bound independently on either side
by a Bellman recursion. If the minimum exceeds the cost of the
policy in Figure~\ref{fig:policy}, we can exclude the pair. The
remaining spacings imply that near zero the sender jumps directly
from one interval of low risk to the next.

\paragraph{Bounding the branch costs.}
If the sender shifts every action by the same amount, the receiver
can preserve its error by subtracting the shift from its observation
and adding it back to its estimate. The control cost still depends
on the shift, so we fix the mean action $b$ on one branch and choose
a reference policy with that mean. Minimizing quadratic lower bounds
on the cost of changing the actions and moving the switches gives
a bound $L(b)$ for each $b$. Thus $J_*\ge\inf_b L(b)$
(Theorem~\ref{thm:scalar}).

Since the number of branches is unknown, we make this comparison
locally on the two branches adjoining each switch
(Proposition~\ref{prop:local}). We replace the actions on each
branch by their conditional mean and fit one estimator to the two
means. The saving from refitting to the actual actions is at most
a weighted sum of the fourth powers of the standard deviations
within the two branches. After accounting for both tails, we drop the
nonnegative excess cost at each interior switch. If two successive
means were too close, restoring that term alone would raise the
lower bound above the feasible cost. The resulting spacing
restrictions let us retain a positive contribution from three
consecutive pairs, giving the lower bound in Theorem~\ref{thm:main}.

At Witsenhausen's original parameters, the analysis reduces the
remaining comparisons to explicit inequalities. We use rigorous
interval and integer arithmetic to bound the cost of the feasible
policy, compute the Bellman minima and verify the inequalities
for adjacent branches. The separate supplement, cited by numbers
beginning with S, gives the policy coefficients and the calculations.
A single program reproduces the numerical checks in the order of
the supplement.

\endgroup
\subsection{Main contributions}

\begin{enumerate}
\item \textbf{Gaussian mixture calculus.}
When the sender changes its actions on two disjoint sets of states,
the changes in control cost add. To see how refitting the estimator
couples the two changes, let $\dot g_1,\dot g_2$ be the first
variations of the estimate under each change separately.
Our calculus gives the cross term in the second-order saving as
twice the bilinear form $\E[\dot g_1(Y)\dot g_2(Y)]$
(Sections~\ref{sec:variations}--\ref{sec:calculus}).

\item \textbf{Stability of switches.}
Even when the effects of shifting several switches reinforce one
another, refitting
cannot fully offset their second-order cost. We prove this for any
finite set of switches of an optimal sender by comparing the bilinear
form with the transport curvature (Theorems~\ref{thm:carry}
and~\ref{thm:strict}, cf.~\cite[\S3.6]{zhu-transport} for Gaussian action laws).
If we shift the central switches of Theorem~\ref{thm:optimal-shape},
one round of best responses reduces a weighted sum of squared
rank shifts to leading order (Corollary~\ref{cor:switch-response}).

\item \textbf{Locating the switches.}
Estimating one action accurately limits how well the receiver can
estimate nearby actions. We characterize the resulting constraints
on risks and their derivatives (Theorem~\ref{thm:gaussian-tests}).
A single Bellman calculation rules out any pair of consecutive
test actions for which the lower bound exceeds the cost of a feasible
policy (Theorem~\ref{thm:path}). Beyond a switch we bound the cost
without knowing where or even whether the sender switches again
(Theorem~\ref{thm:continuation}).

\item \textbf{How the branches fit together.}
Knowing an optimal sender on any set of positive probability
determines it almost surely (Proposition~\ref{prop:rigidity}).
Even without knowing a single branch exactly, we can predict
the spacing of successive mean actions from their midpoint.
Our predictor is even and strictly convex, so it assigns wider
spacings farther from the origin. For the branches used to prove
Theorem~\ref{thm:main}, the spacings exceed $6.4$ and the weighted
root-mean-square prediction error is below $0.04$
(Theorem~\ref{thm:spacing-surplus} and Corollary~\ref{cor:mid-law}).
\end{enumerate}

\section{How the cost varies with the sender's policy}\label{sec:model}

If the sender alters its actions only for states $X>b$, the control cost on $X\le b$ stays unchanged. Because Gaussian noise can produce the same observation $Y$ from actions on either side of $b$, the receiver's fitted estimator must depend on both sets of actions. Refitting the receiver
therefore changes the estimation error even on $X\le b$, so we cannot optimize the sender's policy on $X\le b$ and $X>b$ independently. We first quantify this coupling through an overlap penalty for using a single estimator on two regions, and then introduce the core tools of our Gaussian mixture calculus, computing the first and second variations of the cost and expressing risk derivatives and the cost reduction from refitting the estimator through the posterior distribution given $Y$.

\subsection{The cost of using a common estimator}

To measure the cost of using one estimator, fix the sender and
compare two receivers. Both observe $Y$, but one also learns
whether $X$ belongs to a measurable set $I$, such as $(-\infty,b]$.
When $I$ is a state interval, we call $I$ together with the actions
chosen there a \emph{group}, in the statistical sense of a
subpopulation of state--action pairs forming one component of the
observation mixture, represented formally by the restricted joint
measure $P_I$ below. We allow any $a>0$ and any law $P_X$ with finite
second moment. Write $G$ for the distribution function of $X$ and
$\gamma$ for its density when it exists. We assume that the density
$\kappa_s(y)$ of $Y$ given $(X,V)=(x,s)$ depends on $(x,s)$ only
through $s$.

\begin{defn}[Cost on a set of states]\label{def:restricted-measures}
To add costs on disjoint sets for a fixed estimator, we keep the
original weights. The \emph{restricted joint measure}
$P_I(A)=\Pr((X,V)\in A,\,X\in I)$ on Borel sets $A\subseteq\R^2$
has mass $\Pr(X\in I)$. More generally, let $P$ be a finite
measure on state--action pairs $(x,s)$ with finite second moments.
For a measurable estimator $g$, define the risk at $s$ and the cost under $P$ by
\[
 e_g(s)=\int (s-g(y))^2 \kappa_s(y)\,dy
 \quad\text{and}\quad
 J_g(P)=\int \big[a(s-x)^2+e_g(s)\big]\,dP(x,s).
\]
The observation density $p_P(y)=\int \kappa_s(y)\,dP(x,s)$ has mass
$P(\R^2)$. For almost every $y$ with $p_P(y)>0$, the fitted estimator is the
conditional mean $g_P(y)=p_P(y)^{-1}\int s\,\kappa_s(y)\,dP(x,s)$.
We set $g_P(y)=0$ where $p_P(y)=0$. Write \mbox{$J(P)=J_{g_P}(P)$}
for the minimum cost under $P$. For $V=f(X)$, we write
$J_I(f)=J(P_I)$ for the cost with the receiver fitted on $I$
alone.
\end{defn}

For any $g$ of finite cost, expand $(V-g(Y))^2$ about $g_P(Y)$.
The cross term has conditional mean zero given $Y$, so
\begin{equation}\label{eq:ortho}
 J_g(P)=J(P)+\int p_P(g-g_P)^2\,dy .
\end{equation}
Now take $P=P_I$ and $Q=P_{I^c}$. A receiver told whether
$X\in I$ can choose between $g_P$ and $g_Q$, attaining
$J(P)+J(Q)$. To find the least cost attainable from $Y$ alone,
we minimize $J_g(P)+J_g(Q)$ over a single estimator $g$. By \eqref{eq:ortho},
the best estimate at each $y$ with $p_P+p_Q>0$ is the weighted
mean $(p_Pg_P+p_Qg_Q)/(p_P+p_Q)$. Substitution gives
\begin{equation}\label{eq:parallel}
 J(P+Q)=J(P)+J(Q)+B(P,Q),\quad\text{where}\quad
 B(P,Q)=\int\frac{p_Pp_Q}{p_P+p_Q}(g_P-g_Q)^2\,dy .
\end{equation}
We set the integrand to zero where $p_P+p_Q=0$. Only observations
for which both densities are positive and the estimates differ
contribute to the \emph{overlap penalty} $B(P,Q)$. The identity
holds for any two finite measures with finite second moments.

Suppose $P+Q$ minimizes $J$ among joint laws with state marginal
$P_X$. Changing the sender's policy only outside $I$ replaces
$Q$ by a measure $Q'$ with the same state marginal as $Q$.
Applying \eqref{eq:parallel} to the optimality inequality
$J(P+Q)\le J(P+Q')$ and cancelling $J(P)$ gives
\begin{equation}\label{eq:intervene}
 J(Q)+B(P,Q)\le J(Q')+B(P,Q').
\end{equation}
For example, assigning a constant action outside $I$ makes the
estimation term in $J(Q')$ zero. The receiver may still incur
the extra cost $B(P,Q')$ because it does not observe whether
$X\in I$.
To bound the cost without specifying the actions outside $I$,
we apply \eqref{eq:ortho} on $I$ alone. For any $g$ of finite
cost,
\[
 J_g(P+Q)=J(P)+\int p_P(g-g_P)^2\,dy+J_g(Q)\ge J(P).
\]
The integral measures the excess error on $I$ from using $g$
in place of $g_P$. For a bounded interval $I$,
Theorem~\ref{thm:continuation} uses this excess to bound the
estimation error that $g$ must incur in the tails.

\paragraph{Optimal transport and existence of a minimizer.}
We return to standard Gaussian noise with density $\phi$ and
distribution function $\Phi$, and write $\bar\Phi=1-\Phi$.
Since $\kappa_s(y)=\phi(y-s)$, $p_P$ and $g_P$ depend on $P$
only through its action marginal $\mu(D)=P(\R\times D)$.
For $\mu\ne0$ we write $p_P=p_\mu$ for the observation density,
$q_\mu$ for the first-moment density, and $g_P=g_\mu$ for the
fitted estimator, where
\[
 p_\mu(y)=\int\phi(y-s)\,d\mu(s),\quad
 q_\mu(y)=\int s\phi(y-s)\,d\mu(s),\quad
 g_\mu(y)=q_\mu(y)/p_\mu(y).
\]
Here $p_\mu(y)>0$ for every $y$. Set $e_\mu=e_{g_\mu}$ and
$\mathcal R(\mu)=\int e_\mu\,d\mu$, with $\mathcal R(0)=0$.
The control costs cancel in \eqref{eq:parallel}. Writing $\nu$ for
the action marginal of $Q$, we obtain
\mbox{$B(P,Q)=B(\mu,\nu)=\mathcal R(\mu+\nu)-\mathcal R(\mu)-\mathcal R(\nu)$}.
For probability laws $\mu,\nu$ and $0<\theta<1$, the penalty
$B(\theta\mu,(1-\theta)\nu)$ is the gap in the concavity inequality
for the MMSE~\cite{guo,wv}, since $\mathcal R(c\mu)=c\mathcal R(\mu)$
for $c>0$.

To show that a minimizer as in \eqref{eq:intervene} exists, take
a minimizing sequence of joint laws with state marginal $P_X$.
Since $a>0$ and $V^2\le 2X^2+2(V-X)^2$, their second moments
are uniformly bounded. A subsequence therefore converges weakly to
a law $P$ with the same state marginal. The control cost is
lower semicontinuous because its integrand is continuous and
nonnegative. For the estimation cost, write
\[
 \mathcal R(\mu)=\int_{\R}
 \left(\int s^2\phi(y-s)\,d\mu(s)-q_\mu(y)^2/p_\mu(y)\right)dy .
\]
The integrand is $p_\mu(y)$ times the conditional variance of
$V$ given $Y=y$. It converges pointwise as the action marginals
converge weakly, since $s^j\phi(y-s)$ is bounded and continuous
in $s$ for $j=0,1,2$. Fatou's lemma now gives lower
semicontinuity of $\mathcal R$. Thus $P$ minimizes $J$ and its
action marginal attains the minimum in \eqref{eq:action-distribution}.

Prescribing $P_X$ and $\mu$ fixes $\E[X^2]$ and $\E[V^2]$,
so minimizing the control cost amounts to maximizing $\E[XV]$. For bounded nonnegative variables,
$\E[XV]$ is the integral of $\Pr(X>x,V>s)$ over $x,s\ge0$.
Matching quantiles maximizes each of these probabilities. Indeed,
let $U$ be uniform on $(0,1)$ and take $X=G^{-1}(U)$ and
$V=F_\mu^{-1}(U)$. The events $X>x$ and $V>s$ are then
nested, so $\Pr(X>x,V>s)=\min\{\Pr(X>x),\Pr(V>s)\}$.
Adding constants to bounded variables changes $\E[XV]$ by an
amount fixed by the marginals. Truncation to $[-n,n]$ and
convergence in $L^2$ extend the result to all distributions with
finite second moments. For continuous $G$ and a minimizing
$\mu$, taking $U=G(X)$ gives a nondecreasing optimal sender policy.

\subsection{Moving actions and transferring mass}\label{sec:variations}

Suppose the sender chooses $\ell$ for $X\le b$ and $h>\ell$ for
$X>b$. Increasing $b$ transfers probability from $h$ to $\ell$,
while moving the actions farther apart with $b$ fixed leaves
their probabilities unchanged. Either change can affect the best
estimate at every observation. Let $\mu$ and $\nu$ be the original and
new action measures and set $\lambda=\nu-\mu$. We allow any two
nonzero finite positive measures with finite second moments.
If the receiver keeps $g_\mu$, the estimation cost changes by
$\int e_\mu\,d\lambda$. By \eqref{eq:ortho}, replacing $g_\mu$ by
$g_\nu$ then saves $\int p_\nu(g_\nu-g_\mu)^2\,dy$. To express this
saving in terms of $\lambda$, introduce the residual kernel $K_s$ and set
\[
 K_s(y)=(s-g_\mu(y))\phi(y-s)
 \quad\text{and}\quad U_\lambda(y)=\int K_s(y)\,d\lambda(s).
\]
Since $\int K_s\,d\mu(s)=q_\mu-p_\mu g_\mu=0$, we have
$U_\lambda=q_\nu-p_\nu g_\mu$. Thus
\begin{equation}\label{eq:signed-change}
 g_\nu-g_\mu=\frac{U_\lambda}{p_\nu}
 \quad\text{and}\quad
 \mathcal R(\nu)-\mathcal R(\mu)=
 \int e_\mu\,d\lambda-\int\frac{U_\lambda^2}{p_\nu}\,dy .
\end{equation}
Since we add the contributions to $U_\lambda(y)$ before squaring,
changes in different groups can reinforce or offset one another.
To see that both integrals are finite, choose $R>0$ with
$\mu([-R,R])>0$. Integrating over $[-R,R]$ gives
\mbox{$p_\mu(y)\ge c\exp(-(|y|+R)^2/2)$} for some $c>0$.
For $|s|>4(|y|+R)$, \mbox{$|y-s|\ge3|s|/4$} and hence
\mbox{$\phi(y-s)/p_\mu(y)\le C e^{-s^2/4}$}. Splitting the integral for
$g_\mu(y)$ at $|s|=4(|y|+R)$ gives
\mbox{$|g_\mu(y)|\le4(|y|+R)+C'$}, so $g_\mu$ has finite estimation
cost under $\nu$.

\paragraph{First and second variations.}
To vary finitely many atoms of the action measure, write
$\mu_u=\mu_{\mathrm{fixed}}+\sum_{i=1}^n m_i(u)\delta_{s_i(u)}$,
where $\delta_s$ is unit mass at $s$ and the positive masses $m_i(u)$
and locations $s_i(u)$ vary smoothly near $u=0$. Put $\mu=\mu_0$,
$m_i=m_i(0)$, $s_i=s_i(0)$ and $p=p_\mu$, $g=g_\mu$, $e=e_\mu$.
Dots denote derivatives at $u=0$ and primes denote derivatives in
$s$ with $g$ fixed. With $U(u)=U_{\mu_u-\mu}$, \eqref{eq:signed-change}
gives the first variation of the estimate,
\[
 p\left.\frac{d}{du}g_{\mu_u}\right|_{u=0}
 =\dot U=\sum_i(\dot m_i K_{s_i}+m_i\dot s_i K'_{s_i}).
\]
Since $U(0)=0$, the saving $\int U(u)^2/p_{\mu_u}\,dy$ has zero
first derivative at zero. Its second derivative there is
$2\int\dot U^2/p\,dy$ since every term involving a derivative of
the denominator contains $U(0)$. With the weighted observation space
$\mathcal H=L^2(\R,dy/p(y))$,
subtracting the saving from the cost $\int e\,d\mu_u$ with $g$ fixed gives
\begin{align}
 \left.\frac{d}{du}\mathcal R(\mu_u)\right|_{u=0}
 &=\sum_i\big[\dot m_i e(s_i)+m_i e'(s_i)\dot s_i\big],
 \label{eq:two-variations}\\
 \left.\frac{d^2}{du^2}\mathcal R(\mu_u)\right|_{u=0}
 &=\sum_i\big[\ddot m_i e(s_i)
       +(2\dot m_i\dot s_i+m_i\ddot s_i)e'(s_i)
       +m_i e''(s_i)\dot s_i^2\big]\notag\\
 &\quad -2\|\dot U\|_{\mathcal H}^2 .
 \label{eq:atoms-second}
\end{align}
For two simultaneous perturbations, the first variations $\dot g_1$
and $\dot g_2$ of the estimate add. The coefficient of $u^2$ in the
saving is then $\int p(\dot g_1+\dot g_2)^2\,dy$, with cross term
$2\int p\dot g_1\dot g_2\,dy$.

For small $|u|$ the measures $\mu_u$ put uniformly positive mass
on a common bounded interval. By the density bound above, for
$s$ in a compact subset of $\mathbb C$ the functions
$|\partial_s^j K_s(y)|^2/p_{\mu_u}(y)$ are bounded by a polynomial
in $|y|$ times $\exp(-y^2/2+C|y|)$ for $j=0,1,2$.
Since $K_s(y)$ is entire in $s$ for each $y$, the bound on compact
sets also shows that $s\mapsto K_s$ is real analytic as a map into
$\mathcal H$.
The ratios $|\partial_u^j p_{\mu_u}|/p_{\mu_u}$ for $j=1,2$
grow at most polynomially in $|y|$ since
$m_i(u)\phi(y-s_i(u))\le p_{\mu_u}(y)$. These bounds and the
linear growth of $g$ justify both differentiations under the integral.

For the two fixed actions $\ell<h$ in \eqref{eq:binary-curvature-intro},
write $\nu_t=t\delta_\ell+(1-t)\delta_h$, $p_t=p_{\nu_t}$ and
$g_t=g_{\nu_t}$ for $0<t<1$. At $\mu=\nu_t$, transferring mass
from $h$ to $\ell$ gives $d\mathcal R(\nu_t)/dt=e(\ell)-e(h)$.
Thus moving a switch at $b$ with $t=G(b)$ changes the estimation
cost at rate $\gamma(b)[e(\ell)-e(h)]$ when $\gamma$ is continuous.
Since the masses vary linearly in $t$,
only the refitting term remains in \eqref{eq:atoms-second}.
By \eqref{eq:signed-change}, $p_t\partial_t g_t=K_\ell-K_h$,
so the second derivative is $-2\int p_t(\partial_t g_t)^2\,dy$.
For a continuous positive density $\gamma$, the switch $x_t=G^{-1}(t)$
moves at rate $1/\gamma(x_t)$. The transport cost has derivative
$a[(x_t-\ell)^2-(x_t-h)^2]$ and second derivative
$2a(h-\ell)/\gamma(x_t)$. Adding the two second derivatives gives
\eqref{eq:binary-curvature-intro} after division by two.
For a piecewise constant sender, regard the total cost as a function
of the actions and switch locations. At an interior stationary point,
the derivative in \eqref{eq:two-variations} cancels the corresponding
derivative of the control cost~\cite[Proposition~4.9]{zhu-transport}.

\paragraph{One estimator for several groups.}
The risks in \eqref{eq:two-variations} depend on the estimator
fitted to all actions. To bound the estimation cost from below, we
fit each group separately and add the overlap penalty from
\eqref{eq:parallel} for each adjacent pair. Each interior group belongs to two pairs,
so we must show that adding the penalties does not count the
same error twice. Let $\mu_i$ be the action measure of group $i$,
with mass $m_i>0$ and finite second moment, for $1\le i\le n$.
Suppose the groups have \emph{ordered supports},
meaning $\sup\supp\mu_i\le\inf\supp\mu_{i+1}$ for $i<n$.
This holds for consecutive intervals under a nondecreasing policy.
At observation $y$, write $p_i=p_{\mu_i}(y)$ and $g_i=g_{\mu_i}(y)$.
Each $g_i$ is a weighted mean of actions in group $i$, so
$g_1\le\cdots\le g_n$. By \eqref{eq:ortho}, replacing the separate
estimators by a common estimator $g$ increases the cost by the
integral of $\sum_i p_i(g_i-h)^2$ over $y$, where $h=g(y)$.
Mergen, Varma and Munif~\cite[Lemma~2]{mergen} bound this sum
from below using the total weight on each side of every gap
$g_{i+1}-g_i$. We decompose the minimum over $h$ into nonnegative
terms, one for each interval of indices $i,\ldots,j$ with $i<j$.

\begin{thm}[Cost of a common estimate for ordered targets]\label{thm:neighbors}
For targets $g_1\le\cdots\le g_n$ in $\R$ and weights $p_i\ge0$, let
$\mathcal R_{i:j}=\min_{h\in\R}\sum_{r=i}^j p_r(g_r-h)^2$,
with $\mathcal R_{i:j}=0$ for $i>j$. For $1\le i<j\le n$, define
\[
 \Gamma_{ij}=(\mathcal R_{i:j}-\mathcal R_{i:j-1})
             -(\mathcal R_{i+1:j}-\mathcal R_{i+1:j-1}).
\]
The minimum for all $n$ targets is
$\mathcal R_{1:n}=\sum_{i<j}\Gamma_{ij}$, and each term satisfies
\[
 0\le\Gamma_{ij}\le
 \frac{p_i p_j(g_j-g_i)^2}{p_i+p_j+2\sum_{i<r<j}p_r},
\]
where $0/0=0$. For fixed weights and fixed $g_i,g_j$, the upper
bound is attained for some choice of the intervening values.
For $j=i+1$ the upper bound is always attained.
\end{thm}
\begin{proof}
The two differences in $\Gamma_{ij}$ give the cost of adding $g_j$
with and without $g_i$ present. Summing over $i<j$ at fixed $j$
leaves $\mathcal R_{1:j}-\mathcal R_{1:j-1}$ since
$\mathcal R_{j:j}=0$. Summing over $j$ gives the identity.
To bound $\Gamma_{ij}$, put $u=p_i$, $v=p_j$ and
$m=\sum_{i<r<j}p_r$. If $uv=0$ the two differences cancel, and
if $m=0$ only the two endpoints contribute, giving the upper bound
with equality. Otherwise let $h$ be the weighted mean of the
intervening values. Replacing them all by $h$ subtracts the same
$\sum_{i<r<j}p_r(g_r-h)^2$ from each of the four minima.
With $\delta_1=h-g_i$ and $\delta_2=g_j-h$, evaluation at the
weighted means gives
\[
 \Gamma_{ij}=\frac{uv}{u+m+v}
 \left((\delta_1+\delta_2)^2-\frac{m\delta_1^2}{u+m}
                              -\frac{m\delta_2^2}{v+m}\right).
\]
The expression in parentheses is at least $2\delta_1\delta_2\ge0$
since $g_i\le h\le g_j$. For the upper bound, Cauchy--Schwarz gives
$\delta_1^2/(u+m)+\delta_2^2/(v+m)\ge(g_j-g_i)^2/(u+v+2m)$.
The bound follows, with equality when all intervening values
equal the point $h$ satisfying $(h-g_i)/(u+m)=(g_j-h)/(v+m)$.
\end{proof}

Apply Theorem~\ref{thm:neighbors} at each observation $y$ and
write $\Gamma_{ij}(y)$ for the resulting terms. For adjacent groups,
$\Gamma_{i,i+1}(y)$ is exactly the integrand of $B(\mu_i,\mu_{i+1})$
in \eqref{eq:parallel}. Integrating the minimum over $y$ gives
\[
 \mathcal R\left(\sum_i\mu_i\right)-\sum_i\mathcal R(\mu_i)
 =\sum_{i<n}B(\mu_i,\mu_{i+1})+\sum_{i+1<j}\int\Gamma_{ij}(y)\,dy .
\]
Dropping the nonnegative last sum gives the lower bound used
in Section~\ref{sec:matched}. A group of small mass can make this
bound loose. For masses $1,\varepsilon,1$ at $-d,0,d$ with $d>0$,
the constant estimates $-d$ for the left pair and $d$ for the
right cost $2\varepsilon d^2$ in total. Any common estimator
incurs at least $B(\delta_{-d},\delta_d)>0$ on the outer actions
alone, however small $\varepsilon$ is.

\subsection{Gaussian mixtures, risk derivatives and refitting}\label{sec:calculus}

The variations in \eqref{eq:two-variations} and \eqref{eq:atoms-second}
involve the risk, its derivatives and the change in the fitted
estimate. With Gaussian noise we can compute all three from the
posterior distribution of the action, even for continuous mixtures.
Fix a nonzero finite action measure $\mu$ with finite second
moment and write $p=p_\mu$, $g=g_\mu$ and $e=e_\mu$.
Let $W$ have law $\mu/\mu(\R)$ and let $Y=W+Z$ with $Z$ independent
standard Gaussian noise. For any measurable function $b$ of at most
polynomial growth, write
\[
 \E[b(W)\mid y]=\frac{\int b(w)\phi(y-w)\,d\mu(w)}{p(y)} .
\]
In particular, $g(y)=\E[W\mid y]$. Since
$\partial_y\phi(y-w)=(w-y)\phi(y-w)$, differentiating the
denominator gives $p'(y)=p(y)(g(y)-y)$. Differentiating the
numerator in the same way and applying the quotient rule yields
\begin{equation}\label{eq:score}
 g(y)=y+(\log p)'(y)
 \quad\text{and}\quad
 \frac{d}{dy}\E[b(W)\mid y]=\Cov(b(W),W\mid y).
\end{equation}
The second identity is the scalar case of~\cite[Theorem~1]{dytso}.
Taking $b(w)=w$ gives $g'(y)=\Var(W\mid y)\ge0$.

For $R$ as in the bound following \eqref{eq:signed-change},
$\phi(y-w)/p(y)\le C e^{-w^2/4}$ when $|w|>4(|y|+R)$.
This part of $\E[|W|^m\mid y]$ is uniformly bounded in $y$.
Elsewhere $|w|^m\le4^m(|y|+R)^m$, so
$\E[|W|^m\mid y]\le C_m(1+|y|^m)$ for every integer $m\ge1$.
Since $g$ grows at most linearly, the risk
$e(s)=\int(s-g(y))^2\phi(y-s)\,dy$ extends
to an entire function of $s$. Indeed, on compact subsets of
$\mathbb C$ the integrand is bounded in absolute value by
$C(1+y^2)e^{-y^2/4}$. For two groups, the square in the risk
integral produces a cross term because $g(y)$ is a weighted
mean of their estimates. The next formula expresses the risk
and its derivatives as integrals of conditional expectations,
which we can compute separately for each group.

\begin{prop}[The risk and its derivatives as posterior expectations]\label{prop:signed-kernel}
For each integer $j\ge0$, let $H_j(z)=(-1)^j\phi^{(j)}(z)/\phi(z)$
be the $j$th Hermite polynomial and define the $j$th derivative kernel
$L_j(h,z)=h\{(h-z)H_j(z)-H_j'(z)\}$. Then for every $s\in\R$,
\begin{equation}\label{eq:kernel}
 e^{(j)}(s)=2\ind_{\{j=2\}}+
 \int \E[L_j(W-s,z)\mid Y=s+z]\,\phi(z)\,dz .
\end{equation}
If we add a group with observation density $p_+$, the conditional
expectation in \eqref{eq:kernel} at $y=s+z$ becomes a weighted
mean of the two separate conditional expectations, with weights
$p(y)$ for the original measure and $p_+(y)$ for the added group.
\end{prop}
\begin{proof}
For $j=0$, set $y=s+z$ and use $g'(y)=\Var(W\mid y)$ to write
\[
 \E[(W-s)(W-y)\mid y]=(g(y)-s)^2+g'(y)-z(g(y)-s).
\]
Since $\phi'(z)=-z\phi(z)$, integration by parts against
$\phi(z)\,dz$ cancels the last two terms, giving
\eqref{eq:kernel} for $j=0$. Now change the integration variable
from $z$ to $y$. Holding $y$ fixed as $s$ varies keeps the
posterior distribution of $W$ fixed. The product rule and
$H_j'=jH_{j-1}$ for $j\ge1$ give
\[
 \partial_s^j\big[(W-s)(W-y)\phi(y-s)\big]
 =\big[L_j(W-s,z)+zH_j'(z)\big]\phi(z),\quad z=y-s .
\]
Since $H_1(z)=z$, Hermite orthogonality gives
$\int zH_j'(z)\phi(z)\,dz=2\ind_{\{j=2\}}$. For the last assertion,
condition on the group that produced $y$. The posterior probability
of the added group is $p_+(y)/(p(y)+p_+(y))$.
\end{proof}

\paragraph{Translating one group.}
Split $\mu=\mu_-+\mu_+$ into two nonzero action measures with
observation densities $p_\pm$ and fitted estimators $g_\pm$.
If we add $u$ to every action in the first group and keep $g$
fixed, the derivative of the estimation cost at $u=0$ is
$\int e'(s)\,d\mu_-(s)$, the analogue of the sum in
\eqref{eq:two-variations}.
Only pairs of actions from different groups contribute. Indeed,
for action $s$ and posterior draw $t$, the function
\mbox{$L_1(t-s,y-s)=(t-s)\{(y-s)(t-y)-1\}$} in \eqref{eq:kernel}
changes sign on interchanging $s$ and $t$. Pairs within the first
group cancel because their weight
$\phi(y-s)\phi(y-t)\,d\mu_-(s)\,d\mu_-(t)/p(y)$ is symmetric.
To evaluate the integral, differentiate $e(s)=\E[(s-g(s+Z))^2]$
to get $e'(s)=2\E[(g(s+Z)-s)(g'(s+Z)-1)]$. Integrating over
the first group and using $p_-(g-g_-)=(p_-p_+/p)(g_+-g_-)$ gives
\begin{equation}\label{eq:translation-sensitivity}
 \int e'(s)\,d\mu_-(s)
 =2\int \frac{p_-p_+}{p}(g'-1)(g_+-g_-)\,dy
 =-\int e'(s)\,d\mu_+(s).
\end{equation}
Interchanging the groups gives the last equality. For
$V\sim\mu/\mu(\R)$, \eqref{eq:score} and $Z=Y-V$ give
\mbox{$g'(Y)=\Var(V\mid Y)=\Var(Z\mid Y)$} and
$V-g(Y)=\E[Z\mid Y]-Z$. By conditional Jensen's inequality,
both have moments of every order even if $\mu$ has unbounded
support. So does $L_1$ since, for independent posterior
draws $s,t$ given $Y$, both $Y-s$ and $Y-t$ are marginally
standard Gaussian.

Refitting leaves this derivative unchanged. Let $g_u$ be the fitted
estimator after the shift. For a fixed estimator $\tilde g$ of at most
linear growth, the estimation cost changes by
$\Delta_{\tilde g}(u)=\int[e_{\tilde g}(s+u)-e_{\tilde g}(s)]\,d\mu_-(s)$. By optimality of
$g$ before the shift and $g_u$ afterward, the change in minimum
estimation cost lies between $\Delta_{g_u}(u)$ and $\Delta_g(u)$.
As $u\to0$, $g_u\to g$ pointwise. For $|u|\le1$ the interval
$[-R-1,R+1]$ retains at least the original mass of $[-R,R]$,
so the linear growth bound holds uniformly. Differentiating
the risk integral at fixed $y$ gives $|e_{\tilde g}'(s)|\le C(1+s^2)$ for
both estimators. By dominated convergence, $\Delta_g(u)/u$ and
$\Delta_{g_u}(u)/u$ both tend to $\int e'\,d\mu_-$.

\paragraph{Refitting after a change of distribution.}
For any nonzero finite action measure $\nu$ with finite second
moment, set $\lambda=\nu-\mu$ and $1+u=p_\nu/p$. Subtracting
the score identities \eqref{eq:score} for $\nu$ and $\mu$ gives
$g_\nu-g=(\log(1+u))'$. Substitution in \eqref{eq:signed-change}
yields
\begin{equation}\label{eq:relative-refit}
 U_\lambda=pu'
 \quad\text{and}\quad
 \int e_\mu\,d\nu-\mathcal R(\nu)=
       \int \frac{p(u')^2}{1+u}\,dy .
\end{equation}
The first identity holds for any finite signed measure $\lambda$
by differentiating $u=(\phi*\lambda)/p$. If $U_\lambda=0$, then
$u$ is constant, so $\phi*\lambda$ is a multiple of $\phi*\mu$.
Since the Fourier transform of $\phi$ never vanishes, $\lambda$
is the same multiple of $\mu$. In particular, among measures
of a given mass the fitted estimator determines the action distribution.

For example, let $d\nu=(1+\varepsilon r)\,d\mu$ for bounded
measurable $r$ with $1+\varepsilon r>0$. Then
$u(y)=\varepsilon\E[r(W)\mid y]$, so \eqref{eq:score} gives
\[
 g_\nu(y)-g(y)=
 \frac{\varepsilon\Cov(W,r(W)\mid y)}
      {1+\varepsilon\E[r(W)\mid y]} .
\]
This formula appears in empirical Bayes
estimation~\cite[(21)--(25)]{polyanskiy-wu}. The density ratio in
\eqref{eq:relative-refit} also covers changes that add new actions.
Appendix~\ref{app:gaussian} uses it to bound the saving when each
action is replaced by a distribution with the same mean.

\section{Nondecreasing sender policies and the stability of switches}\label{sec:contacts}

Matching quantiles minimizes the control cost for a given
action distribution (Section~\ref{sec:model}). To locate switches
without prescribing this distribution, we fix the receiver's
estimator. The sender's best response jumps where two distinct
actions tie for the minimum cost. We compare the cost of moving
these switches with the saving from refitting the estimator.

\subsection{Best responses and switch locations}
\begin{defn}[Best responses, switches and branches]
Fix an estimator $g$ with finite continuous risk $e=e_g$.
At state $x$, the statewise cost of action $s$, combining control
and estimation costs, and its minimum are
\[
 C(x,s)=a(x-s)^2+e(s)
 \quad\text{and}\quad H(x)=\min_{s\in\R} C(x,s).
\]
A \emph{best response} $f$ chooses a \emph{minimizing action}
at every state, so $C(x,f(x))=H(x)$. A nondecreasing sender
policy $f$ has a \emph{switch} at $t$ if its left and right
limits satisfy $f(t-)<f(t+)$. A \emph{branch} is the restriction of $f$ to a maximal open
interval of continuity within the state interval under study.
\end{defn}

Since $C$ is continuous and $C(x,s)\ge a(x-s)^2$, a
minimizer exists. Every minimizer satisfies $a(x-s)^2\le C(x,0)$,
so minimizing actions remain bounded on bounded state intervals.
For $\ell<r$, the difference $C(x,\ell)-C(x,r)$ is affine in $x$ with slope
$2a(r-\ell)>0$. Once $r$ minimizes at $x$, no smaller action
can minimize at $x'>x$. Hence every best response is nondecreasing.

Letting $x$ approach $t$ from either side in
$C(x,f(x))\le C(x,s)$ shows that $f(t-)$ and $f(t+)$
both minimize at $t$. By the ordering just proved, they
are the least and greatest minimizers. Thus a switch occurs
exactly when two or more actions minimize. Equating the costs
of $\ell=f(t-)$ and $r=f(t+)$ at a switch gives
\[
 t=\frac{\ell+r}{2}+\frac{e(r)-e(\ell)}{2a(r-\ell)} .
\]
For fixed quantization levels, minimizing squared error places the
boundary midway between adjacent levels~\cite{max,lloyd}. Here the
switch lies at the midpoint precisely when the risks agree.
If $e(\ell)<e(r)$, the lower risk makes $\ell$ less costly than
$r$ even just to the right of the midpoint.

The intervals $(f(t-),f(t+))$ at distinct switches are disjoint
and each contains a rational number. Thus there are at most
countably many switches, so all best responses to $g$ agree
almost surely for nonatomic $X$. If $g$ is fitted to a minimizing
joint law of $(X,V)$, then $C(X,V)=H(X)$ almost surely, since
otherwise replacing $V$ by $f(X)$ would lower the cost. For
nonatomic $X$ this gives $V=f(X)$ almost surely. Choosing $f(t+)$
at each switch makes $f$ right-continuous.

To study $H$ as a function of $x$, note that
$H(x)-ax^2=\min_s\{as^2+e(s)-2axs\}$ is concave as an infimum
of affine functions. It is locally absolutely continuous and,
wherever differentiable, has derivative $-2af(x)$, the slope
of the minimizing line. Integrating gives
\begin{equation}\label{eq:envelope}
 H(x')-H(x)=2a\int_x^{x'}(u-f(u))\,du .
\end{equation}

\paragraph{First-order stationarity under Gaussian noise.}
When $e$ is differentiable, each minimizing action $s$ determines
its state $x$. Indeed, $\partial_s C(x,s)=0$ gives
\begin{equation}\label{eq:station}
 e'(s)=2a(x-s)
 \quad\text{and}\quad H(x)=e(s)+e'(s)^2/(4a).
\end{equation}
Thus $x=s+e'(s)/(2a)$. At an interior point $x$ of a branch's domain,
if $e$ is $C^2$ near $s=f(x)$ and $2a+e''(s)>0$, the inverse
function theorem gives $f'(x)=2a/(2a+e''(s))$.

Let $(X,V)$ have finite second moments and write $\mu$ for
the law of $V$. With Gaussian noise the risk $e_\mu$ of the
fitted estimator $g_\mu$ extends to an entire function
(Section~\ref{sec:calculus}). We call the joint law \emph{first-order stationary}
if $X=\psi_\mu(V)$ almost surely, where the map
$\psi_\mu(s)=s+e_\mu'(s)/(2a)$ sends each action $s$ to the unique
state $x$ where $\partial_s C(x,s)=0$. A sender policy is
first-order stationary if it induces such a law. This is a
variational first-order condition rather than time invariance, and
by \eqref{eq:station} it holds for every best response to its own
fitted estimator. Since $\int e_\mu'\,d\mu=0$ by
\eqref{eq:translation-sensitivity}, taking expectations gives
$\E V=\E X$ under first-order stationarity.
For a first-order stationary policy $V=f(X)$ and any threshold $t$, set
$\mu_-(D)=\Pr(V\in D,\,X\le t)$. Splitting the integral at $t$
gives
\[
 2a\int_{x>t}(f(x)-x)\,dG(x)
 =-\int_{x>t}e_\mu'(f(x))\,dG(x)
 =\int e_\mu'(s)\,d\mu_-(s).
\]

Wu and Verd\'u~\cite[Theorem~2]{wu} showed that when $X$ has a
strictly positive real analytic density, every optimal sender has a
strictly increasing, piecewise real analytic version with a real
analytic left inverse.
For a first-order stationary sender $V=f(X)$, the entire function $\psi_\mu$
is a left inverse of $f$ on a set of full probability. If $X$ has
no atoms, neither does $V$, since an atom at $s$ would give $X$
an atom at $\psi_\mu(s)$. The actions on any set of positive
probability therefore have an accumulation point. Knowing $f$ on
such a set determines $\psi_\mu$ everywhere by the identity theorem.
To identify the policy almost surely, it remains to show that
$\psi_\mu$ determines the action distribution $\mu$.

\begin{prop}[Identification of first-order stationary policies]\label{prop:rigidity}
Let $P$ and $Q$ be first-order stationary joint laws with nonatomic
state marginals. If a nonzero positive measure $R$ on state--action
pairs satisfies $R\le P$ and $R\le Q$, then $P=Q$. In particular,
two first-order stationary policies for the same nonatomic initial law that
agree on a set of positive probability agree almost surely.
If a first-order stationary policy for such a law agrees with a polynomial
on a set of positive probability, it is affine almost surely.
\end{prop}
\begin{proof}
Let $\mu$ and $\nu$ be the action distributions under $P$ and $Q$.
For $R$-almost every $(x,s)$ we have
$x=\psi_\mu(s)=\psi_\nu(s)$. The action marginal
of $R$ is nonzero and nonatomic, so the identity theorem gives
$\psi_\mu=\psi_\nu$. Thus $e_\mu'=e_\nu'$ and $e_\mu-e_\nu$
is constant. Since $\mu$ and $\nu$ have equal mass, adding
\eqref{eq:ortho} for $P$ with estimator $g_\nu$ and for $Q$
with estimator $g_\mu$ gives
\[
 0=\int(e_\mu-e_\nu)\,d(\nu-\mu)
   =\int(p_\mu+p_\nu)(g_\mu-g_\nu)^2\,dy .
\]
Positivity of the densities and continuity of the estimators
give $g_\mu=g_\nu$. Both action laws have mass one, so the
uniqueness argument following \eqref{eq:relative-refit} gives
$\mu=\nu$. The relation $X=\psi_\mu(V)$ then gives $P=Q$.
For two policies agreeing on a set
of positive probability, restrict either joint law to that
set of states to obtain $R$.

Finally, if $V=q(X)$ with positive probability for a polynomial
$q$, then $\psi_\mu(q(x))=x$ on a set with an accumulation point.
The identity extends to all $z\in\mathbb C$, so differentiation
gives $\psi_\mu'(q(z))q'(z)=1$. Since $q'$ has no complex zero,
it is a nonzero constant by the fundamental theorem of algebra.
Thus $q$ is affine and $\psi_\mu=q^{-1}$, so first-order stationarity gives
$V=q(X)$ almost surely.
\end{proof}

\subsection{The cost of moving switches}\label{sec:shift}

With two fixed actions $\ell<h$, moving the switch from $b$ to
$b'>b$ lowers the action by $h-\ell$ on a set of probability
$G(b')-G(b)$ (Section~\ref{sec:variations}). When actions vary along
a branch, we must specify the action at each state.
For the rest of this section, assume standard Gaussian noise
and a continuous positive density $\gamma$ for $X$ on $\R$.
Write $Q=G^{-1}$ and let $f$ be a right-continuous best response
to its own fitted estimator $g$, with $\E[f(X)^2]<\infty$.
Rank $u=G(x)$ corresponds to state $Q(u)$ and action $T(u)=f(Q(u))$.

For $\eta\in C_c^1(0,1)$ with $1+\eta'>0$, the map $v(u)=u+\eta(u)$
is an increasing bijection of $(0,1)$. The new policy
$f_\eta$ assigns $T(u)$ to rank $v(u)$, so $f_\eta(Q(v(u)))=T(u)$.
A switch at $Q(u)$ moves to $Q(v(u))$, changing the probability
to its left by $\eta(u)$. Write $\mu$ and $\mu_\eta$ for the original
and new action laws. Since $G(X)$ is uniform on $(0,1)$, for
every bounded measurable $q$ we have
\[
 \int q\,d\mu_\eta=\int_0^1 q(f_\eta(Q(r)))\,dr
 =\int_0^1 q(T(u))\big(1+\eta'(u)\big)\,du .
\]
Thus the change of rank multiplies the weight of $T(u)$ by $v'(u)=1+\eta'(u)$.

Let $p$ and $p_\eta$ denote the original and new observation densities.
The Stieltjes measure $dT$ assigns mass
$T(r)-T(u)$ to $(u,r]$, accounting for both the variation along
branches and the jumps at switches. With $K_s(y)=(s-g(y))\phi(y-s)$
from Section~\ref{sec:variations}, define
\[
 D_Q(v,u)=\int_u^v (Q(r)-Q(u))\,dr
 \quad\text{and}\quad
 U_\eta(y)=\int_0^1 \eta'(u)K_{T(u)}(y)\,du .
\]
In either direction of motion, $D_Q(v,u)$ is the area between
the graph of $Q$ and the horizontal line at $Q(u)$ from rank $u$
to rank $v$. The change in weight $\eta'(u)\,du$ gives $U_\eta=U_\lambda$
in \eqref{eq:signed-change} for $\lambda=\mu_\eta-\mu$.

\begin{thm}[Transport and refitting]\label{thm:carry}
For every such change of rank,
\begin{equation}\label{eq:carry}
 J(f_\eta)-J(f)
 =\underbrace{2a\int_{(0,1)}D_Q(v(u),u)\,dT(u)}_{\text{increase with }g\text{ fixed}}
 -\underbrace{\int_{\R}\frac{U_\eta(y)^2}{p_\eta(y)}\,dy}_{\text{saving from refitting}} .
\end{equation}
At a switch of rank $u$, the atom of $dT$ has mass
$\Delta=T(u)-T(u-)$, so the switch contributes
$2a\Delta D_Q(v(u),u)$ to the increase in cost with $g$ fixed.
\end{thm}
\begin{proof}
Hold $g$ fixed and write $C(x,s)=ax^2-2axs+F(s)$, where
$F(s)=as^2+e_g(s)$. Since $T(u)$ minimizes the cost at $Q(u)$,
\[
 F(T(u))=H(Q(u))-aQ(u)^2+2aQ(u)T(u).
\]
By \eqref{eq:envelope}, the first two terms on the right have
differential $-2aT(u)\,dQ(u)$. This cancels the corresponding
term in the product rule for $2aQ(u)T(u)$, leaving
\begin{equation}\label{eq:chain}
 d[F(T(u))]=2aQ(u)\,dT(u).
\end{equation}
Since $Q$ is continuous, the product rule holds even at jumps
of $T$, where \eqref{eq:chain} expresses equality of the costs
of the two limiting actions. The term $a\E[X^2]$ cancels because the state distribution is
unchanged. Using the new rank $v(u)$ and its weight $v'(u)\,du$
in the remaining terms gives
\[
 J(f_\eta,g)-J(f,g)
 =\int_0^1 F(T(u))\eta'(u)\,du
 -2a\int_0^1 T(u)\big[Q(v(u))v'(u)-Q(u)\big]\,du .
\]
The difference $Q(v(u))v'(u)-Q(u)$ is the derivative of $\int_u^{v(u)}Q(r)\,dr$. Both this integral and $\eta$
vanish near the endpoints. Integrating by parts and using
\eqref{eq:chain}, we obtain
\[
 J(f_\eta,g)-J(f,g)
 =2a\int_{(0,1)}\left[\int_u^{v(u)}Q(r)\,dr-Q(u)\eta(u)\right]dT(u).
\]
Since $\eta(u)=v(u)-u$, the integrand is $D_Q(v(u),u)$.
By \eqref{eq:signed-change} the fitted estimate changes by
$U_\eta/p_\eta$, so \eqref{eq:ortho} gives the saving in \eqref{eq:carry}.
\end{proof}

The same proof applies to continuous piecewise linear $\eta$ with
compact support in $(0,1)$ and $v'>0$ on each piece. Such maps
let us move the boundaries of a group without changing its
conditional action distribution. For $n$ consecutive groups
with boundary ranks $0<u_0<\cdots<u_n<1$, choose displacements
$\eta_i$ so that $\eta_0=\eta_n=0$ and the new ranks $u_i+\eta_i$ remain
strictly ordered. Set $\eta(u_i)=\eta_i$, interpolate linearly between
boundaries and set $\eta=0$ outside $[u_0,u_n]$.
In group $i$ of mass
$m_i=u_i-u_{i-1}$, the slope $v'=1+(\eta_i-\eta_{i-1})/m_i$ is
the ratio of the new mass to the old. The action $T(u)$ keeps
its relative position in group $i$ since
\[
 \frac{v(u)-v(u_{i-1})}{v(u_i)-v(u_{i-1})}
 =\frac{u-u_{i-1}}{m_i}.
\]
For both smooth and piecewise linear $\eta$, write $w=v'(G(X))$
under the original policy $V=f(X)$. Conditioning on $Y=y$ gives
$p_\eta(y)=p(y)\E[w\mid Y=y]$. Since $g(y)=\E[V\mid Y=y]$, the
conditional mean of $(V-g(y))(w-1)$ is $\Cov(V,w\mid Y=y)$.
By the definition of $U_\eta$ this mean is $U_\eta(y)/p(y)$, so
\[
 \int_{\R}\frac{U_\eta(y)^2}{p_\eta(y)}\,dy
 =\int_{\R}p(y)\frac{\Cov(V,w\mid Y=y)^2}{\E[w\mid Y=y]}\,dy .
\]
At each observation we add the contributions from all groups
before squaring. Changes in different groups can therefore
reinforce or offset one another.

\subsection{A uniform bound on the saving from refitting}

Now assume $J(f)=J_*$. In \eqref{eq:carry} the saving from
refitting cannot exceed the cost increase with $g$ fixed. To
see whether the two terms can cancel to second order, take
$v(u)=u+\varepsilon \eta(u)$ with $\eta\in C_c^1(0,1)$.
Since $Q'(u)=1/\gamma(Q(u))$ is continuous,
$2D_Q(u+z,u)=Q'(u)z^2+o(z^2)$ uniformly on compact subintervals
of $(0,1)$ as $z\to0$. Thus the coefficient of $\varepsilon^2$
in the cost increase with $g$ fixed is the squared norm in the
weighted rank space $\mathcal T=L^2((0,1),aQ'\,dT)$,
\[
 \|\eta\|_{\mathcal T}^2=a\int_{(0,1)}Q'(u)\eta(u)^2\,dT(u).
\]
A switch at $x_j$ with jump size $\Delta_j$ contributes
$a\Delta_j \eta(G(x_j))^2/\gamma(x_j)$ to this coefficient.

Conditioning the weight $w=1+\varepsilon \eta'(G(X))$ on $Y$ gives
$|p_{\varepsilon \eta}/p-1|\le|\varepsilon|\|\eta'\|_\infty$.
Since $U_{\varepsilon \eta}=\varepsilon U_\eta$, the coefficient of
$\varepsilon^2$ in the saving is $\|U_\eta\|_{\mathcal H}^2$, where
$\mathcal H=L^2(\R,dy/p(y))$ is the weighted observation space from
Section~\ref{sec:variations}. Combining the terms yields
\begin{equation}\label{eq:quadratic}
 J(f_{\varepsilon \eta})-J(f)
 =\varepsilon^2\big(\|\eta\|_{\mathcal T}^2-\|U_\eta\|_{\mathcal H}^2\big)
     +o(\varepsilon^2).
\end{equation}
Optimality gives $\|U_\eta\|_{\mathcal H}\le\|\eta\|_{\mathcal T}$.
Since $aQ'\,dT$ is locally finite, $C_c^1(0,1)$ is dense in
$\mathcal T$. The map $\eta\mapsto U_\eta$ therefore extends by
continuity to all of $\mathcal T$, including functions supported
only at switches. On each compact interval of ranks, a positive
fraction of the second-order cost remains after refitting.

\begin{thm}[Strict stability under changes of rank]\label{thm:strict}
Fix a globally minimizing sender $f$ and a compact interval
$I\subset(0,1)$. There is a constant $0\le\rho_I<1$ such that
\begin{equation}\label{eq:strict}
 \|U_\eta\|_{\mathcal H}^2\le\rho_I\|\eta\|_{\mathcal T}^2
\end{equation}
for all $\eta\in\mathcal T$ supported in $I$. There are also
constants $0<\delta_I<1$ and $c_I>0$ such that
\[
 J(f_\eta)-J(f)\ge c_I\|\eta\|_{\mathcal T}^2
 \quad\text{if}\quad \eta\in C_c^1(0,1),\quad
 \supp \eta\subset I,\quad\|\eta'\|_\infty\le\delta_I .
\]
The constants may depend on $f$ and $I$.
\end{thm}
\begin{proof}
We first prove that $\eta\mapsto U_\eta$ is compact on the subspace
of functions supported in $I$. Choose $0<\alpha<\beta<1$ with
$I\subset(\alpha,\beta)$. For $T(\alpha)<s\le T(\beta)$ let $r(s)$
be the first rank $u\in[\alpha,\beta]$ with $T(u)\ge s$.
By monotonicity and right continuity, $r(s)\le u$ exactly
when $s\le T(u)$. For $\eta\in C_c^1(\alpha,\beta)$, we can subtract
$K_{T(\alpha)}$ from $K_{T(u)}$ since $\int_\alpha^\beta \eta'=0$.
Writing $K'_s=\partial_s K_s$, we reverse the order of
integration to obtain
\[
 U_\eta=\int_\alpha^\beta \eta'(u)\int_{T(\alpha)}^{T(u)}K'_s\,ds\,du
     =-\int_{T(\alpha)}^{T(\beta)} \eta(r(s))K'_s\,ds .
\]
Here $\int_{r(s)}^\beta \eta'(u)\,du=-\eta(r(s))$. A jump at
$u\in I$ contributes $\eta(u)(K_{T(u-)}-K_{T(u)})$ because
$r(s)=u$ throughout $(T(u-),T(u)]$.

For $\alpha\le v<w\le\beta$, we have $v<r(s)\le w$ exactly
when $T(v)<s\le T(w)$. Hence
$\int_{T(\alpha)}^{T(\beta)}|\eta(r(s))|^2\,ds
=\int_{(\alpha,\beta]}|\eta|^2\,dT
\le\|\eta\|_{\mathcal T}^2/(a\min_{[\alpha,\beta]}Q')$.
As shown after \eqref{eq:atoms-second}, $s\mapsto K_s$ is
analytic in $\mathcal H$. We can therefore approximate $K'_s$
uniformly on $[T(\alpha),T(\beta)]$ by step functions. The
resulting finite-rank operators converge in operator norm by
Cauchy--Schwarz and the preceding bound. This proves compactness
on the closure of $C_c^1(\alpha,\beta)$ in $\mathcal T$. Since
$I\subset(\alpha,\beta)$, this closure contains all functions
supported in $I$, even if $dT$ has atoms at its endpoints.

If \eqref{eq:strict} failed for every $\rho_I<1$, the restriction
to $I$ would have norm one. By compactness there would then be
an $\eta$ supported in $I$ with $\|\eta\|_{\mathcal T}=\|U_\eta\|_{\mathcal H}=1$.
Choose a nonempty open interval $O\subset(\alpha,\beta)\setminus I$.
For $h\in C_c^1(O)$, the bound from \eqref{eq:quadratic} and
the disjoint supports give
$\|U_\eta+tU_h\|_{\mathcal H}^2\le\|\eta+th\|_{\mathcal T}^2
=1+t^2\|h\|_{\mathcal T}^2$.
The inequality holds for both signs of $t$ with equality at zero,
so the linear term on the left vanishes.
Writing $b(s)=\langle U_\eta,K_s\rangle_{\mathcal H}$, we obtain
\[
 0=\langle U_\eta,U_h\rangle_{\mathcal H}=\int_O h'(u)b(T(u))\,du .
\]
Thus $b\circ T$ has zero distributional derivative on $O$ and
is constant almost everywhere there. By \eqref{eq:station},
each minimizing action determines its state. Distinct ranks in
$O$ therefore give distinct actions in $[T(\alpha),T(\beta)]$.
The analytic function $b$ takes the same value on a set with
an accumulation point, so it is constant on $\R$. Thus
$\langle U_\eta,U_h\rangle_{\mathcal H}=\int_0^1 h'(u)b(T(u))\,du=0$
for every $h\in C_c^1(0,1)$. Taking $h\to \eta$ in $\mathcal T$
gives $\|U_\eta\|_{\mathcal H}=0$, a contradiction.

For finite changes, fix $0<\theta<1$ with $(1-\theta)^2>\rho_I$.
Since $\min_I Q'>0$, the uniform expansion of $D_Q$ lets us
choose $0<\delta_I\le\theta$ so that
$2D_Q(u+z,u)\ge(1-\theta)Q'(u)z^2$ for $u\in I$ and $|z|\le\delta_I$.
If $\|\eta'\|_\infty\le\delta_I$, then $\|\eta\|_\infty\le\delta_I$
and $p_\eta\ge(1-\theta)p$. In \eqref{eq:carry} the cost increase
is at least $(1-\theta)\|\eta\|_{\mathcal T}^2$ and, by
\eqref{eq:strict}, the saving is at most
$\rho_I\|\eta\|_{\mathcal T}^2/(1-\theta)$. Thus we may take
$c_I=1-\theta-\rho_I/(1-\theta)>0$.
\end{proof}

\subsection{Switch displacements after refitting the estimator}

Refitting the estimator after one switch moves can break the
tie at another. We compare the imposed shifts with those in
the sender's best response. Choose $m$ distinct switches $x_j$
of a globally minimizing sender $f$ and let $u_j=G(x_j)$ be
their ranks. Assume that only $\ell_j=f(x_j-)$ and
$r_j=f(x_j+)$ minimize at $x_j$.
For the central switches in Witsenhausen's example,
Theorem~\ref{thm:central-branches} excludes a third minimizing action
by bounding the risk between $\ell_j$ and $r_j$.

For fixed $z\in\R^m$, let $\eta(u_j)=z_j$ and $\eta=0$ elsewhere.
The bound \eqref{eq:strict} applies to $\eta$ even though the map
$u\mapsto u+\varepsilon \eta(u)$ need not be increasing.
For small $|\varepsilon|$, shift $u_j$ to $u_j+\varepsilon z_j$
by assigning $\ell_j$ between these ranks if $\varepsilon z_j>0$
and $r_j$ if $\varepsilon z_j<0$. Keep $f$ elsewhere and fit
$g_\varepsilon$ to this policy. Set $\Delta K_j=K_{\ell_j}-K_{r_j}$.
For this $\eta$ we have $\|\eta\|_{\mathcal T}^2=z^\top\Lambda z$
and $\|U_\eta\|_{\mathcal H}^2=z^\top\Gamma^{\mathrm{sw}}z$,
where the diagonal control-curvature matrix $\Lambda$ and the
switch interaction matrix $\Gamma^{\mathrm{sw}}$ have entries
\[
 \Lambda_{jj}=\frac{a(r_j-\ell_j)}{\gamma(x_j)}
 \quad\text{and}\quad
 \Gamma^{\mathrm{sw}}_{ij}=\langle\Delta K_i,\Delta K_j\rangle_{\mathcal H}.
\]
\begin{cor}[First-order contraction]\label{cor:switch-response}
For small $|\varepsilon|$, every best response to $g_\varepsilon$
jumps across the midpoint $b_i=(\ell_i+r_i)/2$ at a unique
rank $u_i(\varepsilon)$ near $u_i$. Writing $u=(u_j)_{j=1}^m$ and
$u(\varepsilon)=(u_j(\varepsilon))_{j=1}^m$, we have
\[
 u(\varepsilon)-u=\varepsilon\Lambda^{-1}\Gamma^{\mathrm{sw}}z+o(\varepsilon)
 \quad\text{and}\quad 0\prec\Gamma^{\mathrm{sw}}\prec\Lambda.
\]
Thus $\Lambda^{-1}\Gamma^{\mathrm{sw}}$ has eigenvalues in $(0,1)$
and is a strict contraction in the norm $\|z\|_\Lambda=(z^\top\Lambda z)^{1/2}$.
\end{cor}
\begin{proof}
By the jump formula in the proof of Theorem~\ref{thm:strict},
$U_\eta=\sum_j z_j\Delta K_j$. On the interval of
length $|\varepsilon z_j|$, the original actions tend to $r_j$
for a shift to the right and to $\ell_j$ for a shift to the left.
In either case the interval contributes $\varepsilon z_j\Delta K_j+o(\varepsilon)$
to $U_\lambda$ in \eqref{eq:signed-change}, where $\lambda$ is
the change in the action law. The new observation density
$p_\varepsilon$ tends to $p$, so $(g_\varepsilon-g)/\varepsilon\to U_\eta/p$
pointwise. Choose a bounded interval of positive $\mu$-mass
containing the old and new actions at all reassigned ranks.
Its mass stays fixed. In $g_\varepsilon-g=U_\lambda/p_\varepsilon$
the common factor $e^{-y^2/2}$ cancels, so the bounds after
\eqref{eq:signed-change} give
$|g_\varepsilon(y)-g(y)|\le c|\varepsilon|(1+|y|)e^{c|y|}$.
Expanding the square in the risk and applying dominated
convergence, we obtain uniformly for $s$ in compact sets
\[
 e_{g_\varepsilon}(s)-e_g(s)
 =-2\varepsilon\langle K_s,U_\eta\rangle_{\mathcal H}+o(\varepsilon).
\]

Let $D_i(x,\varepsilon)$ be the minimum of $a(x-s)^2+e_{g_\varepsilon}(s)$
over $s\le b_i$ minus its minimum over $s\ge b_i$.
As $(x,\varepsilon)\to(x_i,0)$, the quadratic control cost keeps
the minimizers bounded. Uniform convergence on compact sets
then forces them to approach $\ell_i$ and $r_i$, the unique
minimizers on each side at $(x_i,0)$. Each restricted minimum
is continuous in $x$ since subtracting $ax^2$ gives a finite
concave function. For nearby $x<x'$, take a left minimizer $s_-$
at $x'$ and a right minimizer $s_+$ at $x$. Testing each action
at the other state gives
\[
 D_i(x',\varepsilon)-D_i(x,\varepsilon)
 \ge 2a(x'-x)(s_+-s_-)>0 ,
\]
since the two minimizers stay separated.
On each side, the change in the minimum lies between the changes
in cost at the old and new minimizers. The control cost at $s$
changes by $a(x-x_i)(x+x_i-2s)$, so subtraction gives
\[
 D_i(x,\varepsilon)=2a(r_i-\ell_i)(x-x_i)
 -2\varepsilon(\Gamma^{\mathrm{sw}}z)_i+o(|x-x_i|+|\varepsilon|).
\]
For large fixed $M$ and small $\varepsilon\ne0$, $D_i$ has
opposite signs at $x_i\pm M|\varepsilon|$. The left minimizers
stay near $\ell_i<b_i$ and the right ones near $r_i>b_i$.
Thus the change of sign at the unique zero $x_i(\varepsilon)$
forces every best response to jump across $b_i$ there.
Monotonicity rules out a second crossing. Solving for
$x_i(\varepsilon)-x_i$ and using $G'(x_i)=\gamma(x_i)$ gives
the formula for $u_i(\varepsilon)=G(x_i(\varepsilon))$.

For the upper bound, choose $I$ in \eqref{eq:strict} to contain
all $u_j$. Then
$z^\top\Gamma^{\mathrm{sw}}z=\|U_\eta\|_{\mathcal H}^2
\le\rho_I\|\eta\|_{\mathcal T}^2=\rho_I z^\top\Lambda z$.
For positive definiteness, $U_\eta=U_\lambda$ for the signed measure
$\lambda=\sum_j z_j(\delta_{\ell_j}-\delta_{r_j})$ of mass zero.
If $U_\eta=0$, the identity for signed measures following
\eqref{eq:relative-refit} gives $\lambda=0$. By \eqref{eq:station}
all $2m$ actions are distinct, so $z=0$.
Thus $\Lambda^{-1/2}\Gamma^{\mathrm{sw}}\Lambda^{-1/2}$ is
symmetric with eigenvalues in $(0,1)$. The change of variables
$z\mapsto\Lambda^{1/2}z$ gives the contraction in $\|\cdot\|_\Lambda$.
\end{proof}

\section{A Bellman comparison for a common estimator}\label{sec:bridge}

Local stability leaves open how many switches a minimizer has
and where they lie. At a switch $x$, both limiting actions of
a best response attain the minimum statewise cost $H(x)$. When
$H(x)$ is small, the receiver must estimate both actions
accurately. We therefore look first for intervals of low risk.
For any law of $X$ with finite second moment, fix a sender of
finite cost and choose an ordered list of test actions at
which its fitted estimator has low risk. The sender need not
use them, so their spacings can differ from the jump sizes
of a best response.
Given two consecutive test actions, Section~\ref{sec:continuum}
takes the infimum of a lower bound on policy cost over all
admissible ways to complete the list. If this infimum exceeds
the cost of a feasible policy, the pair cannot be consecutive
in the list for a minimizer.

\subsection{Risk bounds at several actions}\label{sec:risk-diagnostics}

With standard Gaussian noise, the observation densities of
two distinct actions overlap, so one estimator cannot make both
risks arbitrarily small. Fix a measurable estimator $g$ of at
most linear growth and write $e=e_g$. To emphasize observations
at which the actions are hard to distinguish, take a measurable
observation weight $\rho\colon\R\to[0,1]$ and define the weighted risk
\[
 E_\rho(t)=\int_{\R}(g(y)-t)^2\rho(y)\phi(y-t)\,dy .
\]
Thus $E_1=e$. At a local minimum $t$ of $e$ we also know that
$e'(t)=0$. For any $\alpha\in\R$ we can therefore bound $e(s)$
from below by taking the infimum of
$e_{\tilde g}(s)+\alpha e_{\tilde g}'(t)$ over all such estimators
$\tilde g$.

\begin{thm}[Gaussian risks and their derivatives]\label{thm:gaussian-tests}
Fix actions $t_i$, observation weights $\rho_i$ and nonnegative integers
$j_i$ for $1\le i\le n$. Hold each $\rho_i$ fixed when differentiating.
As $g$ ranges over measurable estimators of at most linear growth,
the closure of the set of vectors $(E_{\rho_i}^{(j_i)}(t_i))_{i=1}^n$
is convex. For real $\alpha_i$, write
\[
 \sum_i\alpha_i E_{\rho_i}^{(j_i)}(t_i)
 =b+\int_{\R}\big(C_2(y)g(y)^2-2C_1(y)g(y)\big)\phi(y)\,dy .
\]
Here $b$ is the value at $g=0$. The infimum over $g$ is
$b-\int (C_1^2/C_2)\phi\,dy$ if
$C_2\ge0$ almost everywhere and $-\infty$ otherwise.
We set $0/0=0$ and $h^2/0=\infty$ for $h\ne0$. A vector belongs
to the closure if and only if it satisfies these lower bounds
for every choice of the coefficients $\alpha_i$.
\end{thm}
\begin{proof}
On bounded sets of actions, a polynomial in $|y|$ times
$e^{-y^2/4}$ dominates each differentiated integrand. Thus we
may differentiate at fixed $y$, leaving a quadratic in $g(y)$.
To prove convexity, alternate between $g_1$ and $g_2$ on
short intervals. For $0\le\lambda\le1$ let $A_n$ consist of
the first fraction $\lambda$ of each interval
$[j/n,(j+1)/n)$, $j\in\mathbb Z$. Then
$\int_{A_n}h\to\lambda\int_\R h$ for every $h\in L^1(\R)$,
first for indicators of bounded intervals by counting whole
subintervals, then by $L^1$ approximation. Using $g_1$ on $A_n$
and $g_2$ elsewhere gives the desired convex combination in
the limit.

Minimize the quadratic on $[-M,M]$ at each $y$ by comparing
the endpoints and any interior minimum. This gives a measurable
estimator. As $M\to\infty$, the reduction relative to $g=0$
increases to $C_1^2/C_2$ where $C_2\ge0$ and to infinity elsewhere.
Monotone convergence gives the infimum, and separation gives the
characterization. To see why closure is necessary, take
$\rho(y)=e^{-y^2}$ and scale $g_n(y)=c_n\ind_{\{|y|<1/n\}}$
so that $E_1(0)=1$. Then $E_\rho(0)\to1$, although $\rho<1$
almost everywhere forces $E_\rho(0)<1$ whenever $E_1(0)=1$.
\end{proof}

To bound the infimum from below, suppose $C_2\ge c\chi$
for a constant $c>0$ and a positive function $\chi$.
Completing the square about any polynomial $q$ and using
$1/C_2\le1/(c\chi)$ in the remainder gives
\begin{equation}\label{eq:major}
 \frac{C_1^2}{C_2}\le 2qC_1-C_2q^2+\frac{(C_1-C_2q)^2}{c\chi}.
\end{equation}
The right side minus the left is
$C_2(C_2/(c\chi)-1)(q-C_1/C_2)^2$. In Proposition~\ref{prop:contact-moments}
we choose $q$ so that integrating the right side against $\phi$
requires only Gaussian moments (Section~\extref{sup:derivative}
of the supplement).

To test whether one estimator can meet several upper bounds on
risk, it suffices to consider nonnegative linear combinations,
since raising a bound preserves feasibility. For $E_{\rho_i}(t_i)$
the target is $h_i(y)=t_i$ and the weighted observation density is
$\ell_i(y)=\rho_i(y)\phi(y-t_i)$. We also allow a target that
depends on $y$, such as a group's fitted estimate in
Theorem~\ref{thm:continuation}.

\begin{lem}[Error budgets for a common estimator]\label{lem:project-binary}
Let $\ell_i$ be nonnegative integrable functions on $\R$ and
$h_i\in L^2(\omega)$ for $1\le i\le n$, where
$d\omega(y)=\sum_i\ell_i(y)\,dy$. Write
$R_i(g)=\int\ell_i(y)(g(y)-h_i(y))^2\,dy$.
For budgets $\xi_i\ge0$ there exists a measurable estimator
$g$ with $R_i(g)\le\xi_i$ for all $i$ if and only if
\[
 \int\min_{z\in\R}\sum_i w_i\ell_i(y)(z-h_i(y))^2\,dy
 \le\sum_i w_i\xi_i
 \quad\text{for every probability vector }w\text{ of scalar weights}.
\]
\end{lem}
\begin{proof}
The left side is $\min_g\sum_i w_iR_i(g)$, attained by the
weighted mean of the targets with densities $w_i\ell_i(y)$ at each $y$
(use zero if all densities vanish). This proves necessity.
The set $A$ of feasible budgets is convex by convexity of the
square. For a convergent sequence in $A$, the corresponding
estimators are bounded in $L^2(\omega)$. A weakly convergent
subsequence gives an estimator meeting the limiting bounds by
weak lower semicontinuity of each $R_i$. Thus $A$ is closed.
If $\xi\notin A$, separation gives $w\ne0$ with
$w\cdot\xi<\inf_{\eta\in A}w\cdot\eta$. Each $w_i$ is nonnegative
since any bound can be increased arbitrarily. Normalizing $w$
to sum to one contradicts the assumed inequality.
\end{proof}

For two targets and scalar weights $s,t\ge0$, substituting the weighted
mean gives the minimum combined risk
\[
 \mathcal B_{ij}(s,t)=\min_g\{sR_i(g)+tR_j(g)\}
 =\int\frac{s\ell_i\,t\ell_j}{s\ell_i+t\ell_j}(h_i-h_j)^2\,dy,
\]
with $0/0=0$. Given an error budget $r\ge0$ at $i$, the least
error at $j$ is
\begin{equation}\label{eq:error-budget}
 \min_{R_i(g)\le r}R_j(g)=\sup_{s\ge0}\{\mathcal B_{ij}(s,1)-sr\}.
\end{equation}
Indeed, the inequality in Lemma~\ref{lem:project-binary} holds
automatically when the scalar weight at $j$ is zero. Scaling the other
scalar weight pairs to $(s,1)$ gives the formula.

\begin{lem}[Projection onto adjacent intervals]\label{lem:adjacent-projections}
In Lemma~\ref{lem:project-binary}, suppose $h_1\le\cdots\le h_n$
pointwise and $g\in L^2(\omega)$. Project $g(y)$ onto
$[h_i(y),h_{i+1}(y)]$ to obtain $g_{i,i+1}(y)$. For $1<i<n$,
\[
 R_i(g_{i-1,i})+R_i(g_{i,i+1})\le R_i(g).
\]
At either endpoint omit the missing term. Consequently, for any $w_i\ge0$,
\[
 \sum_{i<n}\mathcal B_{i,i+1}(w_i,w_{i+1})\le\sum_i w_i R_i(g).
\]
\end{lem}
\begin{proof}
At a fixed observation $y$, the left projection can only
underestimate $h_i$ and the right projection can only overestimate it.
More precisely, with $u_+=\max\{u,0\}$,
\[
 0\le h_i-g_{i-1,i}\le(h_i-g)_+
 \quad\text{and}\quad
 0\le g_{i,i+1}-h_i\le(g-h_i)_+ .
\]
The squares of the two upper bounds sum to $(g-h_i)^2$.
Integrating against $\ell_i$ gives the risk bound. Each pairwise
minimum is at most the weighted cost of its projection, so summing
over the pairs proves the second inequality.
\end{proof}

\paragraph{Two actions in Gaussian noise.}
For two constant targets with $\rho_i=\rho_j=1$, translate
the actions to $0$ and $r>0$. With action weights $w=e^L$
and $1$, where $L\in\R$, the minimum of $w e_g(0)+e_g(r)$ is
\begin{equation}\label{eq:pair-support}
 \mathcal B(r,L)=\mathcal B_w(r)=r^2\int\frac{w\phi(y)\phi(y-r)}
 {w\phi(y)+\phi(y-r)}\,dy .
\end{equation}
For isotropic Gaussian noise, measure distances in noise
standard deviations and squared errors in units of noise
variance. The common density in perpendicular directions
integrates to one. The fraction in \eqref{eq:pair-support} has
log-convex reciprocal $e^{-L}/\phi(y)+1/\phi(y-r)$ in $(y,r,L)$.
By Pr\'ekopa's theorem~\cite[Theorem~6]{pre}, $\mathcal B(r,L)/r^2$ and hence
$\mathcal B$ are log-concave in $(r,L)$ for $r>0$. We can also interpolate
in the squared distance with less weight on observations near
an action, as in Appendix~\ref{sec:path-gap}.

\begin{lem}[Interpolation in the squared distance]\label{lem:binary-comparison}
Place the actions at $-d/2,d/2$ for $d>0$. For $L\in\R$ and $c_1,c_2\ge0$ let
$\ell_i(y)=\phi(y)/(1+c_i e^{-y^2})$ and put
$m(y)=e^L\ell_1(y+d/2)$, $n(y)=\ell_2(y-d/2)$.
The minimum weighted risk is $B(d,L)=d^2\int mn/(m+n)\,dy$,
which equals $\mathcal B_{e^L}(d)$ when $c_1=c_2=0$.
For $q=d^2$ the rescaled log risk
\[
 \mathcal F(q,L)=\log\big(B(\sqrt q,L)/\sqrt q\big)+q/8
\]
is jointly concave in $(q,L)$ and increasing in $q$ on
$q>0,\ e^{q/4}\ge\max(c_1e^{-L},c_2e^L)$.
\end{lem}
\begin{proof}
Set $z=d\,y$ and $u=z^2/(2q)$. Then $e^{\mathcal F}$ is the
integral against $dz/\sqrt{2\pi}$ of the reciprocal of
\[
 e^{u+z/2}(e^{-L}+c_2 e^{-q/4-2u})
 +e^{u-z/2}(1+c_1e^{-L-q/4-2u}).
\]
With $u$ as a variable, the denominator is a sum of exponentials of
affine functions, hence log-convex. Both terms have the form
$Ae^u+Be^{-u}$ with $A\ge B\ge0$ on the stated domain, so they
are nondecreasing for $u\ge0$. Substituting the convex function
$z^2/(2q)$ preserves log-convexity. Pr\'ekopa's theorem gives
concavity of $\mathcal F$. Increasing $q$ decreases $u$ and
$e^{-q/4}$, so the reciprocal increases.
\end{proof}

At fixed $L$, concavity extends lower bounds on $\mathcal F$
between two squared distances. For any $h$ with
$0<\int h^2(1/m+1/n)\,dy<\infty$, Cauchy--Schwarz gives
\begin{equation}\label{eq:one-test}
 B(d,L)\ge \frac{d^2(\int h\,dy)^2}{\int h^2(1/m+1/n)\,dy}.
\end{equation}
Equality holds for $h=mn/(m+n)$. This suggests concentrating
$h$ where the densities overlap. For a sum of Gaussians,
completing the square gives both integrals (Section~\extref{sup:binary}).
The next lemma compares equal and unequal action weights.

\begin{lem}[Comparison with equal action weights]\label{lem:weight-change}
For $d>0$ and $L\in\R$, the cost in \eqref{eq:pair-support} satisfies
\[
 \mathcal B_{e^L}(d)\ge e^{L/2-L^2/(2(d^2+4))}\mathcal B_1(d).
\]
More generally, let $\psi>0$ be even with
$(\log\psi)''\ge-\kappa$ for some $\kappa>0$. Whenever the
normalizing integral $\mathcal Z_d(L)=\int_\R e^{-u^2/(2d^2)}\psi(u-L)\,du$ is finite,
\[
 \mathcal Z_d(L)\ge e^{-L^2/(2(d^2+1/\kappa))}\mathcal Z_d(0),
\]
with equality for $\psi(u)=e^{-\kappa u^2/2}$.
\end{lem}
\begin{proof}
Setting $r=d$ and $u=d(y-d/2)$ in \eqref{eq:pair-support} gives
$\mathcal B_{e^L}(d)=\tfrac12 d e^{L/2}\phi(d/2)\mathcal Z_d(L)$
with $\psi(u)=\operatorname{sech}(u/2)$. Since
$(\log\psi)''=-\psi^2/4\ge-1/4$, it suffices to prove the
second claim. Put $K_L(u)=e^{-u^2/(2d^2)}\psi(u-L)$. For
any shift $s$, the bound on $(\log\psi)''$ gives
\[
 \log\frac{K_L(u+s)}{K_0(u)}\ge -s^2/(2d^2)-\kappa(L-s)^2/2-su/d^2+(s-L)(\log\psi)'(u).
\]
The last two terms are odd. At $u$ and $-u$ the arithmetic
mean of the two ratios is at least their geometric mean, hence
at least the exponential of the constant part. Integrating
against the even function $K_0$ gives
$\mathcal Z_d(L)\ge e^{-s^2/(2d^2)-\kappa(L-s)^2/2}\mathcal Z_d(0)$.
The exponent is largest at $s=Ld^2/(d^2+1/\kappa)$. For the
stated Gaussian this shift makes the ratio constant, giving equality.
\end{proof}

\subsection{Risk curvature and the spacing of actions}\label{sec:curvature}

If two actions a distance $d$ apart have risk at most $p$, then
$\mathcal B_1(d)\le2p$ by \eqref{eq:pair-support}. For $p>0$
this allows arbitrarily small $d$, since estimating both actions
by the first gives $\mathcal B_1(d)\le d^2$. To separate local
minima of $e$, we prove strict convexity between nearby actions
of low risk.

\begin{lem}[Curvature of the risk between two actions]\label{lem:separation-test}
Let $g$ be measurable with at most linear growth. For $\lambda>1$
set $\chi=\sqrt{\lambda-1}$, $I_j(\chi)=\int_0^\infty t^j e^{-\chi t-t^2/2}\,dt$
for integers $j\ge0$ and $c_\lambda=-2+4\chi I_0(\chi)$.
Then $e''+\lambda e\ge c_\lambda$. For any $\lambda>0$ and
$E\in C^2([s,t])$ with $E''+\lambda E\ge c$, every nonnegative
solution of $\psi''+\lambda\psi=0$ on $[s,t]$ gives
\begin{equation}\label{eq:risk-comparison}
 [\psi E'-\psi'E]_s^t\ge c\int_s^t\psi(u)\,du .
\end{equation}
Suppose $\lambda>1$, $0<\delta\le d_{\max}$,
$\delta<\pi/\sqrt\lambda$, $c_\lambda>\lambda p$ and
$\min\{\mathcal B_1(\delta),\mathcal B_1(d_{\max})\}>2p$.
On every interval of length at most $d_{\max}$ with endpoint
risks at most $p$, the risk $e$ is strictly convex.
\end{lem}
\begin{proof}
With the estimation error $r_g=g(s+Z)-s$, differentiation at fixed observation
and completion of the square give
\[
 e''(s)+\lambda e(s)=2+\E[(Z^2+\chi^2)r_g^2-4Zr_g]
 \ge 2-4\E\frac{Z^2}{Z^2+\chi^2}=c_\lambda .
\]
Indeed, integrating $e^{-\chi t}\E\cos(tZ)$ over $t\ge0$
in either order gives $I_0(\chi)=\E[\chi/(\chi^2+Z^2)]$ since
$\E\cos(tZ)=e^{-t^2/2}$. Integrating
$(\psi E'-\psi'E)'=\psi(E''+\lambda E)\ge c\psi$
gives \eqref{eq:risk-comparison}.

By log-concavity, $\mathcal B_1(d)>2p$ for $\delta\le d\le d_{\max}$.
An interval of length at most $d_{\max}$ with both endpoint risks
at most $p$ must therefore have length less than $\delta$.
Let $s_0$ be its midpoint.
Since $\delta<\pi/\sqrt\lambda$, the function
$\psi(s)=\cos(\sqrt\lambda(s-s_0))$ is positive on this interval.
Set $E=e-c_\lambda/\lambda$ and $w=E/\psi$.
By \eqref{eq:risk-comparison} on each subinterval,
$\psi^2w'=\psi E'-\psi'E$ is nondecreasing. Hence $w'$ cannot
change from positive to negative, so $w$ attains its maximum
at an endpoint. There $w<0$ since $p<c_\lambda/\lambda$.
Thus $e''\ge c_\lambda-\lambda e>0$ throughout the interval.
\end{proof}

Under these hypotheses, distinct local minima of risk at most
$p$ lie more than $d_{\max}$ apart. So do actions in different
connected components of $\{e\le p\}$, since convexity would put the
interval between them in this set. Section~\ref{sec:accurate-actions}
uses this separation to select one test action per component,
with estimates from Sections~\extref{sup:binary} and~\extref{sup:gaps}.
Appendix~\ref{app:passage} bounds $I_0$ using the positivity
of $I_3$ and $I_4$.

\paragraph{An action between two others.}
Suppose $u<t<v$ and $e(u),e(v)\le p$. To decide whether $t$
can minimize the statewise cost, we compare the risk at $t$ with
the saving in control cost. Put $r=t-u$ and $s=v-t$. Choosing
$u$ with probability $s/(r+s)$ and $v$ otherwise gives mean $t$
and variance $rs$. If $t$ minimizes the statewise cost at $x$, it
can cost no more than this mixture, so $e(t)\le p+ars$.
For the reverse bound, apply Lemma~\ref{lem:adjacent-projections}
to $u,t,v$ with scalar weights $w,1,w$ for $w>0$. By \eqref{eq:pair-support}
and symmetry of the noise, the two pairwise minima give
\begin{equation}\label{eq:intermediate-action}
 \mathcal B_w(r)+\mathcal B_w(s)\le 2wp+e(t)\le(1+2w)p+ars .
\end{equation}
For $r+s\le2D$ the right side is largest at $r=s=D$. If the
left side is also smallest there over the gaps under consideration,
then $2\mathcal B_w(D)>(1+2w)p+aD^2$ excludes every such
intermediate action, even in a tie. Proposition~\extref{prop:balance}
verifies the minimum at equal gaps for the range used to
exclude a third minimizing action at a switch in
Section~\ref{sec:short}.

\paragraph{Risk near a fixed action.}
As two actions approach each other, $\mathcal B_w$ tends to
zero. For small displacements from $z$ we use $e'(z)$ and the
weighted risk at $z$. Set $g_z(y)=g(z+y)-z$ and, for a
measurable observation weight $\rho\colon\R\to[0,1]$, write
\[
 E(t)=e(z+t)=\E[(g_z(t+Z)-t)^2]
 \quad\text{and}\quad \xi=\E[\rho(Z)g_z(Z)^2].
\]
In the notation of Section~\ref{sec:risk-diagnostics},
$\xi=E_{\rho(\cdot-z)}(z)$. In these coordinates the ratio
of the observation densities for $z+t$ and $z$ is
$D(y)=\phi(y-t)/\phi(y)=e^{ty-t^2/2}$. Put $U=D-1$ and
$\Lambda(y)=D(y)-ty-b\rho(y)$ for $b\in\R$.
If $\Lambda>0$ almost everywhere and $U^2/\Lambda$ is
integrable against $\phi$, then
\begin{equation}\label{eq:pooled-band}
 E(t)-tE'(0)=b\xi+t^2\left(1-\int\frac{U^2}{\Lambda}\phi\,dy\right)
                 +\int \Lambda(g_z-tU/\Lambda)^2\phi\,dy .
\end{equation}
Indeed $E'(0)=\int(yg_z^2-2g_z)\phi\,dy$, so subtracting
$tE'(0)+b\xi$ from $E(t)$ leaves
$t^2+\int(\Lambda g_z^2-2tUg_z)\phi\,dy$. Completing the
square gives \eqref{eq:pooled-band}, whose last term is nonnegative.

\begin{prop}[Risk at a nearby action]\label{prop:translation}
For $T=t^2\le1/2$ we have $E(t)-tE'(0)\ge T-T^2$.
\end{prop}
\begin{proof}
Take $b=0$ and write $\Lambda_0(y)=D(y)-ty\ge1-T/2$ by $e^u\ge1+u$.
To approximate $U/\Lambda_0$, put $q(y)=ty/(1+T)$.
At $y=Z$ we have $\E[Uq]=\E[\Lambda_0 q^2]=T/(1+T)$, so
\[
 \E\frac{U^2}{\Lambda_0}=\frac{T}{1+T}+\E\frac{(U-\Lambda_0 q)^2}{\Lambda_0}
 \le\frac{T}{1+T}+\frac{(1-T+T^2)e^T-1}{(1-T/2)(1+T)^2}.
\]
To evaluate the squared remainder we used $D(y)\phi(y)=\phi(y-t)$
and $D(y)^2\phi(y)=e^T\phi(y-2t)$. The last numerator equals
$T^2\mathcal S(T)$, where $\mathcal S(T)=\sum_{j\ge2}(j-1)^2T^{j-2}/j!$.
For $0\le T\le1/2$, $\mathcal S(T)\le\mathcal S(1/2)<1\le(1-T/2)(1+T)$,
so the integral is at most $T$. Substitution in \eqref{eq:pooled-band}
gives the result.
\end{proof}

\paragraph{Locating a minimizing action.}
Fix $z$ with $e'(z)=0$ and set $E(u)=e(z\pm u)$ with a
fixed sign. If $z\pm t$ minimizes the statewise cost at $x$ for
$t\ge0$, then $H(x)=E(t)+E'(t)^2/(4a)$ by \eqref{eq:station}.
Thus a bound on $H(x)$ constrains both the risk and its slope.
Suppose $r=\alpha-E(0)>0$ and $E''+\omega^2(E-\alpha)\ge0$ on
$[0,t]$, where $\omega>0$ and $\theta=\omega t\in[0,\pi]$.
Since $E'(0)=0$, applying \eqref{eq:risk-comparison} to
$E-\alpha$ with $\psi(u)=\sin(\omega u)/\omega$ gives
\begin{equation}\label{eq:back-contact}
 r\le(\alpha-E(t))\cos\theta+E'(t)\sin\theta/\omega .
\end{equation}
For any $\bar C>0$, if $E(t)+E'(t)^2/(4a)<\bar C$, then
\begin{equation}\label{eq:contact-envelope}
 \begin{array}{ll}
 \alpha-r\cos\theta+\omega^2r^2\sin^2\theta/(4a)<\bar C,
           & \theta\le\pi/2,\\
 r\le\max\{\bar C-\alpha,2\sqrt{a\bar C}/\omega\},
           & \theta\ge\pi/2.
 \end{array}
\end{equation}
For $\theta\le\pi/2$, both $\sin(\omega(t-u))/\omega$ and
$\cos(\omega(t-u))$ are nonnegative on $[0,t]$. Using them
in \eqref{eq:risk-comparison} gives $E(t)\ge\alpha-r\cos\theta$
and $E'(t)\ge\omega r\sin\theta\ge0$, proving the first bound.
For $\theta\ge\pi/2$, use $\cos\theta\le0$ in
\eqref{eq:back-contact} and apply Cauchy--Schwarz to obtain
\[
 r^2\le (E(t)-\alpha)_+^2+E'(t)^2/\omega^2
 \le (E(t)-\alpha)_+^2+4a(\bar C-E(t))/\omega^2.
\]
The last expression is convex in $E(t)\in[0,\bar C]$.
Since $\alpha>E(0)\ge0$, its endpoint values are
$4a\bar C/\omega^2$ and $(\bar C-\alpha)_+^2$, proving the
second bound. If $r$ exceeds the maximum in that bound, then
$t<\pi/(2\omega)$ and the first bound applies.

\subsection{A continuous Bellman comparison}\label{sec:continuum}

Consider a gap of length $d$ between two test actions.
At its midpoint either endpoint costs $ad^2/4$ in control
alone. An intermediate action saves on control, but the fitted
estimator $g$ must distinguish it from both endpoints. We use
this tradeoff to bound $H(x)$ throughout the gap.

\begin{defn}[Sites and risk bounds]
Fix a bounded state interval $I$. A \emph{site} $v$ is the collection
of comparison data $(z_v,\underline h_v,\rho_v,\xi_v)$ associated with
a test action $z_v$, where $\underline h_v\in L^1(I,dG)$ is a local
cost bound near $z_v$, $\rho_v\colon\R\to[0,1]$ is a measurable
observation weight and $\xi_v\ge0$ is a risk bound. We select a list of sites satisfying
\[
 E_{\rho_v}(z_v)=\int (g(y)-z_v)^2\ell_v(y)\,dy\le\xi_v,
 \quad\text{where}\quad \ell_v(y)=\rho_v(y)\phi(y-z_v).
\]
In the selected list the positions $z_v$ lie in a bounded interval
and have a positive minimum spacing. In increasing order they divide the
line into gaps and two exterior half-lines. The sites bordering
the interval containing $x$ are \emph{incident} to $x$, with
$x=z_v$ assigned to the interval on its right. For the empty
list there are no incident sites.
\end{defn}

\paragraph{The cost between consecutive sites.}
Section~\ref{sec:curvature} gives local bounds near $z_v$.
To compare any action $s$ with $z_v$, let $g_{s,v}(y)$ be the
projection of $g(y)$ onto the segment joining $s$ and $z_v$. Call the
resulting unweighted risk $e_{g_{s,v}}(s)$ the \emph{projected risk}
toward $z_v$. Fix $a>0$, $0<c<\bar C$,
$\lambda>0$ with $\lambda^2\ge4a(\bar C-c)$ and radii $R_v\ge0$.
Assume that whenever $x\in I$ satisfies $H(x)<\bar C$ and
$H(x)<\underline h_v(x)$ for every incident site $v$, there
is a minimizing action $s$ in the same interval as $x$ with
$e(s)\ge c$ and projected risk at least $c+\lambda(R_v-|s-z_v|)$
toward each incident site $v$. This bound exceeds $c$ when
$|s-z_v|<R_v$.

In a gap of length $d=z_v-z_u$ the two bounds are
$p=c+\lambda(R_u+z_u-s)$ and $q=c+\lambda(R_v+s-z_v)$.
By Lemma~\ref{lem:adjacent-projections} at the middle target
of $z_u,s,z_v$, we have $e(s)\ge p+q$.
Since $p+q$ is constant in $s$, put
\[
 m=\max\{c,\,2c+\lambda(R_u+R_v-d)\},\quad b=(m-c)/\lambda,\quad
 I_{uv}=[z_u+R_u-b,z_v-R_v+b].
\]
Solving $p,q\le m$ for $s$ gives $I_{uv}$, which is nonempty
since the two lines meet at height $(p+q)/2\le m$. Outside
$I_{uv}$ the larger of $p,q$ exceeds $m$ by $\lambda$ times
the distance to $I_{uv}$. Hence
\[
 e(s)\ge\max\{c,p,q,p+q\}=m+\lambda\operatorname{dist}(s,I_{uv}).
\]

To bound $H(x)$, add $a(x-s)^2$ and minimize over $s$.
Projecting $s$ onto the segment from $x$ to the nearest point
of $I_{uv}$ can only decrease both distances. Put
$t=\operatorname{dist}(x,I_{uv})$. On the segment, at distance
$r$ from $I_{uv}$, the bound is $m+a(t-r)^2+\lambda r$,
minimized at $r=(t-\lambda/(2a))_+$. The minimum is $m+at^2$
up to $t=\lambda/(2a)$ and then grows linearly from
$m+\lambda^2/(4a)\ge\bar C$. Including the local bounds and
the case $H(x)\ge\bar C$ gives $H(x)\ge\underline h_{uv}(x)$
throughout the gap in $I$, where
\begin{equation}\label{eq:gap-lower-bound}
 \underline h_{uv}(x)=\min\{\bar C,\underline h_u(x),\underline h_v(x),m+a\operatorname{dist}(x,I_{uv})^2\}.
\end{equation}
On an exterior half-line use $m=c$ and the single local bound.
Replace $I_{uv}$ by $(-\infty,z_v-R_v]$ at the first site $v$
or $[z_u+R_u,\infty)$ at the last site $u$. For the empty list
use $c$. When $2c\ge\bar C$, Appendix~\ref{sec:graph-application}
uses a simpler rule for gaps. If $d\le R_u+R_v+(2c-\bar C)/\lambda$,
then $m\ge\bar C$ and the distance term can be omitted. For
larger $d$, dropping $p+q$ gives the weaker bound with $m=c$
and $I_{uv}=[z_u+R_u,z_v-R_v]$. Both cases retain the local bounds.

\paragraph{The cost of completing the list.}
To rule out a proposed pair of consecutive sites, we need a
lower bound valid for every way of completing the list on either
side. Form a directed graph with one vertex per candidate site
and an edge $u\to v$ for each allowed pair, with $z_u<z_v$.
The set of sites may be infinite, but their positions lie in a
bounded interval and the edge lengths have a uniform positive
lower bound. Allow paths with arbitrary endpoints, including
single sites, and also the empty path. We require that the list
$\Gamma_g$ selected for $g$ be a path. Other paths may impose
risk bounds that no single estimator can meet.

For each path $\Gamma$, integrate \eqref{eq:gap-lower-bound} and
the exterior bounds over $I$ against $G$ to obtain the integrated lower bound $\mathcal D(\Gamma)$.
To account for the use of one estimator, assign each site a
scalar weight $w_v\ge0$. For each edge $u\to v$ add the least weighted
error $\mathcal B_{uv}(w_u,w_v)$ that one estimator can achieve
at $z_u,z_v$ (Section~\ref{sec:risk-diagnostics}). At each site
subtract the allowed weighted error $w_v\xi_v$. This gives the
vertex and edge costs
\[
 c_{\mathrm{node}}(v)=-w_v\xi_v
 \quad\text{and}\quad
 c_{\mathrm{edge}}(u,v)=\int_{I\cap[z_u,z_v)}\underline h_{uv}\,dG
                         +\mathcal B_{uv}(w_u,w_v).
\]
To obtain the path cost $\mathcal C(\Gamma)$, sum these costs and
add the exterior integrals $c_{\mathrm{left}}$ at the first site
and $c_{\mathrm{right}}$ at the last. Assume all four costs are
bounded. The empty path costs $c\Pr(X\in I)$.

Adding the pairwise errors and subtracting the site budgets
can raise the cost of a path with incompatible risk bounds.
By Lemma~\ref{lem:adjacent-projections} with $h_v=z_v$, the two
squared projection errors at an interior site sum to at most the
squared error of $g$ there. Since $g$ meets all the risk bounds
on $\Gamma_g$,
\[
 \sum_{(u,v)\in\Gamma_g}\mathcal B_{uv}(w_u,w_v)
 \le \sum_{v\in\Gamma_g} w_v E_{\rho_v}(z_v)
 \le \sum_{v\in\Gamma_g} w_v\xi_v ,
\]
where $(u,v)\in\Gamma_g$ denotes an edge of the path.
Thus $\mathcal C(\Gamma_g)\le\mathcal D(\Gamma_g)$. Writing
$U_v=w_v\ell_v$ and taking $0/0=0$, we obtain
\begin{equation}\label{eq:bridge}
 \mathcal C(\Gamma_g)=\mathcal D(\Gamma_g)-\sum_{v\in\Gamma_g}w_v\xi_v+
 \sum_{(u,v)\in\Gamma_g}(z_v-z_u)^2\int\frac{U_u U_v}{U_u+U_v}\,dy
 \ \le\ \int_I H\,dG .
\end{equation}

To test the pair $u\to v$, split the path at this edge.
Let $V^{\mathrm{fwd}}(u)$ be the infimum over paths ending at $u$
of the cost without the right exterior integral. Define
$V^{\mathrm{back}}(v)$ over paths starting at $v$ by omitting the
left exterior integral. The first value includes the cost of
site $u$ and the second includes the cost of site $v$.

\begin{thm}[Bellman test for consecutive sites]\label{thm:path}
For each allowed pair $u\to v$,
\begin{equation}\label{eq:bellman}
 \inf_{\Gamma\,:\,(u,v)\in\Gamma}\mathcal C(\Gamma)
 =\underbrace{V^{\mathrm{fwd}}(u)}_{\text{up to }u}
 +\underbrace{c_{\mathrm{edge}}(u,v)}_{\text{gap from }u\text{ to }v}
 +\underbrace{V^{\mathrm{back}}(v)}_{\text{from }v\text{ onward}} .
\end{equation}
Suppose $g$ is the fitted estimator for $V$ and $J(V,g)\le U$.
If this infimum exceeds $U$, then $u$ and $v$ cannot be
consecutive in $\Gamma_g$. For paths starting or ending at $v$,
the corresponding infima are
$c_{\mathrm{left}}(v)+V^{\mathrm{back}}(v)$ and
$V^{\mathrm{fwd}}(v)+c_{\mathrm{right}}(v)$, respectively.

Algorithm~\ref{alg:ordered-path} computes the forward and backward
values on a finite graph. The recursions hold for arbitrary sets
of sites if we take infima over predecessors and successors.
Each value function is the pointwise greatest solution of the
inequality obtained by replacing $=$ with $\le$ in its recursion.
\end{thm}

\begin{algorithm}[H]
\caption{Testing all candidate pairs on a finite graph}\label{alg:ordered-path}
\textbf{Input.} The graph, its vertex, edge and exterior costs, and a threshold $U$. Set $\min\varnothing=+\infty$.\par
\textbf{Forward sweep.} Visit sites in nondecreasing order of position and compute
\[
 V^{\mathrm{fwd}}(v)=c_{\mathrm{node}}(v)+
 \min\big\{c_{\mathrm{left}}(v),\min_{u\to v}
 (V^{\mathrm{fwd}}(u)+c_{\mathrm{edge}}(u,v))\big\}.
\]
\textbf{Backward sweep.} Visit sites in nonincreasing order of position and compute
\[
 V^{\mathrm{back}}(u)=c_{\mathrm{node}}(u)+
 \min\big\{c_{\mathrm{right}}(u),\min_{u\to v}
 (c_{\mathrm{edge}}(u,v)+V^{\mathrm{back}}(v))\big\}.
\]
\textbf{Pair test.} Exclude each edge $u\to v$ for which
$V^{\mathrm{fwd}}(u)+c_{\mathrm{edge}}(u,v)+V^{\mathrm{back}}(v)>U$.
The remaining edges are exactly those on paths of cost at most $U$.
\end{algorithm}

\begin{proof}[Proof of Theorem~\ref{thm:path}]
Every path through $u\to v$ splits at this edge into a path
ending at $u$ and one starting at $v$. Conversely, the edge
joins any two such paths. Their costs can therefore approach
their infima independently, proving \eqref{eq:bellman}. If the
pair occurs in $\Gamma_g$, then by \eqref{eq:bridge} the infimum
is at most $\mathcal C(\Gamma_g)\le\int_I H\,dG\le J(V,g)\le U$.
Fixing only the first or last site leaves one side to minimize.

The position and spacing bounds limit path length, so the
bounded costs give finite forward and backward values. A path
ending at $v$ either starts there or arrives along some edge
$u\to v$. Taking the infimum in these two cases gives the
forward equation. Conversely, induction
along any such path bounds every function satisfying the
forward inequality by the cost up to $v$. Reversing the argument
gives the backward equation and its maximality. On a finite
graph each sweep visits each edge once, so the two sweeps
suffice for all pairs.
\end{proof}

\paragraph{Testing the rounded list.}
For a policy $(V,\tilde g)$ of finite cost, let $g$ be the fitted
estimator for $V$ and $p$ the density of $Y$.
Section~\ref{sec:localization} tests spacings
and endpoints by randomly rounding $\Gamma_g$ to a path $\Gamma$
on a finite grid. After rounding, the comparison in
\eqref{eq:bridge} may hold only in expectation. Write $\mathcal C(\Gamma)$ for the adjusted path cost obtained by
subtracting a rounding margin and suppose
$\E_{\mathrm{round}}\mathcal C(\Gamma)\le\int_I H\,dG$.
Let $M$ bound all adjusted path costs from below. Applying
\eqref{eq:ortho} and writing the statewise cost as $H(X)$ plus
the sender's excess cost gives
\begin{equation}\label{eq:excess-cost}
 \begin{aligned}
 J(V,\tilde g)-M\ \ge\
 &\int p(\tilde g-g)^2\,dy+
   \E[a(X-V)^2+e_g(V)-H(X)]\\
 &+\int_{I^c} H\,dG+\E_{\mathrm{round}}[\mathcal C(\Gamma)-M].
 \end{aligned}
\end{equation}
All four terms are nonnegative. In particular,
$\E_{\mathrm{round}}\mathcal C(\Gamma)\le J(V,\tilde g)$.
For any collection of tests on paths, if every path failing at least
one test has adjusted path cost strictly greater than $J(V,\tilde g)$,
then the rounded path must pass all the tests with positive probability,
even if $V$ is not a best response.

\subsection{The cost of crossing a switch}\label{sec:regret}

The second term in \eqref{eq:excess-cost} measures the saving
from replacing $V$ by a best response $f(X)$ while keeping $g$
fixed. To relate this saving to the jumps of $f$, write
$C(x,s)=a(x-s)^2+e_g(s)$ and fix switches $x_1<\cdots<x_n$
of $f$, with limiting actions $\ell_j=f(x_j-)$, $r_j=f(x_j+)$
and jump sizes $\Delta_j=r_j-\ell_j$. Since the actions tie at
$x_j$, their cost difference at $x$ is
$C(x,r_j)-C(x,\ell_j)=2a\Delta_j(x_j-x)$.
Let $d_j(x,s)$ be the fraction of $[\ell_j,r_j]$ between $f(x)$
and $s$, taking $f(x_j)=\ell_j$. By monotonicity this is the
fraction below $s$ for $x\le x_j$ and above $s$ for $x>x_j$.
The mean $m_j=\E[d_j(X,V)]$ bounds the probability of a full
crossing, for which $d_j=1$.

A crossing near $x_j$ can cost little, but a density bound
$\gamma\le D_0$ gives $\Pr(|X-x_j|\le t)\le2D_0t$. More generally,
let $\varrho$ be a finite measure of mass $m$ on $[0,L]$, allowing
$L=\infty$. If $\varrho([0,t])\le Kt$ on this interval for some
$K>0$, then for every nonnegative nonincreasing $h$,
\begin{equation}\label{eq:initial-intervals}
 \int h\,d\varrho\le K\int_0^L h(t)\,dt
 \quad\text{and}\quad
 \int t\,d\varrho(t)\ge\frac{m^2}{2K}.
\end{equation}
The superlevel sets of $h$ are initial intervals, giving the
first bound by integration. For $b=m/K$ we have $b\le L$
since $m\le KL$ when $L$ is finite. Applying the first bound
to $(b-t)_+$ gives $\int t\,d\varrho\ge bm-Kb^2/2=m^2/(2K)$.

\begin{thm}[Cost of crossing several switches]\label{thm:mistakes}
If $X$ has density $\gamma$ bounded by $D_0$, then
\begin{equation}\label{eq:regret}
 \E[C(X,V)-H(X)]\ge
 2a\sum_j\Delta_j\E[|X-x_j|d_j(X,V)]
 \ge \frac{a}{2D_0}\sum_j\Delta_j m_j^2 .
\end{equation}
With $D=\|\sum_j\gamma(x_j+\cdot)\|_\infty$, we also have
$\E[C(X,V)-H(X)]\ge a(\min_j\Delta_j)(\sum_j m_j)^2/(2D)$.
\end{thm}
\begin{proof}
For $s>f(x)$, the product $|x-x_j|d_j(x,s)$ can be positive
only if $x_j>x$ and $\ell_j<s$. Starting with $u=s$, replace
$u$ by $\ell_j$ at these switches from right to left. Since
$\ell_j$ minimizes the statewise cost at $x_j$,
\[
 C(x,u)-C(x,\ell_j)
 = C(x_j,u)-H(x_j)+2a(x_j-x)(u-\ell_j)
 \ge 2a(x_j-x)\Delta_j d_j(x,s).
\]
At the first step $u-\ell_j\ge\Delta_j d_j(x,s)$ by definition.
At each later step $u$ is the left limit at a switch farther
right, so $u\ge r_j$ by monotonicity. For $s<f(x)$ start again
with $u=s$ and take the switches with $x_j<x$ and $r_j>s$ from left to right, replacing
$u$ by $r_j$. The cost differences telescope and the final
cost is at least $H(x)$. Taking expectations proves the first
inequality.

The measure $\varrho_j(A)=\E[d_j(X,V)\ind_{\{|X-x_j|\in A\}}]$
has mass $m_j$. Since $d_j\le1$, $\varrho_j([0,t])\le2D_0t$,
so \eqref{eq:initial-intervals} gives
$\E[|X-x_j|d_j(X,V)]\ge m_j^2/(4D_0)$, proving the second
inequality. For the last bound replace each $\Delta_j$ by
$\min_j\Delta_j$ and apply \eqref{eq:initial-intervals} to
$\sum_j\varrho_j$, since
$\sum_j\varrho_j([0,t])\le\int_{-t}^t\sum_j\gamma(x_j+u)\,du\le2Dt$.
\end{proof}

\section{A scalar comparison along a sequence of branches}\label{sec:matched}

The Bellman comparison leaves open how the sender's action
varies between switches. If the sender adds $c$ to every action,
the receiver can replace $g(y)$ by $c+g(y-c)$ without changing
the estimation error. The control cost still depends on $c$,
so we fix the mean action $b$ on one branch to specify the
common shift. For each $b$ we bound how much the controllers
can save relative to a reference policy with that mean.
Theorem~\ref{thm:scalar} then reduces the comparison to taking
an infimum over $b$.

\subsection{Comparing two policies}

Moving a switch changes which states lie on each branch.
As in Section~\ref{sec:shift}, we compare actions at equal
ranks within a branch. More generally, for a nonatomic law
of $X$, partition a state interval $I$ into consecutive
intervals $I_1,\ldots,I_N$ of masses $m_i=\Pr(X\in I_i)>0$.
Each interval together with the actions assigned on it forms a group,
which need not coincide with a single branch of $f$.
In group $i$ let $z_i=\E[f(X)\mid X\in I_i]$ be the mean action
and $u_i(x)=\Pr(X\le x\mid X\in I_i)$ the conditional rank.
Write $f(x)=z_i+\widetilde V_i(u_i(x))$ for $G$-almost every
$x\in I_i$, where $\widetilde V_i$ is the centered action profile on
group $i$. Given $X\in I_i$, the rank is uniform on $(0,1)$,
so $\int_0^1\widetilde V_i(u)\,du=0$. Let $\theta$ record the
interior endpoints and means, and put $\widetilde V=(\widetilde V_i)_{i=1}^N$.
Write $J_{\mathrm{ctrl}}$ for the control cost on $I$ and $\mu_i$
for the action measure of mass $m_i$ in group $i$. Adding the overlap
penalties for adjacent groups to the cost with separate estimators gives
the adjacent-pair lower bound
\[
 \mathcal J(\theta,\widetilde V)
 :=J_{\mathrm{ctrl}}+\sum_i\mathcal R(\mu_i)+\sum_{i<N}B(\mu_i,\mu_{i+1}).
\]
For ordered supports, the remaining terms in
Theorem~\ref{thm:neighbors} are nonnegative. Thus
$\mathcal J(\theta,\widetilde V)\le J_I(f)$, the cost with
one estimator fitted on $I$.

Compare a reference policy $f^0$ with a policy $f^1$ on $I$,
each with $N$ groups. Write
$\mathcal J_{j\ell}=\mathcal J(\theta^j,\widetilde V^\ell)$.
First move the interior endpoints and means to those of $f^1$, assigning
$z_i^1+\widetilde V_i^0(u)$ to rank $u$ in the new group $i$.
This keeps the centered actions fixed and changes
$\mathcal J_{00}$ to $\mathcal J_{10}$. Adding
$w_i(u)=\widetilde V_i^1(u)-\widetilde V_i^0(u)$ then gives
$f^1$ and changes $\mathcal J_{10}$ to $\mathcal J_{11}$.
Since $w=(w_i)$ changes the actions on the new intervals, we
use their masses $m_i^1$ in the inner product
$\langle \xi,\zeta\rangle=\sum_i m_i^1\int_0^1 \xi_i(u)\zeta_i(u)\,du$
and its norm $\|\cdot\|$.

We bound the first change by a quadratic in the displacement
$\sqrt D$ of the interior endpoints and means, for instance
$\sqrt D=\|\theta^1-\theta^0\|_2$. The second bound is quadratic
in $w$. Its linear coefficient can vary with $\theta$, so the
first bound includes $\mathcal E/2$ to absorb this variation.
When $\mathcal J$ is differentiable, a natural choice for
$\mathcal G_i^j$ is its $L^2(0,1)$ gradient in $\widetilde V_i$
at $(\theta^j,\widetilde V^0)$ divided by $m_i^j$. Centering
$\mathcal G_i^j$ leaves the linear term unchanged since $w_i$
has mean zero.

\begin{thm}[Reduction to one variable]\label{thm:scalar}
Assume $J_*$ is attained. For each minimizer, suppose we can
choose $f^0,f^1$ as above with a common scalar parameter
$b\in\Theta\subseteq\R$, matching the two policies through a single
scalar summary such as the mean action on one group. Let $P(b)-s_b$ be a lower bound on
$\mathcal J_{00}$ and assume $f^1$ has ordered action supports
with $J_I(f^1)\le J_*+d_b$. If $f^1$ is the minimizer
restricted to $I$, fitting on $I$ alone lets us take $d_b=0$.
For each $b$, fix $\kappa>0$, $\beta,L_{\mathrm{sh}},\varepsilon\ge0$
and $2\kappa_{\mathrm{sh}}>L_{\mathrm{sh}}$. Suppose there are
$D,\mathcal E\ge0$ and vectors $\mathcal G^0,\mathcal G^1$ of
square-integrable functions such that
\[
 \begin{aligned}
 \mathcal J_{10}-\mathcal J_{00}&\ge\kappa D-\beta\sqrt D+\mathcal E/2,\\
 \mathcal J_{11}-\mathcal J_{10}&\ge\langle \mathcal G^1,w\rangle+\kappa_{\mathrm{sh}}\|w\|^2,
 \end{aligned}
\]
with $\|\mathcal G^0\|\le\varepsilon$ and
$\|\mathcal G^1-\mathcal G^0\|^2\le L_{\mathrm{sh}}\mathcal E$. Then
\[
 J_*\ge\inf_{b\in\Theta}\left\{P(b)-s_b-d_b-
 \frac{\beta^2}{4\kappa}-\frac{\varepsilon^2}{4\kappa_{\mathrm{sh}}-2L_{\mathrm{sh}}}\right\}.
\]
\end{thm}
\begin{proof}
By the norm bounds and Cauchy--Schwarz,
$\langle\mathcal G^1,w\rangle\ge-\varepsilon\|w\|-\sqrt{L_{\mathrm{sh}}\mathcal E}\|w\|$.
Using $\sqrt{L_{\mathrm{sh}}\mathcal E}\|w\|\le
\mathcal E/2+L_{\mathrm{sh}}\|w\|^2/2$ in the sum of the two
bounds eliminates $\mathcal E$. Since
$J_*+d_b\ge J_I(f^1)\ge\mathcal J_{11}$, we obtain
\[
 J_*+d_b\ge P(b)-s_b+\kappa D-\beta\sqrt D+
 (\kappa_{\mathrm{sh}}-L_{\mathrm{sh}}/2)\|w\|^2-\varepsilon\|w\| .
\]
Minimize the two quadratics in $\sqrt D$ and $\|w\|$ separately,
then take the infimum over $b$.
\end{proof}

\subsection{A scalar comparison at each switch}

Theorem~\ref{thm:scalar} compares policies with the same number
of groups. In proving Theorem~\ref{thm:main}, we do not know
in advance how many branches to retain. To compare the two
groups adjoining each switch, we split each group's contribution
to the bound between its endpoints. Partition a bounded interval
$I=[t_0,t_N]$ at $t_0<t_1<\cdots<t_N$ and let $z_i$ be the mean
action on $[t_{i-1},t_i]$. Assume each group has positive mass
and $X$ has a continuous law symmetric about zero. Put $\bar G=1-G$.
For each action mean $z\in\R$, choose a comparison interval
$[\ell(z),r(z)]$ and a function $F_z(x)$ representing the reference
cost per unit mass at $x$ minus a comparison constant $J_0$, with
$\ell(z)=-r(-z)$ and $F_{-z}(-x)=F_z(x)$. Choose an endpoint potential $\varphi$ and
errors $\eta_i\ge0$ so that each group $i$ of mean $z$ satisfies
\[
 \int_{\ell(z)}^{r(z)}F_z\,dG\ge \varphi(-z)+\varphi(z)-\eta_i.
\]
Assign $\varphi(-z)$ to the left endpoint and $\varphi(z)$ to the right.
For adjacent groups $[x_L,x_{\mathrm{sw}}]$ and
$[x_{\mathrm{sw}},x_R]$ with means $z<z'$, the two shaded
terms belong to the shared partition point $x_{\mathrm{sw}}$, which
is a switch when the groups are branches.
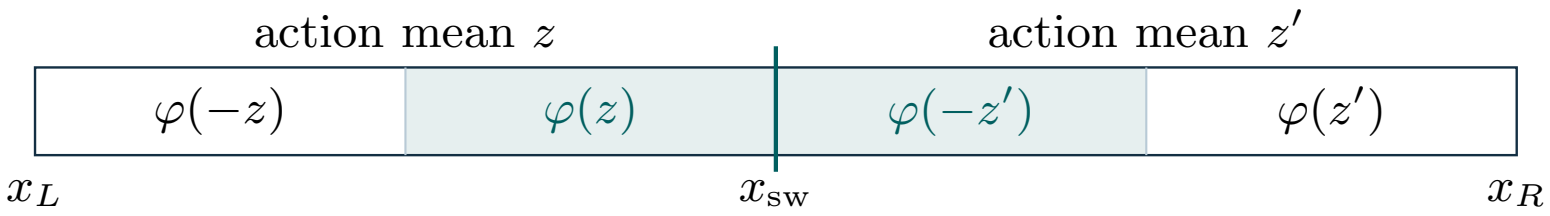
\begin{center}
\begin{tikzpicture}[x=1cm,y=1cm,font=\small]
\fill[sea!10] (2.45,0) rectangle (7.35,0.58);
\draw[ink,line width=0.45pt] (0,0) rectangle (9.8,0.58);
\foreach \a in {2.45,7.35}{\draw[pale] (\a,0)--(\a,0.58);}
\draw[sea,thick] (4.9,-0.11)--(4.9,0.72);
\foreach \a/\b in {0/x_L,4.9/x_{\mathrm{sw}},9.8/x_R}{\node[below] at (\a,-0.04){$\b$};}
\node[above] at (2.45,0.59){action mean $z$};
\node[above] at (7.35,0.59){action mean $z'$};
\node at (1.225,0.29){$\varphi(-z)$};
\node[text=sea] at (3.675,0.29){$\varphi(z)$};
\node[text=sea] at (6.125,0.29){$\varphi(-z')$};
\node at (8.575,0.29){$\varphi(z')$};
\end{tikzpicture}
\end{center}
If equality holds with zero error for the second group, then
$\varphi(-z')=\int_{\ell(z')}^{r(z')} F_{z'}\,dG-\varphi(z')$.
Thus $-\varphi(z')$ at $x_{\mathrm{sw}}$ cancels $\varphi(z')$ at $x_R$.
To work outward from a middle group of mean $b$, reflect
both state and action on the left. We can then check the same
bounds starting from $b$ on the right and $-b$ on the left,
uniformly in $b$ and without fixing either switch.

For a group $[p,q]$ of mean $z$, let $z_-$ and $z'$ be the
neighboring means on the left and right. Write $\delta_{z,z'}(x)$
for the correction to $F_z(x)$ due to the right neighbor. Reflection
gives $\delta_{-z,-z_-}(-x)$ on the left. For adjacent groups
each correction may also depend on the log ratio of the group's
mass to its neighbor's. We leave this dependence implicit in
$\delta$ and in the endpoint contributions below.
At the ends set $z_0=z_{N+1}=\varnothing$ and
$-\varnothing=\varnothing$ to indicate a missing neighbor.
Where $\varphi$ has a jump discontinuity, reflection pairs the right-hand
limit at $z$ with the left-hand limit at $-z$, and conversely.
All integrals are finite and change sign when their limits are reversed.

\begin{prop}[Local scalar comparison]\label{prop:local}
Fix $a_0\ge0$ and penalties $D_z\ge0$ with $D_z(r(z))=0$.
Suppose $J_I(f)\ge J_0\Pr(X\in I)+\sum_{i=1}^N \underline J_i-\eta_0$
for some $\eta_0\ge0$, where the group cost contribution $\underline J_i$ on $[p,q]$ is
\[
 \underline J_i=\int_p^q\big[F_z(x)+\delta_{z,z'}(x)+\delta_{-z,-z_-}(-x)\big]\,dG(x)
 -a_0\big[D_{-z}(-p)+D_z(q)\big].
\]
We may transfer any amount $\Psi_z(p,q)$ from the left endpoint
to the right provided $\Psi_{-z}(-q,-p)=-\Psi_z(p,q)$. Define
the right endpoint contribution by
\begin{equation}\label{eq:side-cost}
 T(z,z';p,q)=\varphi(z)+\int_{r(z)}^q F_z\,dG+\int_p^q\delta_{z,z'}\,dG
       -a_0D_z(q)+\Psi_z(p,q).
\end{equation}
For group $i$ the right and left contributions are respectively
\[
 T_i^+=T(z_i,z_{i+1};t_{i-1},t_i)
 \quad\text{and}\quad
 T_i^-=T(-z_i,-z_{i-1};-t_i,-t_{i-1}).
\]
Then the cost on the retained interval $I=[t_0,t_N]$ satisfies
\begin{equation}\label{eq:local-total}
 J_I(f)\ge J_0+\sum_{i=1}^{N-1}(T_i^++T_{i+1}^-)
 +T_1^-+T_N^+-J_0\big[\bar G(-t_0)+\bar G(t_N)\big]
 -\sum_{i=0}^N\eta_i .
\end{equation}
\end{prop}
\begin{proof}
By symmetry $\int_p^{\ell(z)}F_z\,dG=\int_{r(-z)}^{-p}F_{-z}\,dG$.
After reflecting the left correction back to $[p,q]$, the sum
$T_i^-+T_i^+$ contains the same two correction integrals and
penalties as $\underline J_i$. The transfers cancel since
$\Psi_z(p,q)+\Psi_{-z}(-q,-p)=0$. Splitting the integral of $F_z$
at $\ell(z)$ and $r(z)$ therefore gives
\[
 \underline J_i-(T_i^-+T_i^+)
 =\int_{\ell(z)}^{r(z)}F_z\,dG-\varphi(-z)-\varphi(z)\ge-\eta_i.
\]
Substitute this bound into the hypothesis on $J_I(f)$, collect the two
terms at each interior partition point and use
$\Pr(X\in I)=1-\bar G(-t_0)-\bar G(t_N)$.
\end{proof}

\subsection{Continuation beyond the last retained switch}

The bound \eqref{eq:local-total} omits the cost outside $I$. We can recover
part of it without locating any further switches because the
receiver cannot tell from $Y$ whether $X$ exceeds the right endpoint $x_0$ of $I$. Let $I$ now be any interval of positive
probability ending at $x_0$ and put $I_+=(x_0,\infty)$. Fix a
sender $f$ of finite cost and let $\mu$ be its action measure
on $I$. For any common estimator $g$ of finite cost,
\eqref{eq:ortho} gives
\[
 J_g(P_I)=J_I(f)+R_++R_-
 \quad\text{where}\quad
 R_\pm=\int p_\mu(y)\big(g(y)-g_\mu(y)\big)_\pm^2\,dy,
\]
with $u_\pm=\max\{\pm u,0\}$. For an action above the retained
support, lowering the estimate below $g_\mu(y)$ can only
increase the error. We can therefore bound the cost on the
right for a given value $r$ of $R_+$ and minimize over $r$,
leaving $R_-$ for the left tail.

\begin{thm}[Continuation and stopping]\label{thm:continuation}
Choose a nonzero positive measure $\mu_{\mathrm{end}}\le\mu$,
such as the action measure of the last group. Assume the
supports of $\mu-\mu_{\mathrm{end}}$, $\mu_{\mathrm{end}}$ and
the actions on $I_+$ occur in that order. For $t\ge\sup\supp\mu$
and an error budget $r\ge0$, put
\[
 b_{\mathrm{end}}(t,r)=\sup_{\lambda>0}
       \frac{B(\mu_{\mathrm{end}},\lambda\delta_t)-r}{\lambda}.
\]
Then $b_{\mathrm{end}}(t,r)$ is the minimum of $e_{\tilde g}(t)$ over
estimators $\tilde g$ with
$\int p_{\mu_{\mathrm{end}}}(\tilde g-g_{\mu_{\mathrm{end}}})^2\,dy\le r$,
and $e_g(t)\ge b_{\mathrm{end}}(t,R_+)$. Suppose we also have
a lower bound $e_g(t)\ge P_x(t)$ at the actual action $t=f(x)$
for almost every $x\in I_+$. Then $J_g(P_{I_+})+R_+$ is at least
\begin{equation}\label{eq:scalar-stop}
 \inf_{r\ge0}\left\{r+\int_{I_+}\inf_t
 \big\{a(t-x)^2+\max(P_x(t),b_{\mathrm{end}}(t,r))\big\}\,dG(x)\right\}.
\end{equation}
The inner infimum ranges over $t\ge\sup\supp\mu$, with
$P_x(t)=+\infty$ allowed to exclude actions. Assume all
integrands are measurable.
\end{thm}
\begin{proof}
Apply \eqref{eq:error-budget} with targets $g_{\mu_{\mathrm{end}}},t$
and densities $p_{\mu_{\mathrm{end}}},\phi(\cdot-t)$.
The linear growth bound in Section~\ref{sec:variations} ensures
square integrability under both densities.
The weights $(1/\lambda,1)$ give the minimum weighted error
$B(\mu_{\mathrm{end}},\lambda\delta_t)/\lambda$.
Taking $\tilde g\equiv t$ shows this minimum tends to zero as
$\lambda\to\infty$, so the weights $(0,1)$ do not change the
supremum. This proves the formula for the minimum risk.

The support order gives $g_\mu\le g_{\mu_{\mathrm{end}}}\le t$.
Replacing $g$ by $\max\{g,g_\mu\}$ leaves excess $R_+$ on $\mu$
and cannot increase the error at $t$. By \eqref{eq:parallel},
\begin{equation}\label{eq:tail-projection}
 R_++\lambda e_g(t)\ge B(\mu,\lambda\delta_t)
                         \ge B(\mu_{\mathrm{end}},\lambda\delta_t).
\end{equation}
The second inequality follows from $p_\mu\ge p_{\mu_{\mathrm{end}}}$
and $t-g_\mu\ge t-g_{\mu_{\mathrm{end}}}$ in the overlap integral.
Rearranging and taking the supremum over $\lambda$ gives
$e_g(t)\ge b_{\mathrm{end}}(t,R_+)$. For $r=R_+$, the cost
at $f(x)$ is at least the inner infimum in \eqref{eq:scalar-stop}
for almost every $x\in I_+$. Integrate, add $R_+$ and take
the infimum over $r$.
\end{proof}

Fix the sender on $I=(-\infty,x_0]$. For each extension to
$I_+$, fit $g$ to the full policy. The increase over $J_I(f)$ is
$J_g(P_{I_+})+R_++R_-$. If one extension makes this difference
smaller than \eqref{eq:scalar-stop}, no extension satisfying the
hypotheses of Theorem~\ref{thm:continuation} with the given bound
$P_x$ can be optimal. For bounded $I$ with left and right tails
$I_-$ and $I_+$, the same decomposition gives
\[
 J(f,g)=J_I(f)+\big[J_g(P_{I_-})+R_-\big]+\big[J_g(P_{I_+})+R_+\big].
\]
Thus adding the right tail bound and its reflection to
\eqref{eq:local-total} counts the excess on $I$ exactly once.
Section~\ref{sec:terminal-cost}
uses a single $\lambda$ and an affine bound on
$B(\mu_{\mathrm{end}},\lambda\delta_t)/\lambda$.

\begin{cor}[An affine bound at the last switch]\label{cor:stop}
Under the support assumptions of Theorem~\ref{thm:continuation},
fix $p\ge0$, $\alpha_{\mathrm{stop}},\lambda>0$ and $h\in\R$.
For a measurable function $\underline L$, suppose that for
almost every $x\in I_+$ the action $t=f(x)$ satisfies either
$a(t-x)^2+e_g(t)\ge\underline L(x)$ or both
\[
 e_g(t)\ge p\quad\text{and}\quad
 B(\mu_{\mathrm{end}},\lambda\delta_t)/\lambda\ge p+\alpha_{\mathrm{stop}}(h-t).
\]
For any measurable $0\le w(x)\le\alpha_{\mathrm{stop}}$ with
$\int_{I_+}w\,dG\le\alpha_{\mathrm{stop}}\lambda$,
the sum $J_g(P_{I_+})+R_+$ is at least
\begin{equation}\label{eq:stop}
 \int_{I_+}\min\left\{\underline L(x),
 p+w(x)(h-x)-\frac{w(x)^2}{4a}\right\}dG(x).
\end{equation}
If the second alternative always holds, omit the minimum.
When $w(x)=2a(h-x)_+$ meets both constraints, the second
entry reduces to $p+a(h-x)_+^2$.
\end{cor}
\begin{proof}
In the second case, \eqref{eq:tail-projection} gives
$e_g(t)\ge p+\alpha_{\mathrm{stop}}(h-t)-R_+/\lambda$.
Give this bound weight $w(x)/\alpha_{\mathrm{stop}}$ and
$e_g(t)\ge p$ the remaining weight. Adding the control cost
and completing the square in $t$ gives
\[
 a(t-x)^2+e_g(t)\ge p+w(x)(h-x)-\frac{w(x)^2}{4a}
                    -\frac{w(x)R_+}{\alpha_{\mathrm{stop}}\lambda}.
\]
In the first case we may subtract the same amount
$w(x)R_+/(\alpha_{\mathrm{stop}}\lambda)$ from $\underline L(x)$.
Since $\int_{I_+}w\,dG\le\alpha_{\mathrm{stop}}\lambda$, we
subtract at most $R_+$ in total. Adding $R_+$ after integration
gives \eqref{eq:stop}.
\end{proof}

\markright{Witsenhausen's counterexample}
\section{Application to Witsenhausen's counterexample}\label{sec:original-parameters}

We return to $k=1/5$ and $\sigma=5$, so $a=0.04$ and $X\sim N(0,25)$
with distribution function $G$ and density $\gamma$. All finite
decimals are exact. We use the cost of a feasible policy and the
Bellman comparison to bound how far apart the intervals of low
risk can be for an optimal receiver. These bounds locate the jumps
of an optimal sender near zero and let us compare the branches
on either side of each jump.

\subsection{A feasible policy on the whole line}\label{sec:upper}

Tseng and Tang~\cite[Table~I]{tseng} and Tseng~\cite[Fig.~5]{solver}
report an estimated cost of $0.166897$ from calculations on finite
grids. Theorem~\ref{thm:main} places the minimum above this estimate.
To certify an upper bound from such a calculation, one must account
for both the discretization error and the cost in the Gaussian tails.

The odd sender policy $f_0$ in Figure~\ref{fig:policy} is polynomial
of degree at most eighteen on each of nineteen bounded intervals
and affine with positive slope on both tails. Although $f_0$ is
unbounded, $|f_0|\le65$ on the seventeen central intervals. An estimator
fitted to these intervals alone takes values in $[-65,65]$ at every
observation. We use this estimator on the whole line to bound the
cost on the remaining states separately. Fitting $g_{f_0}$ to the full
distribution cannot increase the cost. We use $U_0$ below as the
cost threshold for near-optimal policies. Section~\extref{sup:policy}
gives the coefficients of $f_0$ and proves
\[
 J(f_0,g_{f_0})<0.166922310095540648<U_0,\quad\text{where}\quad
 U_0=0.16692231009566 .
\]

\subsection{Selecting test actions for the Bellman comparison}\label{sec:accurate-actions}

Fix a square-integrable action $V$ and its fitted estimator $g$.
Write $e=e_g$ and $H(x)=\min_s\{a(x-s)^2+e(s)\}$. To bound
$\int_I H\,dG$ on $I=[-20,20]$ by \eqref{eq:bridge}, we select
one site in each connected component of $\{s:e(s)\le0.34\}$.
For a site $v$ we write $z=z_v$ for its test action and
$\rho_v(y)=\rho(y-z)$ for its observation weight. The sender need
not use these actions. Their risks constrain the cost both within
and between components.

\begin{lem}[Separation of low-risk intervals]\label{lem:gaussian-separation}
Let $e$ be the risk of any estimator of at most linear growth.
If two actions at distance at most $3.60$ both have risk at most
$46/135$, then $e$ is strictly convex between them. The components
of $\{e\le0.34\}$ are closed intervals less than $1.50$ long and
more than $3.60$ apart.
\end{lem}
\begin{proof}
Take $\lambda=3$, $p=46/135$, $\delta=1.50$ and $d_{\max}=3.60$
in Lemma~\ref{lem:separation-test}. By \exteqref{eq:mills-tests}
and \exteqref{eq:site-binary}, $c_3>1.031>3p$ and
$\mathcal B_1(d)>0.688>2p$ for $1.50\le d\le3.60$, giving strict
convexity. Since $0.34<p$, \eqref{eq:pair-support} excludes
distances in $[1.50,3.60]$ between actions in $\{e\le0.34\}$.
Any closer pair belongs to the same component, since convexity
puts the entire interval between them in this set.
\end{proof}

\begin{defn}[Risk centers and sites]
Each connected component has a unique minimizer $m$ of $e$, its
\emph{risk center}. This is a local minimum, so $e'(m)=0$. We
associate to each component a site whose test action $z$ need not
coincide with $m$. If
$e(m)\le0.11$, use a \emph{Type~1} site. With the inward shift parameter $\tau(z)$
defined as the projection of $z/8$ onto $[-1.4,1.4]$, take the first point $z$
from $m$ toward zero with $e'(z)=-2a\tau(z)$. Set
$\rho(u)=(1+\exp(5-u^2))^{-1}$ and use the weighted risk
$\xi=\E[\rho(Z)(g(z+Z)-z)^2]$. If $0.11<e(m)\le0.34$, use a
\emph{Type~2} site with $z=m$, $\tau=0$, $\rho\equiv1$ and
$\xi=e(m)$.
\end{defn}

For Type~1, the shift makes $s=z$ a stationary point of the
statewise cost at $x=z-\tau(z)$, while $\rho$ emphasizes observations
far from $z$, where neighboring actions are harder to distinguish.
Appendix~\ref{sec:site-choices} proves that $z$ exists and bounds
the cost near each site. Between components the risk exceeds
$0.34$. Appendix~\ref{sec:path-gap} improves this bound by
comparing an intervening action with both neighbors. We retain
only sites whose test actions lie in $[-24,24]$, since the local cost bounds at farther
sites exceed $\bar C=0.48$ throughout $I$.

\subsection{Testing all spacings in one Bellman calculation}\label{sec:localization}

We round each site position and risk bound to a finite grid,
preserving its mean. Independent rounding could change a gap
by almost two grid steps. Instead draw one $\zeta$ uniformly on
$[0,1]$ for the whole list. With $\eta=1/20$, round
$z=\eta(i+\alpha)$, $i\in\mathbb Z$, $0\le\alpha<1$, to
$\eta(i+\ind_{\{\zeta<\alpha\}})$. Each gap changes by less than
$\eta$ and takes at most two consecutive grid values. Round each
risk bound independently to one of the two adjacent values for
its type in Section~\extref{sup:arithmetic}.

A graph vertex records the discretized comparison data of a site,
namely its rounded test action and a label specifying
both its type and rounded risk bound. Join two vertices in
increasing order of position if their separation is at least
$72$ grid steps for two Type~2 sites and $84$ grid steps otherwise.
For a path $\Gamma$, Appendix~\ref{sec:graph-application} assigns
the costs in \eqref{eq:bridge} to its vertices, edges and ends.
Write $\widehat{\mathcal C}(\Gamma)$ for the resulting path cost and
$C_\varnothing$ for the cost of the empty path. To allow for
rounding and numerical integration, we use the adjusted path cost
$\mathcal C(\Gamma)=\widehat{\mathcal C}(\Gamma)-\delta$, with
$\delta$ as in \eqref{eq:rounding-margin}.

The minimum adjusted path cost $M$ over all paths bounds $J_*$ from
below. To locate the switches, we test whether a path extends
beyond both ends of $[-7.50,7.50]$ and satisfies the spacing and
risk bounds in \exteqref{eq:passing} on every gap meeting this
interval. A path passes if it meets all these conditions.
Let $J_{\mathrm{fail}}$ be the minimum adjusted path cost over failing
paths, including the empty path. Algorithm~\ref{alg:ordered-path}
gives
\begin{equation}\label{eq:finite-bellman}
 M=\min\big\{C_\varnothing,\min_v
 (V^{\mathrm{fwd}}(v)+c_{\mathrm{right}}(v))\big\}-\delta .
\end{equation}
Reflection preserves costs, so the backward value at each vertex
equals the forward value at its reflection. By Theorem~\ref{thm:path},
one forward sweep therefore gives the least path cost $\widehat{\mathcal C}$ of
a path with any specified endpoint or edge. We take the minimum over the empty
path and all endpoints and edges that violate a test, then subtract
$\delta$ to obtain $J_{\mathrm{fail}}$.

\begin{prop}[The two path minima, computer-assisted]\label{prop:two-minima}
Every rounded list is a directed path in the finite graph above, and
its expected adjusted path cost is at most $\int_{-20}^{20}H\,dG$. The two minima are
\[
 M=0.1665333834297198835\quad\text{and}\quad J_{\mathrm{fail}}=0.1670340399629289185 .
\]
\end{prop}
\begin{proof}
By Appendix~\ref{sec:site-choices}, the segment from the risk center of
a Type~1 site to its test action lies in $\{e\le0.12\}\subset\{e\le0.34\}$.
Thus distinct sites have test actions in different components, more
than $3.60$ apart. If either site is Type~1, their unweighted
risks sum to at most $0.12+0.34$. Since $\mathcal B_1(d)>0.476$
on $[3.60,4.20]$ by \exteqref{eq:site-binary}, \eqref{eq:pair-support}
forces their spacing to exceed $4.20$. Rounding changes a gap
by less than one grid step, giving the required minimum separations
of $72$ and $84$ grid steps. Appendices~\ref{sec:site-choices}
and~\ref{sec:path-gap} verify the hypotheses of \eqref{eq:bridge},
and Appendix~\ref{sec:graph-application} bounds the increase in
expected cost by $\delta$. Section~\extref{sup:paths} evaluates
the two minima.
\end{proof}

For fixed $V$ let $p$ be the probability of passing all tests.
The adjusted path cost is at least $M$ on every draw and at least
$J_{\mathrm{fail}}$ on failure. Since Proposition~\ref{prop:two-minima}
bounds its expectation by $\int_I H\,dG\le J(V,g)$, we obtain
\begin{equation}\label{eq:path-probability}
 M+(1-p)(J_{\mathrm{fail}}-M)\le J(V,g)\quad\text{so}\quad
 p\ge \frac{J_{\mathrm{fail}}-J(V,g)}{J_{\mathrm{fail}}-M}.
\end{equation}
Thus $J_*\ge M$. If $J(V,g)<J_{\mathrm{fail}}$, some rounding
passes all tests at once. For policies of cost at most $U_0$,
$p>0.2231$ and the four nonnegative terms in \eqref{eq:excess-cost}
sum to less than $0.000389$.

\subsection{From risk centers to central switches}\label{sec:central-switches}

The tests constrain the rounded sites. To locate the switches
we return to the risk centers, where $e'(m)=0$ makes $s=m$
stationary for the statewise cost at $x=m$. We first recover the
spacings between centers from a single path that passes all tests.

\begin{thm}[Location of the risk centers]\label{thm:path-localization}
Suppose $J(V,g)<J_{\mathrm{fail}}$, where $g$ is the fitted estimator
for $V$. There is a risk center below $-7.50$ and another
above $7.50$. If $m_1<m_2$ are consecutive centers and
$[m_1,m_2]$ meets $[-h,h]$, the following bounds hold.
\begin{equation}\label{eq:center-spacing}
\begin{array}{c|cccc}
 h&0&4.75&6&7.50\\\midrule
 m_2-m_1 &(6.10,7)&(6.03,7.35)&(6.02,7.35)&(5.70,7.70)\\
 \max\{e(m_1),e(m_2)\}\ \le &0.11&0.11&0.13&0.17
\end{array}
\end{equation}
Every center $m$ with $|m|\le10.90$ has risk at most $0.11$.
On either side, the first center $m$ outside $[-7.50,7.50]$ has
risk at most $0.13$ if $|m|\le11.85$.
\end{thm}
\begin{proof}
By \eqref{eq:path-probability} we can fix a rounding of the sites
of $g$ that passes all tests.
The inward shift and rounding preserve order. Since $0$ and
$\pm h$ are grid points, a center in $[0,h]$ has its rounded
test action in $[0,h]$, and similarly on the left. Thus the first and
last vertices come from centers below $-7.50$ and above $7.50$,
respectively. Only sites at the ends of the list were omitted,
so every pair in \eqref{eq:center-spacing} gives a tested edge.

For $m_1\le0\le m_2$, \exteqref{eq:passing} requires two Type~1
sites whose test actions are $123$ to $137$ grid steps apart. Both risks at the centers are
therefore at most $0.11$, and the unrounded site spacing $d$
satisfies $6.10<d<6.90$. By Appendix~\ref{sec:site-choices},
$|m-z|\le2|\tau(z)|/19\le |z|/76$. Undoing both shifts adds at
most $d/76$, giving $6.10<m_2-m_1<7$. For centers on the same
side of zero the two shifts have opposite effects on the spacing.
Section~\extref{sup:spacing} gives the remaining spacing and risk bounds.
\end{proof}

\begin{cor}[Centers nearest the origin]\label{cor:middle-centers}
Under the hypotheses of Theorem~\ref{thm:path-localization},
$[-7.50,7.50]$ contains two or three centers, including a positive
and a negative one. Choose a center $m_0$ nearest zero. Then
$|m_0|<3.50$, both adjacent spacings lie in $(6.03,7.35)$ and
both neighbors have modulus below $10.85$. The risk at $m_0$
and at each neighbor is at most $0.11$.
\end{cor}
\begin{proof}
By \eqref{eq:center-spacing} each gap containing zero has length
less than $7$. Thus there are centers of both signs in the interval
and $|m_0|<3.50$, even if zero is itself a center. Four centers
would span more than $3(5.70)>15$. Both gaps adjacent to $m_0$
meet $[-4.75,4.75]$, so the column for $h=4.75$ gives the spacing
and risk bounds. Each neighbor lies within $3.50+7.35=10.85$ of zero.
\end{proof}

To prove that consecutive centers share a single switch, we
must exclude both an intermediate branch and a third action
that minimizes only at the switch. Section~\ref{sec:short}
compares each intermediate action with both centers. The argument
uses only the estimator and is independent of the law of $X$.

\begin{thm}[One switch between two risk centers]\label{thm:single-switch}
With standard Gaussian noise and $a=0.04$, let $g$ be an estimator
of at most linear growth. Suppose $m<n$ satisfy
$e_g'(m)=e_g'(n)=0$ with both risks at most $0.17$ and $d=n-m\le8.06$,
so $m$ and $n$ are risk centers. On
$[m,n]$ every best response has exactly one switch, with exactly
two minimizing actions at the switch. Each minimizing action on
$[m,n]$ lies within $0.59$ of $m$ or $n$ and has risk below $0.31$.
If $5.70\le d\le7.70$, the switch lies within $0.45$ of $(m+n)/2$
and the risks of all minimizing actions are below $0.27$. In this
range, any minimizing action within $0.59$ of a center of risk
at most $0.11$ is within $0.43$ of that center.
\end{thm}

\begin{thm}[Central branches of a best response]\label{thm:central-branches}
Under the hypotheses of Theorem~\ref{thm:path-localization}, let
$f$ be a best response to $g$. Take the first risk center outside
$[-7.50,7.50]$ on each side. Between these two exterior centers
$f$ has four or five consecutive branches, one through each center
$m$ with $f(m)=m$. Each branch is analytic and strictly increasing,
with $0<f'<0.266$ up to its one-sided limits. At each switch
exactly two actions minimize the cost. Every jump exceeds $5.03$,
and the two jumps flanking $m_0$ in Corollary~\ref{cor:middle-centers}
exceed $5.43$. Every optimal sender has a nondecreasing
version with these properties.
\end{thm}
\begin{proof}
By \eqref{eq:center-spacing}, each consecutive pair has spacing
$5.70<d<7.70$ and both risks are at most $0.17$. At each center
$m$ the unique minimizing action is $m$ (Section~\ref{sec:short}).
Theorem~\ref{thm:single-switch} gives one switch per gap, so the
two exterior centers and the two or three interior ones give
four or five branches. On each branch $e(f(x))<0.27$, hence
$e''(f(x))>1.031-3(0.27)=0.221$ by Lemma~\ref{lem:separation-test}
and \exteqref{eq:mills-tests}. Inverting $x=s+e'(s)/(2a)$
in \eqref{eq:station} gives an analytic branch with
$0<f'=0.08/(0.08+e''(f))<0.266$ up to both ends.

Each pair includes a center in $[-7.50,7.50]$ with risk at most
$0.11$, so Section~\ref{sec:contact-slopes} gives a jump greater
than $5.03$. At either switch flanking $m_0$, let $h_1,h_2$ be
the distances to the two centers. Both risks are at most $0.11$,
so the limiting actions differ from their respective centers by
at most $0.098h_1$ and $0.098h_2$. Since $h_1+h_2=d>6.03$, the
jump is at least $0.902d>5.43$. Finally, $J_*\le J(f_0,g_{f_0})<J_{\mathrm{fail}}$,
and every optimal sender agrees almost surely with a best response
to its fitted estimator by Section~\ref{sec:contacts}.
\end{proof}

\subsection{Proofs of Theorems A and B}\label{sec:final}

Fix a minimizing sender and its fitted estimator $g$
(Section~\ref{sec:model}). Take the nondecreasing version $f$ in
Theorem~\ref{thm:central-branches}. Work outward from $m_0$ in
\emph{outward coordinates}, keeping $(x,s)$ on the right of $m_0$ and
reflecting to $(-x,-s)$ on the left. Extend each exterior
branch to its next switch. Let $m$ be the center of the current
branch. If the branch has mean action below
$17$ and a center $n>m$ satisfies $n-m\le8.06$ and $e(n)\le0.17$,
append the branch through $n$ and repeat. Otherwise stop on that
side. Proposition~\ref{prop:retain} shows that we add at most two
branches per side.

Let $I$ now be the interval between the two stopping switches.
By Theorem~\ref{thm:neighbors}, fitting each branch separately
and adding the overlap penalties for adjacent pairs gives a lower
bound on $J_I(f)$. Using \eqref{eq:recon-33} and the refitting
bound in Lemma~\ref{lem:refit}, Appendix~\ref{app:branch-costs}
verifies the hypotheses of Proposition~\ref{prop:local}. This
splits the bound relative to $J_0=0.16691$ into contributions
at the interior switches and the two ends.

Let $\mu$ be the action measure on $I$. We apply
Theorem~\ref{thm:continuation} to both tails, using the positive
part of $g-g_\mu$ on the right and its negative part on the left.
This counts the excess error on $I$ exactly once. By
\eqref{eq:ray-credit} and \eqref{eq:bellman-terminal}, the loss
at each end is at most $1.46\times10^{-6}$ plus a correction
$h_{\mathrm{end}}$ for the mass of the last group. Since that
group has mean action at least $7.30$, the last pair contributes
at least $h_{\mathrm{end}}$ by \eqref{eq:edges-bound}. All
remaining pair contributions are nonnegative. Dropping them
after adding the tail bounds to \eqref{eq:local-total} gives
\[
 J_*\ge J_0-2(1.46\times10^{-6})=0.16690708 .
\]
Together with the upper bound in Section~\ref{sec:upper}, this
already places the cost of the feasible policy within $0.01\%$ of
the minimum. We now sharpen the lower bound by exploiting the
restrictions that this estimate imposes on the spacing of
successive mean actions.

The feasible cost exceeds the preliminary bound by less than
$15.231\times10^{-6}$. By \eqref{eq:short-spacing-cost}, any
pair with mean actions at distance at most $6.4$ would alone
contribute more than this difference. With all spacings greater
than $6.4$, the proof of Theorem~\ref{thm:spacing-surplus}
identifies three consecutive pairs contributing at least
$2.02\times10^{-6}$ in total after both end corrections.
Restoring this amount gives
\[
 J_*\ge 0.16690708+2.02\times10^{-6}=0.1669091 .
\]
This completes the proof of Theorem~\ref{thm:main}. The remaining terms in
\eqref{eq:joint-stability} bound deviations from the predicted
actions, spacings and switches of Section~\ref{sec:stability}.

\paragraph{The shape of an optimal sender.}
By \eqref{eq:center-spacing} and the rule for appending branches,
the center of every retained branch has risk at most $0.17$.
Lemma~\ref{lem:slope-separated} and the proof of
Proposition~\ref{prop:retain} therefore give
$0<f'<0.041+0.033(0.17)<0.047$. To pass from the spacing
between two mean actions to the jump at their shared switch,
subtract the distances from the means to the two limiting
actions. Section~\extref{sup:spacing} bounds the sum of these
distances by $0.047(8.26)$. Thus every jump between retained
branches exceeds $6.4-0.047(8.26)>6.01$, proving
Theorem~\ref{thm:optimal-shape}.
Since exactly two actions minimize at each central switch,
Corollary~\ref{cor:switch-response} gives a first-order contraction
of simultaneous shifts in their ranks. By Proposition~\ref{prop:rigidity},
agreement with a polynomial on a set of positive probability
would force $f$ to be affine, contradicting the jumps. Thus $f$
differs from the piecewise polynomial policy $f_0$ almost surely.

\paragraph{Near-optimal policies.}
Consider any policy $(V,\tilde g)$ with cost at most $U_0$.
Fit $g$ to $V$ and let $f$ be a best response to $g$. Since
$J(V,g)\le U_0<J_{\mathrm{fail}}$, Theorem~\ref{thm:central-branches}
gives three or four central switches $x_j$ of $f$. Write
$\ell_j=f(x_j-)$, $r_j=f(x_j+)$ and $\Delta_j=r_j-\ell_j$.
To measure how far $V$ crosses each jump, let $m_j$ be the expected
fraction of $[\ell_j,r_j]$ between $V$ and $f(X)$, as in
Theorem~\ref{thm:mistakes}. By Section~\extref{sup:spacing} every
$\Delta_j$ exceeds $5.34$, and the two jumps flanking a
center nearest zero exceed $5.67$. With $p$ the density of $Y$, fitting saves
the first term below by \eqref{eq:ortho}, and taking a best
response saves at least the second by \eqref{eq:regret}.
Since $J(f,g)\ge J_*$, Theorem~\ref{thm:main} gives
\[
 \int p(\tilde g-g)^2\,dy+\frac{0.04}{2\gamma(0)}
            \sum_j \Delta_j m_j^2
 \le J(V,\tilde g)-J_* <0.000013211
 \quad\text{so}\quad
 \left(\sum_j m_j^2\right)^{1/2}<0.00321 .
\]
A full crossing occurs if $X<x_j$ and $V\ge r_j$, or if
$X>x_j$ and $V\le\ell_j$. The fraction is then one, so the
probability of a full crossing at $x_j$ is at most $m_j<0.321\%$.
Since consecutive central switches are more than $5$ apart,
Section~\extref{sup:spacing} bounds the sum of shifted densities
in Theorem~\ref{thm:mistakes} and obtains $\sum_jm_j<0.00500$.
By the union bound, the probability of crossing at least one
central switch completely is below $0.50\%$.

\paragraph{Reproducing the calculations.}
Run \texttt{python3 checks/Supplement.py} with Python 3.12,
assertions enabled and \texttt{python-flint} 0.9.0. Following the
supplement in order, the program bounds the cost of $f_0$ in
Section~\extref{sup:policy}, computes the Bellman minima and
spacing bounds in Section~\extref{sup:bellman}, and verifies
Lemma~\ref{lem:pair-test} on the two domains in Section~\extref{sup:pairs}.
The file \texttt{Verification.txt} gives the expected output.

\section*{Declaration of AI-assisted research and writing}
The authors formulated the research objectives, conducted the literature
review, and determined the scope and direction of the work. OpenAI's Codex
was used to assist in developing and refining mathematical arguments,
deriving and verifying bounds, particularly in the supplementary material,
implementing numerical verification procedures, formalizing proofs in Lean,
and improving the organization, clarity, and consistency of the manuscript.
The authors take full responsibility for the results and content of the paper.

\markright{References}

\clearpage
\appendix
\markright{Details of the Gaussian comparison}
\section{Local cost bounds near a site}\label{sec:site-choices}

Fix an estimator $g$ as in Section~\ref{sec:risk-diagnostics} and write $e=e_g$.
When a minimizing action lies near a site $z$, we can bound
$H(x)=\min_s\{a(x-s)^2+e(s)\}$ even if $x$ is far from $z$.
The bound uses the slope $e'(z)$ of the full risk and the weighted
risk $\xi=\E[\rho(Z)(g(z+Z)-z)^2]$ from Section~\ref{sec:accurate-actions}.

\paragraph{Choosing the site.}
The condition $e'(z)=-2a\tau(z)$ makes $s=z$ stationary for the
statewise cost at $x=z-\tau(z)$. When $\tau\equiv0$ we take the risk
center $m$ since $e'(m)=0$. For an inward shift let $\tau$ be
continuous with $\tau(0)=0$ and $v\tau(v)\ge0$. Suppose $e(m)<P$
and $e''\ge\kappa>0$ wherever $e\le P$. By reflection assume $m\ge0$.
Let $v$ move left from $m$ until $v=0$ or $e(v)=P$. Along this
segment $-e'(v)\ge\kappa(m-v)$. Integrating
$2e'e''\le2\kappa e'$ from $v$ to $m$ gives
$e'(v)^2\ge2\kappa(e(v)-e(m))$. If
$2\kappa(P-e(m))>4a^2\|\tau\|_\infty^2$, then $-e'(v)\ge2a\tau(v)$
when $e(v)=P$. If $v$ reaches zero first, the same inequality
holds since $\tau(0)=0$. At $m$ the reverse inequality holds, so
continuity gives a first $z$ with $-e'(z)=2a\tau(z)$ and
$|m-z|\le2a|\tau(z)|/\kappa$.

\begin{lem}[Local cost from a risk bound]
Fix $a,d_0,\bar C>0$ and set $h=x-z$. Suppose that whenever
$H(x)<\bar C$, each minimizing action $s=z+u$ with $|u|\le d_0$
satisfies
\[
 |u|\le T\quad\text{and}\quad
 e(z+u)-u e'(z)+au^2\ge W(|u|,\xi),
\]
where $T\ge0$ and $W(\cdot,\xi)$ is bounded below on $[0,T]$
for each $\xi$. For a fixed cap $L$ set
\begin{equation}\label{eq:localsite}
 \underline h_z(x)=ah^2+\min\left\{L,\,
   \inf_{0\le t\le T}[W(t,\xi)-2a|h+\tau(z)|t]\right\}.
\end{equation}
Then $H(x)\ge\min\{\bar C,\underline h_z(x)\}$ whenever a minimizing
action lies within $d_0$ of $z$. For the rounding argument in
Appendix~\ref{sec:graph-application}, regard $x,z,\xi$ as independent
variables with $T,L$ fixed. Both $\underline h_z$
and $\min\{\bar C,\underline h_z\}$ are concave in $\xi$ if $W(t,\cdot)$
is concave for each $t$. Each bound becomes
concave in $x$ after subtracting $ax^2$, and in $z$ after subtracting
$az^2$ on intervals where $\tau$ is affine.
\end{lem}
\begin{proof}
When $H(x)<\bar C$, expanding the control cost gives
$H(x)\ge ah^2+W(|u|,\xi)-2a(h+\tau(z))u$ since $e'(z)=-2a\tau(z)$.
For fixed $u$, this bound inherits concavity in $\xi$ from $W$.
Subtracting $ax^2$ makes it affine in $x$, and subtracting $az^2$
makes it affine in $z$ wherever $\tau$ is affine. Minimizing over
the two signs of $u$ gives the absolute value in \eqref{eq:localsite}.
The infimum over $|u|\le T$ is finite since $W$ is bounded below.
Taking this infimum and imposing the caps $ah^2+L$ and $\bar C$
preserve all three concavity properties.
\end{proof}

\paragraph{Full and weighted risks.}
At a Type~2 site, $z=m$ and $\rho\equiv1$, so $\xi=e(m)$. If
$e''+\omega^2(e-\alpha)\ge0$ with $\omega>0$ and
$0\le t\le T\le\pi/\omega$, apply \eqref{eq:risk-comparison} to
$e(m\pm v)-\alpha$ on $[0,t]$ with $\psi(v)=\sin(\omega(t-v))/\omega$.
Since $e'(m)=0$, we may take
$W(t,\xi)=\xi+at^2+(\alpha-\xi)(1-\cos(\omega t))$.
At a Type~1 site $e'(z)$ need not vanish, so we use the
identity \eqref{eq:pooled-band} for $e(z+u)-ue'(z)$.
For $0<t\le T$ suppose it holds with $b=b(t)$ and
$\int U^2\phi/\Lambda\,dy\le I_\rho(t)$. Since $\rho$ is even,
reflection gives the same integral for $-t$. Dropping the last
square in \eqref{eq:pooled-band} gives
$W(t,\xi)=b(t)\xi+(1+a-I_\rho(t))t^2$ for both signs.
Set $W(0,\xi)=\xi\le e(z)$. If $b,I_\rho$ are bounded on $(0,T]$,
then $W(\cdot,\xi)$ is bounded below on $[0,T]$.

With $c=0.34$, $\bar C=0.48$, $d_0=2$ and $L=0.31$,
Section~\extref{sup:weighted} verifies the Type~1 shift condition,
giving $e\le0.12$ between $m$ and $z$ and $|m-z|\le2|\tau(z)|/19\le|z|/76$.
For both types it gives polynomials $W$ for which $\underline h_z(x)$
exceeds $-0.01$ everywhere, $c$ for $|x-z|\ge3.50$ and $\bar C$ for $|x-z|\ge4$.

\section{Cost bounds between sites}\label{sec:path-gap}

If a state $x\in I$ lies in a gap and $H(x)$ falls below $\bar C$ and both local
bounds, we show that every minimizing action lies in that gap.
We can then compare it with both endpoints as in Section~\ref{sec:continuum}.

\begin{lem}[Location of a minimizing action]
For $0<c<\bar C$, choose one site per connected component of $\{e\le c\}$
and retain a finite list. Suppose the components have diameter
at most $d_0>0$ and are at least $\sqrt{\bar C/a}$ apart, with
$ad_0^2\ge\bar C-c$. Assume the bound in Appendix~\ref{sec:site-choices}
holds when a minimizing action lies within $d_0$ of a site,
and $\underline h_z\ge\bar C$ on $I$ for each omitted site $z$.
If $x\in I$ satisfies $H(x)<\bar C$ and $H(x)<\underline h_z(x)$
at each incident site $z$, then every minimizing action $s$ lies
in the same interval as $x$ and satisfies $e(s)>c$.
\end{lem}
\begin{proof}
By the local bounds, $s$ is farther than $d_0$ from every incident
or omitted site. If $e(s)\le c$, its component contains a site
within $d_0$ of $s$. This site must be retained and lie beyond
an incident site in another component. The separation of the
components then gives $a(x-s)^2\ge\bar C$, a contradiction.
Thus $e(s)>c$ and $|x-s|<\sqrt{(\bar C-c)/a}\le d_0$, so
no incident site can lie between $x$ and $s$.
\end{proof}

\paragraph{Radii for the Bellman comparison.}
At each incident site $z_i$, suppose we have upper bounds
$\xi_i(\rho)$ on the risk for a family of even weights $\rho$.
Projecting $g(y)$ onto the segment joining $z_i$ and $s$
preserves these bounds. Let $p_i$ be the projected risk at $s$.
Measuring observations from $z_i$ toward $s$ gives targets $0$
and $d=|s-z_i|$. With densities $w\rho\phi$ and $\phi(\cdot-d)$,
$w>0$, the minimum weighted squared error satisfies
\[
 B_{\rho,w}(d)\le w\xi_i(\rho)+p_i
 \quad\text{so}\quad
 p_i\ge P_i(d):=\sup_\rho\sup_{w>0}\{B_{\rho,w}(d)-w\xi_i(\rho)\}.
\]
Only the projection on the side of $s$ containing $g(y)$ can
differ from $s$, so $\sum_i p_i\le e(s)$ by
Lemma~\ref{lem:adjacent-projections}. Suppose
$P_i(d)\ge\min\{\bar C,b_i-\lambda d\}$ for $d>d_0$,
with $b_i\ge c$ and $\lambda>0$. The local bound excludes
$d\le d_0$. Since $p_i\le e(s)\le H(x)<\bar C$, we obtain
$p_i\ge b_i-\lambda d$. This line reaches $c$ at
$d=(b_i-c)/\lambda$, so any $0\le R_i\le(b_i-c)/\lambda$
gives $p_i\ge c+\lambda(R_i-d)$ as required in Section~\ref{sec:continuum}.

For $0<\rho\le1$, the integrand for $B_{\rho,w}(d)/d^2$
in the two-target formula of Section~\ref{sec:risk-diagnostics}
has reciprocal
\begin{equation}\label{eq:weight-transfer}
 \frac1{w\rho(y)\phi(y)}+\frac1{\phi(y-d)}
 =\frac1{w\phi(y)}+
 \frac{1+(\rho(y)^{-1}-1)e^{dy-d^2/2}/w}{\phi(y-d)} .
\end{equation}
If the last numerator is at most $1+r$, comparison with
\eqref{eq:pair-support} gives $B_{\rho,w}(d)\ge\mathcal B_{w(1+r)}(d)/(1+r)$.
Section~\extref{sup:gaps} verifies the separation and slope
conditions and gives the radii used in Appendix~\ref{sec:graph-application}.

\section{The Bellman comparison on a finite grid}\label{sec:graph-application}

Section~\ref{sec:localization} rounds the list $\Gamma_g$ in
\eqref{eq:bridge} to a random path on a finite graph. The least
path cost cannot exceed the expected cost of the rounded path.
We show that this expectation is at most $\int_I H\,dG$ plus
a margin independent of the number of sites.

Use the same uniform draw to round all positions $z_i$ to a grid of
step $\eta$. Independently round each risk bound $\xi_i$ to one of
the two neighboring values for its type. In both cases choose the
probabilities to preserve the mean. A vertex records the rounded
position $\widehat z_i$ and a label specifying the type and rounded
risk bound $\widehat\xi_i$.
Give each vertex a positive weight. If site $i$ rounds to a vertex
of weight $W_i$, use $w_i=\E W_i$ in Theorem~\ref{thm:path}.
Here $\E$ averages only over rounding.

\paragraph{The cost at a fixed state.}
In the simpler rule following \eqref{eq:gap-lower-bound}, a gap
of length $d=z_j-z_i$ is \emph{capped} if
$d\le R_i+R_j+(2c-\bar C)/\lambda$, in which case $m\ge\bar C$ and
the interior distance term is redundant.
Only uncapped gaps include the term
$c+a\operatorname{dist}(x,I_{ij})^2$, where $I_{ij}=[z_i+R_i,z_j-R_j]$.
Assume $(2c-\bar C)/\lambda\ge\eta$ and spacing at least $s>\eta$
before and after rounding. In \eqref{eq:localsite} take $L+a\eta^2<c$
and $\tau$ affine on each grid cell. Assume each local bound is
concave in $\xi_i$ and at least $c$ at distances $\ge s-\eta$.

First fix the radii and the set of capped gaps. At each $x$ choose
one term attaining the minimum. The new minimum cannot exceed
the value of this term after rounding. If a site can reach or
cross $x$, it stays within $\eta$ of $x$ and its local bound
is at most $L+a\eta^2<c$.
All other sites are at least $s-\eta$ away, so this bound
remains the minimum. Otherwise the incident sites do not change.
By concavity, rounding $\xi_i$ at fixed position cannot raise the
expected local bound. Since $\underline h_{z_i}(x)-az_i^2$ is concave in $z_i$ on
the cell (Appendix~\ref{sec:site-choices}), rounding $z_i$ raises
the expectation by at most $a\Var(\widehat z_i)\le a\eta^2/4$.

For an uncapped gap write the projection of $x$ onto $I_{ij}$ as
a convex combination of its endpoints. They remain ordered because
$|I_{ij}|>\eta$ and rounding changes $d$ by less than $\eta$.
After rounding, the same combination has mean equal to the original
projection and variance at most $\eta^2/4$ by convexity of the square.
Using this point to bound the distance gives the same error
$a\eta^2/4$. On a half-line translate the projection with
its endpoint. Each vertex can now use a radius no larger than
that of any site rounding to it. Keep a gap capped only if every
gap rounding to it was capped. Otherwise require $I_{ij}\ne\varnothing$.
Reducing radii enlarges $I_{ij}$, and adding a term to the minimum
can only lower the bound.

\paragraph{Vertex and edge costs.}
Rounding the risk bound can change both factors in $W_i\widehat\xi_i$.
If the two risk levels have probabilities $p$ and $1-p$ given
$\widehat z_i$, then
$|\Cov(W_i,\widehat\xi_i\mid\widehat z_i)|=p(1-p)|\Delta W\,\Delta\xi|$,
where the differences are between these levels. At each vertex
subtract $W_i\widehat\xi_i$ and the largest $|\Delta W\,\Delta\xi|/4$
over its neighboring risk levels at the same position and type
(zero for a single level). Since $\E[\widehat\xi_i\mid\widehat z_i]=\xi_i$,
we subtract at least $w_i\xi_i$ in expectation.

The draw for positions affects both the rounded gap $D=\widehat z_j-\widehat z_i$
and the weight $W$ at either endpoint. Set $w=\E W$.
For each label assume the weight ratio at adjacent positions
is at most $1+\omega\eta$ in either direction. Then for $b\in\R$,
\begin{equation}\label{eq:rounding-moment}
 \E[W e^{b(D-d)}]\le w\exp\{\eta^2(b^2+2\omega|b|)/8\}.
\end{equation}
Given the label, $D-d$ has mean zero and range at most
$\eta$, and the range of $W$ is at most $\omega\eta$ times its
conditional mean. The absolute covariance is at most a quarter
of the product of the ranges. Thus for
$\psi(b)=\log\E[W e^{b(D-d)}]$ we have
$|\psi'(0)|=|\E[W(D-d)]|/w\le\omega\eta^2/4$.
Since $\psi''(b)$ is the variance of $D-d$ under weights proportional
to $W e^{b(D-d)}$, it is at most $\eta^2/4$, proving \eqref{eq:rounding-moment}.

Measure $y$ from the midpoint of the gap. At each endpoint write
$\ell=\rho\phi>0$, with $\rho$ the observation weight for its
type measured relative to that endpoint. Put
$\vartheta(d)=\log(d^2\ell(y\pm d/2))$ and $b=\vartheta'(d)$,
using $+$ on the left and $-$ on the right.
Assume $\vartheta''\le\kappa/4$ between $d$ and $D$, with
$\kappa\ge0$. Choose $M(D,y)$ so that for both endpoints and
every $d$ that can round to $D$,
\begin{equation}\label{eq:damp}
 0\le M(D,y)\le \exp\{-\eta^2(b^2+2\omega|b|+\kappa)/8\}.
\end{equation}
Since $\vartheta(D)\le\vartheta(d)+b(D-d)+\kappa\eta^2/8$,
\eqref{eq:rounding-moment} gives
$\E[M W e^{\vartheta(D)}]\le w e^{\vartheta(d)}$.
The overlap integrand in \eqref{eq:bridge} is $uv/(u+v)$ applied
to the two values of $w e^{\vartheta(d)}$. Multiplying both inputs
by $M$ multiplies the integrand by $M$. By concavity and monotonicity,
its expected value after this reduction is at most the original
integrand. Thus no error accumulates over the edges.

To bound the integral from finitely many values, assume the reduced
integrand $K$ is integrable on $\R$, analytic with uniform decay in
$|\Im z|\le t$ for some $t>0$ and satisfies $|K(y+\mathrm{i}s)|\le B K(y)$ there.
For $h>0$ and finite $\mathcal I\subset\mathbb Z$,
\[
 \frac{h}{1+2B/(e^{2\pi t/h}-1)}
       \sum_{j\in\mathcal I}K(jh)\le\int_\R K(y)\,dy .
\]
Each horizontal integral of $|K|$ is at most $B\int_\R K$.
The bound follows from~\cite[Theorem~5.1]{trap} by omitting
nonnegative terms from the trapezoidal sum.

\begin{prop}[Rounding margin for a path]\label{prop:grid-transfer}
Under the preceding hypotheses, use a mesh on $I$ of maximum step
$h_x$ containing all rounded test actions in $I$. Integrate the piecewise
linear basis functions of the mesh against $G$ and round down to nonnegative
mesh weights of sum $W_{\mathrm{tot}}$.
Compute the path cost $\widehat{\mathcal C}$ using these weights,
lower bounds on the statewise costs at the mesh points and reduced overlaps, and the vertex
corrections. If the statewise cost bounds at the mesh points are at least $-q$ with $q\ge0$, then
\begin{equation}\label{eq:rounding-margin}
 \E\widehat{\mathcal C}-\delta\le\int_I H\,dG
 \quad\text{where}\quad
 \delta=q(1-W_{\mathrm{tot}})+a(\eta^2+h_x^2)/4 .
\end{equation}
\end{prop}
\begin{proof}
On each mesh cell the minimum minus $ax^2$ is concave by
Appendix~\ref{sec:site-choices} and
$\operatorname{dist}(x,I_{ij})^2-x^2=\inf_{t\in I_{ij}}(t^2-2xt)$.
At a site the local bound is smallest on both sides.
Interpolation thus adds at most $ah_x^2/4$, as for $ax^2$.
The omitted mass is at most $1-W_{\mathrm{tot}}$, so the cost rises
by at most $q(1-W_{\mathrm{tot}})$. Combine these errors and the
position error $a\eta^2/4$ with the vertex and edge bounds in
\eqref{eq:bridge}.
\end{proof}

Assign mesh points at rounded sites to vertices, interior mesh points and overlaps to edges,
and exterior mesh points to the two ends. The empty path costs
$C_\varnothing=cW_{\mathrm{tot}}$ before adjustment. In an uncapped
gap $u\to v$ with zero overlap lower bound, suppose each local
bound is at least $c$ beyond its radius and at least $\bar C$
within the opposite radius. The exterior bounds then differ from
$c$ on disjoint parts of the gap, so the edge costs
$c_{\mathrm{right}}(u)+c_{\mathrm{left}}(v)-C_\varnothing$.
If such $u$ form a growing prefix as $v$ advances,
Algorithm~\ref{alg:ordered-path} can use a running minimum of
$V^{\mathrm{fwd}}(u)+c_{\mathrm{right}}(u)$.

\paragraph{Recovering the original spacing.}
Fix a consecutive pair. Let $F(n)$ bound the adjusted path cost from
below whenever $D=n\eta$. Extend $F$ linearly between integers.
The common draw preserves the mean and rounds $d/\eta$ to adjacent
integers, so $F(d/\eta)=\E F(D/\eta)\le\int_I H\,dG$ by
Proposition~\ref{prop:grid-transfer}. Sections~\extref{sup:arithmetic}--\extref{sup:spacing}
verify the hypotheses, compute both minima in Proposition~\ref{prop:two-minima}
and test two spacing bounds.

\section{Continuation of the central branches}\label{app:passage}
For a fixed estimator we prove that a best response switches exactly
once between the two centers of Theorem~\ref{thm:single-switch}.
At each end of the list in Theorem~\ref{thm:central-branches}, we
do not know whether another center lies nearby. We use optimality
to locate the next switch and decide whether to include another branch.

\subsection{Risk derivatives and action displacements}\label{sec:contact-slopes}

Let $g$ be an estimator of at most linear growth and $Z\sim N(0,1)$.
Relative to a reference action $m$, write $x=m+h$ for the state
and $s=m+t$ for the action. Put $g_m(v)=g(m+v)-m$,
$E(t)=e_g(m+t)=\E[(g_m(t+Z)-t)^2]$ and $e_0=E(0)$.
To study the left side we reflect all coordinates about $m$.

\begin{prop}[Risk derivative near a risk center]\label{prop:contact-moments}
Suppose $E'(0)=0$ and $e_0\le0.17$. Then
$E'(t)/t>0.5223+3.68(0.17-e_0)$ for $0<t\le0.59$,
$E'(t)>0.308$ on $[0.59,1.10]$ and $E'(1.10)>0.4226$.
\end{prop}
\begin{proof}
Compare $E'(t)$ and $E'(0)$ at the same observation $t+z$. Put $z=Z$, $u=t^2$,
$\chi=\phi(t+z)/\phi(z)=e^{-tz-u/2}$ and $w=g_m(t+z)$.
With $b=(1-u/2)^2$, $C_2=z+(3t-bz)\chi$ and
$C_1=1+tz-b\chi$, differentiation at fixed observation gives
\[
 t(E'(t)-bE'(0))+(3+b)ue_0=2u+t\E(C_2 w^2-2C_1 w).
\]
For $0<t\le1.10$ we have $C_2\ge2.4t\chi$. If $z\ge0$ use $b\le1\le1/\chi$.
For $z<0$, summing the Taylor
series gives $e^{u/2}\le1+u/2+u^2/4$, so
$1/\chi-b\le e^{tz}(e^{u/2}-b)\le1.5u e^{tz}$.
Thus $C_2/(t\chi)\ge3-1.5e^{-1}$ since $(-tz)e^{tz}\le e^{-1}$.
Minimizing the quadratic in $w$ gives $-C_1^2/C_2$.
By \eqref{eq:major} with a polynomial $q$, it suffices to evaluate
moments of translated Gaussians. Section~\extref{sup:derivative}
gives $q$ and verifies the bounds.
\end{proof}

\paragraph{Displacement and cost.}
Let $m$ be a risk center with $e_0\le0.17$, so $E'(0)=0$.
For $a=0.04$ a minimizing action satisfies $E'(t)=0.08(h-t)$.
Thus for $0\le t\le0.59$, Proposition~\ref{prop:contact-moments}
gives $t\le0.133h$, or $t\le0.098h$ if $e_0\le0.11$.
For any $|t|\le0.59$ and $h\ge0$, Proposition~\ref{prop:translation}
gives the first inequality in
\[
 E(t)+a(h-t)^2\ge t^2-t^4+a(h-t)^2\ge0.0384\min(h,4.75)^2 .
\]
For the second, replace $t$ by $|t|$ and truncate $h$ at $4.75$.
The difference $(t-0.04h)^2+t^2(0.04-t^2)$ is nonnegative for
$t\le0.20$. Otherwise it is smallest at $h=4.75$, where it equals
$0.0001+(t-0.20)\{t-0.18-(t+0.20)t^2\}$. The factor in braces
is positive by concavity and its endpoint values.

\paragraph{Switch radii.}
Take two centers of risk at most $0.17$ and spacing $5.10\le d\le8.06$.
At a switch between them, suppose each limiting action lies within
$0.59$ of its center. Call the distances from the centers to the
switch the \emph{switch radii}. Neither reaches $4.75$ since
$0.0384(4.75)^2>0.17+a(8.06-4.75)^2$.
Testing a center of risk at most $P\le0.17$ and radius $h$
against the cost bound on the opposite side gives
\[
 0.0384(d-h)^2\le P+ah^2
 \quad\text{so}\quad h\ge\ell_P(d):=\sqrt{600d^2-625P}-24d .
\]
Both $\ell_P(d)$ and $d-\ell_P(d)$ increase with $d$.
If $d\ge5.70$ and $P=0.11$, then
$h/d\ge\ell_P(d)/d\ge\ell_P(5.70)/5.70>0.45$. Thus the jump is at least
$d-0.098h-0.133(d-h)>5.03$.

\subsection{One switch between two centers}\label{sec:short}

Orient the coordinates from a center $m$ of risk at most $0.17$
toward a minimizing action, so $t\ge0$. Suppose $h\le4.40$ or
an action of risk at most $0.17$ lies in that direction at distance
$3.60<d\le8.06$. Then
\[
 \text{either}\quad t<0.59\ \text{ and }\ E(t)<0.30
 \quad\text{or}\quad t>t_0:=3(4.03)/4 .
\]
For $t\le t_0$, testing $m$ gives $E(t)\le0.17+at(2h-t)$ in
the first case. In the second, averaging the costs at $0$ and $d$
with weights $1-t/d$ and $t/d$ gives $E(t)\le0.17+at(d-t)$ by
\eqref{eq:intermediate-action}. For $1.50\le t\le t_0$ the common
bound $0.17+at(8.80-t)$ contradicts the binary risk bound for $m$
and $m+t$. For smaller $t$, stationarity bounds $E'(t)$ from above.
Together with Proposition~\ref{prop:contact-moments} and
\eqref{eq:risk-comparison}, this excludes $0.59\le t\le1.50$ and
gives $E(t)<0.30$ for $t<0.59$, improved to $0.27$ if $3.60<d\le7.70$
(Section~\extref{sup:derivative}).

At $x=m$, testing $m$ bounds the minimizer's risk by $0.17$ and
its displacement by $\sqrt{0.17/a}<3.60$. Strict convexity
(Lemma~\ref{lem:gaussian-separation}) and $E'(0)=0$ make $m$
the unique minimizer. While the alternatives hold, at most one
minimizer per state lies within $0.59$ of $m$, again by strict
convexity. These minimizers trace an analytic branch by
\eqref{eq:station}. If an action above $m+t_0$ minimizes, local
boundedness, continuity of the cost and the gap between ranges give
a first such state. The left limit remains within $0.59$ of $m$,
and order precludes a return.

\begin{proof}[Proof of Theorem~\ref{thm:single-switch}]
By Lemma~\ref{lem:gaussian-separation}, $m,n$ are risk centers with
$d=n-m>3.60$. Both are fixed points, so order confines intervening
actions to $[m,n]$. A minimizer
at least $0.59$ from both centers, even in a tie, would leave two
gaps above $3D/4$ with sum at most $2D$, where $D=4.03$.
Proposition~\extref{prop:balance} with $w=2$ would require
$2\mathcal B_2(D)\le5(0.17)+aD^2<1.50$, although
$\mathcal B_2(D)>0.750$. Thus each minimizer lies within $0.59$
of one center. Order and uniqueness in each range give one switch
with exactly two minimizers. The preceding estimate gives risk
below $0.30$ for every minimizer, hence below $0.31$ as claimed.
For $5.70\le d\le7.70$ the risk is below $0.27$.
The distance from the switch to the midpoint is at most $d/2-\ell_{0.17}(d)$,
a convex function below $0.45$ at both endpoints. Thus both radii
are below $4.30$, giving displacement below $0.098(4.30)<0.43$
on a side of risk at most $0.11$.
\end{proof}

\subsection{Branch slopes from action separation}\label{sec:separated}

By \eqref{eq:station}, $f'(x)=2a/(2a+e''(f(x)))$ along a branch.
To bound the slope we estimate the risk curvature for the branch
alone and bound how much other actions can reduce it.
Consider an action distribution of finite second moment assigning
positive mass to an interval of width $w\le W$. Suppose the other
actions lie to its left or right at distances at least
$\Delta_-,\Delta_+>2W$, respectively. Let $e$ be the risk of the
full fitted estimator and $g_0$ the estimator fitted to this
interval alone. Fix $s$ in the interval. Under the restricted fit,
the action offset from $s$ given observation $s+z$ has mean
$\bar v(z)=g_0(s+z)-s$ and variance $u(z)=\bar v'(z)$ by \eqref{eq:score}.
Write $\bar u(s)=\E u(Z)$.

To bound $e''+\lambda e$ for $\lambda\ge5/4$, put
$q=z^2+\lambda-1$ and $D=z+2z/q$. For each gap $\Delta$ define,
with expectations at $z=Z$,
\begin{equation}\label{eq:slow-loss}
 I(T)=\E[q(D-T)_+]
 \quad\text{and}\quad
 I_\Delta(d)=(\Delta+d)I\big(\Delta-d-W^2/(4(\Delta+d))\big).
\end{equation}
With $\delta_\Delta=\E[q(D/2-\Delta)_+^2]
 +\sup_{0\le d\le W}(I_\Delta(d)-\lambda d^2)$, we claim
\begin{equation}\label{eq:slow-restricted}
 e''(s)+\lambda e(s)\ge 2-4\bar u(s)-\delta_{\Delta_-}-\delta_{\Delta_+}.
\end{equation}
\begin{proof}
For the interval alone, differentiation at fixed observation and
$\E[Z\bar v(Z)]=\bar u(s)$ give $2-4\bar u(s)+\E[q\bar v^2]$ on the left.
For either fit, \eqref{eq:kernel} gives $2$ plus the average of
$qv(v-D)$ over the posterior action offset $v$ and the noise $Z$.
We bound the loss from replacing part of the posterior by actions
on the right, reflecting actions and noise for the left.

Put $d=(-\bar v)_+$. For $D<W$ there is no loss, since $(b-v)(b+v-D)\ge0$ for
$b\ge\Delta>2W$ and $|v|\le W$.
For $D\ge W$ the posterior mean of $v(v-D)$ on the interval is
$u+\bar v^2-D\bar v\le W^2/4+d^2+Dd$. On $b\ge\Delta$ the minimum of
$b(b-D)$ is $\Delta(\Delta-D)-(D/2-\Delta)_+^2$. Thus the loss
at $z$ is at most $qF(D,d)+q(D/2-\Delta)_+^2$, where
$F(D,d)=[(\Delta+d)D-\Delta^2+W^2/4+d^2]_+$.

To average $F$, note that $d$ decreases with $z$ while $D$
increases, since $q^2D'=(z^2+\lambda-2)^2+4\lambda-5\ge0$.
The right derivative of $F$ in $d$ increases with $D$, from zero
to $D+2d$ when the bracket becomes positive. For two independent
draws from $q\phi/\lambda$, interchanging their $d$ values therefore
cannot decrease the sum of the two $F$ values. After the exchange,
each $D$ is paired with an independent $d$, so the mean over $D$
at fixed $d$ is $I_\Delta(d)/\lambda$.
Thus $\E[qF(D,d)]\le\E[qd^2]+\sup_{0\le v\le W}
\{I_\Delta(v)-\lambda v^2\}$. The two orientations select
opposite signs of $\bar v$, so the two terms $\E[qd^2]$ sum to $\E[q\bar v^2]$.
\end{proof}

\begin{lem}[Variance of a truncated Gaussian]\label{lem:tilted-tail}
For $W\sim N(0,\sigma_0^2)$ and $b>0$, let
$\mathcal V(c)=\Var(W\mid |W-c|\le b)$. Then $\mathcal V$
decreases for $c\ge0$ and $\mathcal V(0)\le b^2/(3+2b^2/(5\sigma_0^2))$.
\end{lem}
\begin{proof}
For independent draws $U_1,U_2$ from the centered truncation put
$m_2=\E U_1^2$, $m_4=\E U_1^4$. Relative to the uniform law on $[-b,b]$
the density decreases in $|u|$ even after weighting both laws by
$u^2$. Comparing second moments gives $m_4/m_2\le3b^2/5$.
Integration by parts with $u(b^2-u^2)$ gives
$b^2-3m_2=(b^2m_2-m_4)/\sigma_0^2$, proving the bound on $m_2$.

Translating $[c-b,c+b]$ back to $[-b,b]$ tilts the joint law by
$e^{-\lambda(U_1+U_2)}$, $\lambda=c/\sigma_0^2$. By reflection,
$\mathcal V(c)$ is the mean of $(U_1-U_2)^2/2$ weighted by
$\cosh(\lambda s)$, where $s=|U_1+U_2|$. Given $s$, the difference
has density proportional to $e^{-t^2/(4\sigma_0^2)}$ on
$|t|\le2b-s$, so its second moment decreases with $s$.
Increasing $\lambda\ge0$ gives more weight to larger $s$, since
$\partial_\lambda\log\cosh(\lambda s)=s\tanh(\lambda s)$ increases
with $s$.
\end{proof}

\begin{lem}[Branch slope from action separation]\label{lem:slope-separated}
For $X\sim N(0,25)$ and $a=0.04$, consider a branch of an optimal
sender through a risk center $m$ of risk $P\le0.17$. Suppose both
switch radii are at most $4.40$ and their sum is at most $R=8.76$.
If the gaps separating the branch's actions from the remaining
actions are at least $3.60$ and $4.75$ in either order, up to null
sets, then $\sup f'<0.041+0.033P$.
\end{lem}
\begin{proof}
By continuity and Section~\ref{sec:short} the branch stays within
$0.59$ of $m$ and has risk below $0.30$. Put $\bar s=\sup f'$
and $r=\min(\bar s,0.133)$. The slope and the displacement bound
of Section~\ref{sec:contact-slopes} give $w\le Rr<1.17$.
Take $W=1.17$ and $\lambda=5/4$. Since $I_\Delta$ integrates
the positive part of a convex quadratic in $d$, chords bound it
from above. Section~\extref{sup:slopes} gives
$\delta_{3.60}+\delta_{4.75}<0.032$. Thus \eqref{eq:slow-restricted}
and the slope formula require, with suprema over the branch,
\[
 2.048\le 0.08/\bar s+4\sup\bar u+\lambda\sup e .
\]
First bound $\bar u$ using only the width. At fixed $s$, a draw
from the posterior on the branch given $s+Z$ has total variance
$\bar u+\Var\bar v(Z)\le w^2/4$. Since $\E[Z\bar v(Z)]=\bar u$,
$\Var\bar v(Z)\ge\bar u^2$ and $4\bar u\le2(\sqrt{1+R^2r^2}-1)$.
With $e<0.30$, this rules out $r\ge0.06$ by
Section~\extref{sup:slopes}, so $\bar s<0.06$.

We now use the conditional state variance. Averaging $\bar u(s)$
over the actions on the branch gives the mean-square error of
$g_0$, at most the action variance. For the state interval $I$ of
the branch, two independent draws from the conditional law give
$\Var(f(X)\mid X\in I)\le\bar s^2\Var(X\mid X\in I)$.
By Lemma~\ref{lem:tilted-tail}, $\Var(X\mid X\in I)<5.81$.
For fixed $Z$, observations on the branch differ by at most $w$, so exponential
tilting bounds the posterior density ratio by $e^{w^2}$.
Testing either mean under the other posterior and averaging over
$Z$ bounds $\sup\bar u$ by $e^{w^2}$ times its average.
Finally, integrating $e'(f(x))f'(x)$ from $m$ gives
$e\le P+a\bar s(4.40)^2$ by \eqref{eq:station}.
With these bounds Section~\extref{sup:slopes} rules out
$\bar s\ge0.041+0.033P$.
\end{proof}

\subsection{Forcing a switch by changing the policy on a half-line}\label{sec:depart}

If a branch extends too far, assigning a constant action to the
remaining half-line can lower the cost even after we account for
the difficulty of distinguishing it from the earlier actions.
Consider any state law of finite second moment and $a>0$.
At a cutoff $x_0$ suppose $H(x_0)\ge aw^2$ with $w\ge0$. Put
$N=\Pr(X\ge x_0)>0$ and let $U$ have the law of $X-x_0$ conditional
on this event. Let $\mu$ be the action measure on $X<x_0$ with
its original mass. At an optimum, for every $b\in\R$,
\[
 aN\E[(w-U)_+^2-(b-U)^2]\le B(\mu,N\delta_{x_0+b}).
\]
Indeed, $\sqrt H$ is $\sqrt a$-Lipschitz as the infimum over $s$
of the norms of $(\sqrt a(x-s),\sqrt{e(s)})$. Thus the cost at
$x_0+U$ is at least $a(w-U)_+^2$. Assigning $x_0+b$ to the half-line
costs only $a(b-U)^2$ there if the receiver fits each side separately.
Refitting on $X<x_0$ can only save more. By \eqref{eq:parallel},
returning to a common estimator adds exactly the penalty on the right.

\begin{lem}[Overlap bound for ordered fitted means]\label{lem:point-addition}
Let $\mu,\nu$ be nonzero finite measures with finite second moments.
Suppose $g_\mu\le g_\nu$ at every observation, or equivalently
that $p_\nu/p_\mu$ is nondecreasing by \eqref{eq:score}. Ordered
supports suffice. Take $d>0$, $0<\alpha<1$, $\beta=1-\alpha$ and
$\kappa_d=\alpha\beta d-1/d$. Then
\[
 B(\mu,\nu)\le\frac{\pi d\phi(0)}{\sin(\pi\alpha)}
 e^{-\alpha\beta d^2/2}
 \left(\int e^{\kappa_d s/\alpha}\,d\mu(s)\right)^\alpha
 \left(\int e^{-\kappa_d(t-d)/\beta}\,d\nu(t)\right)^\beta .
\]
\end{lem}
\begin{proof}
Write $u=\log(p_\nu/p_\mu)$. By
\eqref{eq:score}, $u'=g_\nu-g_\mu=:D\ge0$. To use $u$ as the
integration variable, write
$B=\int Dp_\mu^\alpha p_\nu^\beta e^{\alpha u}u'/(1+e^u)\,dy$.
Bounding $D\le d e^{(D-d)/d}$ and applying Jensen's inequality
to the two posterior means gives
\[
 Dp_\mu^\alpha p_\nu^\beta\le d
 \left(\int e^{-s/(\alpha d)}\phi(y-s)\,d\mu(s)\right)^\alpha
 \left(\int e^{(t-d)/(\beta d)}\phi(y-t)\,d\nu(t)\right)^\beta .
\]
Bound $\log\phi$ by its tangents at $\beta d$ and $-\alpha d$,
respectively. The terms $\pm\alpha\beta d\,y$ in the exponents
cancel, leaving a bound independent of $y$.
The remaining integral is at most
$\int_{\R} e^{\alpha u}/(1+e^u)\,du=\pi/\sin(\pi\alpha)$.
\end{proof}

Return to $X\sim N(0,25)$ and $a=0.04$, with state density $\gamma$
and survival function $\bar G$. For the Gaussian Mills ratio
$M(v)=\bar\Phi(v)/\phi(v)=I_0(v)$ we use the bounds of Gasull and
Utzet~\cite[Theorem~1 and Lemma~3]{mills}
\begin{equation}\label{eq:two-mills}
 \frac{v(v^2+5)}{v^4+6v^2+3}<M(v)<\frac{v^2+2}{v(v^2+3)}
 \quad(v>0).
\end{equation}
They follow from $I_4>0$ and $I_3>0$, respectively, by the recurrence
in Section~\extref{sup:binary}. For the numerical comparisons here
and below we use the exponential bounds in Section~\extref{sup:slopes}.

\begin{lem}[Forcing an outward switch]\label{lem:forced-switch}
Consider a branch of an optimal sender through a risk center
$7.50\le m\le25.22$ with $e(m)\le0.17$. Suppose the branch
starts at $m-c$, $c\le4.35$, and all earlier actions are at most
$m-4.75$. Then the first switch to the right of $m$ occurs at
$m+r$ with $2.20<r\le4.40$.
\end{lem}
\begin{proof}
A switch at $m+r$ with $0<r\le2.20$ would require a minimizing
action $m+t$ with $t>t_0$ by Section~\ref{sec:short}. Comparison
with $m$ gives $\mathcal B_1(t)\le e(m)+e(m+t)\le0.34+at(4.40-t)$.
This contradicts \exteqref{eq:one-wall} up to $t=4.20$ and
\exteqref{eq:distant-quadratic} thereafter.

If the branch continued through $x_0=m+4.40$, its action there
would still be within $0.59$ of $m$. Hence $H(x_0)\ge0.0384(4.40)^2$
by Section~\ref{sec:contact-slopes}. Replace all actions on $X\ge x_0$
by $m+8.20$. Per unit tail mass, Section~\extref{sup:slopes} gives
a concave lower bound on the saving as a function of $m$ and,
by Lemma~\ref{lem:point-addition}, a convex upper bound on the penalty. The lower
bound exceeds the upper bound at both endpoints of $[7.50,25.22]$,
hence throughout, contradicting optimality.
\end{proof}

\subsection{Identifying the next branch}\label{sec:recognize}

If the new action were too close to the preceding branch, the
receiver would need more probability mass beyond the switch to
estimate that action accurately. The following bound holds for
any state distribution.

\begin{lem}[A mass bound at a switch]\label{lem:switch-mass}
Let $g$ be fitted to $f(X)$. Partition the states at a switch
so that $f(X)\le s$ on the earlier states and $f(X)\ge s$ on the
later states. Let $N$ be the mass of the later states.
Put $b=s-f(X)$. Take $0\le u<v$, $\tau=v+M(v)$ and $K>0$ with
$K^2\ge\int_u^v dz/\phi(z)+M(v)/\phi(v)$.
If $K\sqrt{e(s)}\le A_0$ and a weight $w=w(X)\ge0$ satisfies
\begin{equation}\label{eq:one-sign}
 e^{A_0+(u-\tau)b}+w e^{b^2/2-\tau b}\le1
\end{equation}
on the earlier states, then
$\int_{\mathrm{earlier}} w\,dG\le N\exp(K\sqrt{e(s)})$.
\end{lem}
\begin{proof}
Let $p$ be the observation density and put
$\Psi(z)=\log(p(s-z)/\phi(z))=\log\E e^{zb-b^2/2}$.
By \eqref{eq:score}, $\Psi'(z)=s-g(s-z)$ is nondecreasing and
$\|\Psi'\|_{L^2(\phi)}=\sqrt{e(s)}$. For any nondecreasing
$h\in L^2(\phi)$,
\[
 \int_u^\tau h(z)\,dz\le\int_u^v h(z)\,dz+
 \frac1{\phi(v)}\int_v^\infty h(z)\phi(z)\,dz
 \le K\|h\|_{L^2(\phi)}.
\]
Replacing unit density on $[v,\tau]$ by $\phi(z)/\phi(v)$ on
$[v,\infty)$ moves mass to the right, since this density is at
most one with mass $M(v)=\tau-v$. Cauchy--Schwarz gives the second
inequality. The smallest allowed $K$ is sharp, since the weight
relative to $\phi$ is nondecreasing and attains equality in both.
Taking $h=\Psi'$ gives $\Psi(\tau)-\Psi(u)\le T:=K\sqrt{e(s)}$.
Thus $\E[e^{\tau b-b^2/2}-e^T e^{ub-b^2/2}]\le0$.
The integrand is at least $w$ on earlier states by \eqref{eq:one-sign}
and $T\le A_0$, and at least $-e^T$ on later states since $b\le0$.
\end{proof}

\begin{lem}[Identifying the next branch]\label{lem:recognize}
Under the hypotheses of Lemma~\ref{lem:forced-switch}, suppose the
incoming jump is at least $4.88$ and $c\ge2.08$. For $m\le10.90$
assume also $c\ge2.70$ and $e(m)\le0.11$. At $m+r$ let $s=m+t$
be the smallest minimizing action above $m+t_0$. Then $t>4.03$,
the outgoing jump exceeds $3.60$ and $f'<0.047$ on the branch
through $m$. If a risk center $n>m$ satisfies $e(n)\le0.17$ and
$n-m\le8.06$, exactly two actions minimize at the switch, the next
branch passes through $n$, $t>5.10$ and the jump exceeds $4.88$.
\end{lem}
\begin{proof}
By order, $s$ separates the earlier and later actions even if the
sender never selects $s$. Comparison with $m$ at the switch gives
$e(s)\le e(m)+0.04r^2$. With this risk bound and $N=\bar G(m+r)$,
Lemma~\ref{lem:switch-mass} gives $t>4.04$ for $m\le10.90$ and
$t>4.19$ otherwise (Section~\extref{sup:mass}). The left limit
differs from $m$ by at most $0.098r$ and $0.133r$, respectively.
Subtracting these displacements gives a jump above $3.60$ in both
cases. Since $c+r\le8.75$ and the incoming jump is at least $4.88$,
Lemma~\ref{lem:slope-separated} gives $f'<0.047$.

If $n$ exists, Theorem~\ref{thm:single-switch} gives two minimizers
and continuation through $n$. Suppose $t\le5.10$. With the sharper
displacement bound $0.047r$, a second application of
Lemma~\ref{lem:switch-mass} gives $e(s)>0.212$ (Section~\extref{sup:mass}).
Since $s$ lies within $0.59$ of $n$, Section~\ref{sec:short} gives
$e(s)<0.30$. Strict convexity makes $e$ decrease from $s$ to $n$. Comparing $s$ with $m$ and using \eqref{eq:station} gives
$0<-e'(s)\le at+(e(m)-e(s))/t<0.196$. Yet multiplying
$e''+3e\ge1.031$ by $-2e'$ and integrating from $s$ to $n$ gives
$e'(s)^2\ge[2.062e-3e^2]_n^s>0.196^2$ (Section~\extref{sup:mass}).
Hence $t>5.10$ and the jump exceeds $5.10-0.047r>4.88$.
\end{proof}

\subsection{The stopping rule}\label{sec:physical-start}

Fix an optimal sender and its fitted estimator $g$. Take the
nondecreasing best-response version $f$. Starting with the branches of
Theorem~\ref{thm:central-branches}, work outward from $m_0$ in
Corollary~\ref{cor:middle-centers} using outward coordinates, keeping
$(x,s)$ on the right and reflecting to $(-x,-s)$ on the left. We have located the switches relative to each risk
center $m$. Since Appendix~\ref{app:branch-costs} compares costs
using the conditional mean action $z$ on each branch, we need
bounds on $z-m$.

\begin{prop}[Continuation or a stopping switch]\label{prop:retain}
On each side, follow the outermost branch through its center $m$
to the first outward switch. If $z<17$ and there is a risk center
$n>m$ with $e(n)\le0.17$ and $n-m\le8.06$, append the branch
through $n$ and repeat. Otherwise stop at this switch.

At most two branches are added on each side. Each retained state
interval has length in $[4.25,8.76]$. Conditional on this interval,
the actions lie within $0.375$ of their mean almost surely and
have variance below $0.0107$. For consecutive means $z,z'$ in
outward order, with $d=z'-z$ and common switch $x_{\mathrm{sw}}$,
\begin{equation}\label{eq:recon-33}
\begin{aligned}
 -3.75\le z<17,\quad &4.90<d<8.26,\\
 -0.96\le x_{\mathrm{sw}}\le21.81,\quad
 &x_{\mathrm{sw}}-z,\ z'-x_{\mathrm{sw}}\in[1.90,4.81].
\end{aligned}
\end{equation}
For $|m|\le7.50$ both switch radii lie in $(2.38,4.19)$ and
\begin{equation}\label{eq:branch-means}
 |z-m|<0.114
 \quad\text{and}\quad \big(m\ge0\ \Longrightarrow\ z-m<0.045(2.095)\big) .
\end{equation}
For each exterior center the inward and outward radii lie in
$(2.08,4.35)$ and $(2.20,4.40]$, respectively, and
\begin{equation}\label{eq:exterior-mean}
 -0.160<z-m<0.035 .
\end{equation}
Jumps between the initial branches exceed $5.03$ and jumps to
appended branches exceed $4.88$. At the final switch $x_{\mathrm{end}}$,
the last retained mean satisfies $7.30\le z\le26$ and
$x_{\mathrm{end}}-z\in[1.90,4.81]$. All discarded actions exceed
$z+3.80$ almost surely. If $z<17$, then on the discarded half-line,
with $x=X-z$ and $t=f(X)-z$,
\begin{equation}\label{eq:failed-step}
 e(z+t)<0.17\quad\Longrightarrow\quad
 a(t-x)^2+e(z+t)\ge a(7.93-x)_+^2 .
\end{equation}
\end{prop}
\begin{proof}
Condition on a branch through $m$ and put $h=X-m$,
$h_\pm=\max\{\pm h,0\}$ and $\bar s=\sup f'$.
Since $f(m)=m$, we have $\pm(z-m)\le\bar s\,\E h_\pm$.
If the radius on the corresponding side is at most $R$, then
\[
 \E h_\pm\le M_c(R):=\frac{R}{1-e^{-cR}}-\frac1c
 \quad(c\ge\mp m/25),
 \quad\text{with}\quad M_0(R)=R/2 .
\]
Conditioning further on that side increases the mean of $h_\pm$.
The density of $|h|$ relative to $e^{c|h|}$ then decreases.
Extending this exponential weight to $[0,R]$ increases its mean
to $M_c(R)$. On the right we may take $c=0$ if $m\ge0$.
Independent copies give $\Var f(X)\le\bar s^2\Var X$ on the branch.

\paragraph{Continuing to the next center.}
The initial jumps follow from Theorem~\ref{thm:central-branches}.
For $|m|\le7.50$, Section~\extref{sup:means} combines the radius
estimates of Section~\ref{sec:contact-slopes} with
Lemmas~\ref{lem:tilted-tail} and~\ref{lem:slope-separated} to give
\eqref{eq:branch-means} and the action bounds. The first exterior
center lies in $(7.50,15.20]$ with inward radius in $(2.38,4.19)$.
If $m\le10.90$, its predecessor lies in $(-0.20,5.20]$ by
\eqref{eq:center-spacing}. Both risks are then at most $0.11$ and
the spacing exceeds $6.02$, so the inward radius exceeds $2.70$.

Lemmas~\ref{lem:forced-switch} and~\ref{lem:recognize} now locate
the outward switch and bound the slope, giving \eqref{eq:exterior-mean}
and the action estimates by Section~\extref{sup:means}.
If we continue, the next center $n$ is unique, since a nearer one
would be an intermediate fixed point in Theorem~\ref{thm:single-switch}.
The outgoing action lies between $m+5.10$ and $n$, and $m<z+0.160$,
so $12.60<m+5.10<n<17+0.160+8.06=25.22$.
The next branch inherits a jump above $4.88$ and an inward radius
in $(2.08,4.35)$, so both lemmas apply again. Two additions give
$z>7.50+2(5.10)-0.160>17$. Applying the signed bounds on $z-m$
at consecutive centers gives \eqref{eq:recon-33} as detailed in
Section~\extref{sup:means}.

\paragraph{Cost beyond the last switch.}
By Lemma~\ref{lem:recognize} all discarded actions exceed
$m+4.03>z+3.80$ almost surely. Suppose $z<17$ and $e(z+t)<0.17$.
Let $m'$ minimize the risk on the connected component of $\{e\le0.34\}$
containing $z+t$. The action lies within $0.59$ of $m'$, since
otherwise Proposition~\ref{prop:translation} would give risk at
least $0.59^2-0.59^4>0.17$ between them, contradicting convexity.
Thus $m'>m$. Since we stopped despite $z<17$, we must have
$m'>m+8.06$. Put $h=X-m>0$ and $W=\sqrt{(t-x)^2+e(z+t)/a}$.
The cost bound at $m'$ in Section~\ref{sec:contact-slopes} and
comparison with $m$ give
\[
 0.96\min\{(8.06-h)_+,4.40\}^2\le W^2\le4.25+h^2 .
\]
For $h\le3.66$ the lower bound exceeds the upper by at least
$0.94$. Hence $h>3.66$ and $W\ge\sqrt{0.96}(8.06-h)_+$.
Since $h+\sqrt{0.96}(8.06-h)_+$ increases with $h$ and $x=h-(z-m)$,
\eqref{eq:exterior-mean} gives
$x+W\ge8.06-(1-\sqrt{0.96})4.40-0.035>7.93$.
This proves \eqref{eq:failed-step}.
\end{proof}

\section{Cost bounds along a sequence of branches}\label{app:branch-costs}
Fix a minimizing sender $f$ and the branches retained by
Proposition~\ref{prop:retain}. To bound the cost without specifying
how $f$ varies within each branch, we fit a single estimator to
the mean actions on two adjacent branches. We bound the saving
from refitting to the actual actions and complete a square.
This gives a lower bound in terms of the mean actions and switches
and a bound on the error in predicting $f$.

Proposition~\ref{prop:local} assigns each group's cost to its two
endpoints. At an interior switch we therefore need to compare only
two means and three switches. At either end we must also account
for the cost beyond the last switch. Keeping the remainders in
these comparisons gives the improvement in Section~\ref{sec:final}
and bounds the errors in the predicted actions, spacings and
switches. Section~\extref{sup:costs} of the supplement gives the
estimates. Only Lemma~\ref{lem:pair-test} requires computer
assistance here.

\subsection{Spacing of adjacent group means}\label{sec:means-cost}

The risk bounds below require a spacing of at least $5.80$
between mean actions. Equation~\eqref{eq:recon-33} gives only $4.90$. For the initial branches we
can use the spacings of the test actions. For each branch added in
Proposition~\ref{prop:retain}, we instead use stationarity under a
translation of all actions beyond the shared switch.

\begin{cor}[Mean spacing and switch location]\label{cor:retained-spacing}
Work outward from the selected central group in outward coordinates,
keeping $(x,s)$ on the right and reflecting to $(-x,-s)$ on the left. Let $z,z'$ be the mean actions on successive
intervals $[p,q]$ and $[q,q']$, with shared switch
$q=x_{\mathrm{sw}}$. Then
\[
 d=z'-z>5.80,\quad |q-z-d/2|\le0.60,\quad
 z-p\le4.40,\quad q'-z'\ge2.16 .
\]
For $z\ge10$ we have $d>6.10+0.15(\min(z,12)-10)$.
\end{cor}
\begin{proof}
Write $c,b$ for the two risk centers and $m,n$ for the group masses.
By \eqref{eq:branch-means}--\eqref{eq:exterior-mean} the means differ
from their centers by less than $0.16$. At an exterior center the
outward shift is below $0.035$. Combining these bounds with the
radii in Proposition~\ref{prop:retain} gives the two endpoint bounds.
To locate $q$, test the opposite center as in
Section~\ref{sec:contact-slopes}. For either $u=q-z-0.16$ or
$u=z'-q-0.16$ we obtain
\[
 0.0384u^2\le0.17+0.04(d-u)^2 .
\]
At $u=d/2+0.44$ the left side minus the right is concave in $d$
and positive at $5.80$ and $8.26$. It increases with $u$ up to
$d$. Thus the midpoint bound follows as soon as $d>5.80$.

On the initial list $z<10$ and the test actions are more than
$6.156$ apart by \exteqref{eq:mean-gap} in
Section~\extref{sup:spacing}. If $c<0$, then $b>0$ since the
selected center has modulus below $3.50$. Undoing the inward
shifts of the test actions then increases the gap. For $c\ge0$
it decreases the gap by at most $7.50/76$. Hence
\eqref{eq:branch-means} gives
\[
 d>6.156-0.16-\max\{0.16,7.50/76+0.045(2.095)\}>5.80 .
\]
Suppose now that one of the spacing bounds first fails as we move
outward. The outer branch was appended, so $c>7.50$ and
$4.90\le d\le6.40$. The preceding pair satisfies the midpoint
bound, giving $z-p\ge5.80/2-0.60=2.30$. The radii and the test
above at $u=3.64$ give $9.70\le q<z+3.80<20.80$.
Both outward shifts are below $0.035$, so the same test with
$u=z'-q-0.035$ gives $h:=z'-q<3.61$.

We now bound the integral of the control input beyond $q$ in two
ways. Split the state law at $q$ and write
$p_\pm$ for the observation densities on the two half-lines,
with their original masses, and $g_\pm$ for the fitted estimators.
At observation $y$ put $t=\log(p_+/p_-)$ and
$K(t)=(2\cosh(t/2))^{-1}$. By \eqref{eq:score},
$dt/dy=\Delta=g_+-g_-$. Ordering and the bound $0.375$ on each
group's deviation from its mean give $\Delta\ge d-0.75$, so
$t$ ranges over $\R$. Using \eqref{eq:station} in
\eqref{eq:translation-sensitivity} and changing variables gives
\[
 D:=\frac{0.04}{n}\int_q^\infty(f(x)-x)\,dG(x)
 =\frac1n\int\sqrt{p_-p_+}\,K(t)(g'-1)\,dt .
\]
Here $g$ is the full fitted estimator. The conditional variance of the
two fitted estimates $g_\pm$ gives $g'\ge K(t)^2\Delta^2$.

To bound $\Delta$ more closely we control the change in each
group mean under the Gaussian likelihood. For centered $U$ with
$|U|\le A$, $A>0$, $\E U^2\le v$ and $\alpha\ge0$,
\begin{equation}\label{eq:posterior-shift}
 \frac{\E[Ue^{\alpha U-U^2/2}]}{\E e^{\alpha U-U^2/2}}
 \le \delta_{\mathrm{sh}}(\alpha;A,v):=ve^{v/2}\left(\frac{e^{A\alpha}-1}A+\frac A2\right).
\end{equation}
Jensen's inequality bounds the denominator below by $e^{-v/2}$.
Subtract $U$ inside the expectation in the numerator. For $U\ge0$
use the chord of $e^{\alpha U}$ on $[0,A]$, and for $U<0$ use
$e^{\alpha U-U^2/2}\ge1+\alpha U-U^2/2$. Section~\extref{sup:refit}
applies \eqref{eq:posterior-shift} to the observation integral to
bound $D$ from below in terms of $d$ and $L=\log(m/n)$. The
preceding switch gives $z-p\ge2.30$, hence a lower bound on $L$.
The resulting lower bound on $D$ exceeds the upper bound from
the state integral, a contradiction.
\end{proof}

\subsection{Risk and refitting for two adjacent groups}\label{sec:cost-refit}

We first evaluate the risk of the estimator fitted to the two
means. Refitting to the actual actions will save at most a
fourth-order term in the standard deviations within the groups.
Translate the means to $0,d$ with masses $m,n$. Put $L=\log(m/n)$,
$p(y)=m\phi(y)+n\phi(d-y)$, $r(y)=n\phi(d-y)/p(y)$ and $s=1-r$.
The estimate is $dr$ since $r$ is the posterior probability of
$d$. Measure the displacement $\delta$ from $0$ toward $d$.
For the other group reflect about $d/2$ and replace $L$ by $-L$.
At action $\delta$ the constant estimate zero has risk $\delta^2$.
Since $r'(y)=d\,r(y)s(y)=-d\,\partial_L r(y)$, integration by
parts gives the excess over this risk,
\[
 \int\phi(y-\delta)(d^2r^2-2d\delta r)\,dy
 =d\int\phi(y-\delta)r(y)(d-y-\delta)\,dy=\sum_{j\ge0}c_j\delta^j.
\]

To compute the coefficients, write $a_d=d/2$ and
$S_0=\phi(a_d)e^{-L/2}$. With $K$ as in Section~\ref{sec:means-cost},
$\phi(y)r(y)=S_0e^{-(y-a_d)^2/2}K(d(y-a_d)-L)$, so
$\Omega:=\int\phi r=e^{-d^2/8-L/2}\E K(dZ-L)$ for standard Gaussian $Z$.
The Hermite polynomials of Section~\ref{sec:calculus} satisfy
$e^{ty-t^2/2}=\sum_{j\ge0}H_j(y)t^j/j!$. With $B=-\partial_L$,
integration by parts gives $\int\phi r H_j=d^jB^j \Omega$.
Expanding $\phi(y-\delta)$ and using $yH_j=H_{j+1}+jH_{j-1}$ yields
\begin{equation}\label{eq:price-heat}
 c_j=d\int\phi r P_j=\frac{d^j}{j!}[d^2B^j(1-B)-2j B^{j-1}]\Omega,
 \quad P_j(y)=\frac{(d-y)H_j(y)-jH_{j-1}(y)}{j!},
\end{equation}
where terms with factor $j$ are omitted at $j=0$.
Section~\ref{sec:even-kernel} evaluates this expression for all
$d>0,L\in\R$. Since the displacements have mean zero, only
$(A,\alpha,\beta)=(c_0,c_2,c_3)$ contribute through degree three.
Let $\beta_4$ be the least nonnegative number for which
$\sum_{j=0}^3c_j\delta^j-\beta_4\delta^4$ bounds the excess risk
from below on $|\delta|\le0.39$. Taylor's theorem ensures it is finite.

\begin{lem}[Fourth-order bound on the saving from refitting]\label{lem:refit}
Let $5.80\le d\le8.5$ and $m,n>0$. Replace the atoms at $0,d$
by the laws of $\widetilde V_1,d-\widetilde V_2$ with the same
respective masses. Suppose $\E\widetilde V_i=0$,
$|\widetilde V_i|\le0.38$, $v_i=\E\widetilde V_i^2\le0.011$ and
$\E\widetilde V_i^4\le0.071v_i$. With $h=(d-7.34)_+$ and
$R=mv_1^2+nv_2^2$, refitting saves at most $(1.234+0.15h)R$.
\end{lem}
\begin{proof}
Put $b_j=H_j/j!$ and $F_i=\sum_{j\ge2}\E\widetilde V_i^j\, b_j$.
By Section~\ref{sec:refitting} the relative change in the observation
density is $TF=sF_1(y)+rF_2(d-y)$ at observation $y$. Since
$1+TF\ge e^{-0.0055}>0.9945$, \eqref{eq:relative-refit} bounds the
saving by $\|(TF)'\|_p^2/0.9945$, where $\|q\|_p^2=\int q^2p$.
For $v_i>0$ the terms through degree four in $F_i$ are $v_i q_i$,
where $q_i=b_2+t b_3+w b_4$ and
$(t,w)=\E(\widetilde V_i^3,\widetilde V_i^4)/v_i$.
Since $t^2\le w\le 0.071<\tau^2$ for $\tau=0.267$, $(t,w)$ lies
in the triangle with vertices $(\pm \tau,\tau^2),(0,-\tau^2)$.
For $j\ge5$, $|\E\widetilde V_i^j|\le0.071v_i(0.38)^{j-4}$.
Thus \eqref{eq:posterior-derivative} bounds the contribution of these
terms to the derivative norm by $\omega\sqrt R$, with $\omega$
as in Section~\extref{sup:refit}.

For the lower degrees we keep the interaction between the two
groups. For polynomials $q_1(y),q_2(d-y)$ define
$\mathcal A q_1=dq_1'-q_1''-(1+y(d-y))q_1/2$ and
$e_{q_1}=\int\phi(q_1')^2$, with the analogous definitions for $q_2$
in its own coordinate. Then
\[
 \|(sq_1+rq_2)'\|_p^2=me_{q_1}+ne_{q_2}-\int prs(q_1-q_2)(\mathcal A q_1-\mathcal A q_2).
\]
Indeed, writing $u=q_1-q_2$ and now differentiating in the common
coordinate $y$, the difference from $me_{q_1}+ne_{q_2}$ is the integral of
$-u'^2-du(q_1+q_2)'-d(s-r)uu'+d^2rsu^2$ against $prs$.
Integrate $-u'^2$ and then $(dr-y)uu'$ by parts using $(prs)'=(ds-y)prs$.
Section~\extref{sup:refit} bounds the cross term by polarization
and the diagonal terms by averaging against $r'$. For the terms
through degree four this gives a squared norm at most $(1.203+0.14h)R$.
The triangle inequality now gives
$(\sqrt{1.203+0.14h}+\omega)^2 R\le0.9945(1.234+0.15h)R$ uniformly in the masses.
\end{proof}

\paragraph{Fourth moments on the retained branches.}
By Proposition~\ref{prop:retain}, the centered action $\widetilde V$
in each group satisfies $|\widetilde V|\le0.375$ and
$v=\E\widetilde V^2<0.0107$. To check the fourth moment, let $p$
be the conditional state density on the group's interval of length
$W\le8.76$. Put $u=\widetilde V^2-v$, let $U$ be the primitive of
$up$ vanishing at both ends, and set $w=U/\sqrt p$.
Integration by parts and Wirtinger's inequality give
\[
 -\int u'U=\int u^2p=\int(w'-xw/50)^2
 \ge(\pi^2/W^2+1/50)\int w^2 .
\]
The cross term gives $\int w^2/50$. For Wirtinger's inequality
expand $\int(w'-(\pi/W)\cot(\pi s/W)w)^2\ge0$ with $s$ measured
from the left endpoint. The boundary terms vanish since $w$ is
Lipschitz and zero at both ends. By Cauchy--Schwarz and the slope
bound, $(\pi^2/W^2+1/50)\int u^2p\le\int(u')^2p\le4(0.047)^2v$.
Since $\int u^2p=\E\widetilde V^4-v^2$, we get
$\E\widetilde V^4\le0.071v$.

\paragraph{Summing over adjacent pairs.}
Theorem~\ref{thm:neighbors} bounds the estimation cost from below
by the sum of the fitted pair costs minus the costs of fitting
the interior groups individually. For a pair of spacing $d$, each
group contributes at least $v-cv^2$ plus its expected excess
risk per unit mass, where $c=1.234+0.15(d-7.34)_+$ by Lemma~\ref{lem:refit}.
An interior group contributes $v$ twice. Fitting it alone costs
at most $v/(1+v)$ by linear regression, leaving
$v^2/(1+v)$ in addition to one copy of $v$. Divide this
remainder equally between the two sides. Since $1/(2(1+v))>0.494$,
it suffices to subtract $\eta v^2$ from the expected excess risk
on each side, with $\eta\ge c-0.494$. At an endpoint use zero
excess risk and $\eta=0.50$ on the
side without a neighbor. The two coefficients then sum to at
least $c$, as required for a group counted only once.

\subsection{Uniform risk bounds from Gaussian mixtures}\label{sec:risk-coefficients}

We need a lower bound on the quadratic coefficient after allowing
for the cubic and fourth-order terms. We also need to differentiate
the coefficients when a switch changes the group masses. Both
calculations use the same two probability measures. In either
orientation set $s=L/d$ and change variables from the observation
$y$ to $t=d(y-a_d)-L$, so $y=a_d+s+t/d$. For $\ell=1,3$ put
\[
 I_\ell^K=\int K(t)^\ell e^{-(y-a_d)^2/2}\,dt,\quad
 \langle P\rangle_\ell=\frac1{I_\ell^K}
       \int P(y)K(t)^\ell e^{-(y-a_d)^2/2}\,dt .
\]
Then $C:=d\int\phi r=S_0I_1^K\le\pi S_0$ and
$c_j=C\langle P_j\rangle_1$ by \eqref{eq:price-heat}.
The weight $K^3$ arises from the factor $r(1-r)=K(t)^2$
in Section~\ref{sec:three-cuts}.

To evaluate these averages, first normalize $K^\ell$ alone.
The product $\cosh(t/2)=\prod_{j\ge0}(1+t^2/((2j+1)\pi)^2)$ follows
by factoring $[(1+t/(2n))^n+(1-t/(2n))^n]/2$. Its imaginary roots
have moduli $2n\tan((2j+1)\pi/(2n))$, $0\le j<\lfloor n/2\rfloor$,
with squared reciprocals bounded by $1/((2j+1)\pi)^2$.
Thus $(2K)^\ell=\E e^{-Ut^2/2}$, where $U$ is a sum of independent
exponentials with means $2/((2j+1)\pi)^2$, each repeated $\ell$ times.
Normalizing gives a mixture of centered Gaussian densities with
different variances. The integrals of $K,K^3$ are $\pi,\pi/8$,
and their normalized second moments are $\pi^2,\pi^2-8$,
respectively. These follow from $K''=K/4-2K^3$ and
$\int e^{ut}K(t)\,dt=\pi\sec(\pi u)$ for $|u|<1/2$
(Section~\ref{sec:even-kernel}).

Now restore the factor $e^{-(y-a_d)^2/2}$. For a Gaussian mixture component of
variance $v$ in the variable $t$, put $B=d^2/(d^2+v)$.
Completing the square multiplies the component weight by
$\sqrt B e^{-Bs^2/2}$ and gives $W\sim N(\theta_1,1-B)$ with $\theta_1=a_d+Bs$.
Write $\E_\ell$ for the average over components after renormalizing
these weights. In the excess risk of Section~\ref{sec:cost-refit}
we must average $(d-W-\delta)e^{W\delta-\delta^2/2}$ against the
normalized density proportional to $\phi r$. Its expectation in
one component is $q(\delta)$, where, with $\theta_2=d-\theta_1$ and $c=2-B$,
\[
 q(t)=(\theta_2-ct)e^{\theta_1 t-Bt^2/2}\quad\text{and}\quad F_j=q^{(j)}(0)/j!.
\]
Thus the excess risk is $C\E_1 q(\delta)$ and $c_j=C\E_1 F_j$.

For $|s|\le1$ the multiplier increases in $B$, so reweighting
cannot increase the mean of $1-B$. Before reweighting,
the mean variance is bounded by $m_1^K=10$ or $m_3^K=2$.
Applying Jensen's inequality to $v/(d^2+v)$ and
$(1+v/d^2)^{-1/2}$ gives
\[
 \E_\ell(1-B)\le\frac{m_\ell^K}{d^2+m_\ell^K}
 \quad\text{and}\quad
 \frac{e^{-s^2/2}}{\sqrt{1+m_\ell^K/d^2}}\le
 \frac{I_\ell^K}{\int K^\ell}\le e^{-s^2/2}.
\]
Pairing opposite $t$ also gives $I_1^K/I_3^K\le8$. Indeed,
$K^2$ and $e^{-t^2/(2d^2)}\cosh(st/d)$ both decrease with $|t|$,
so the second factor can only increase the mean of $K^2$
under the density $K/\pi$.

Section~\extref{sup:coefficients} bounds the fourth-order error
in each component. For $5.80\le d\le6.40$, $|L|\le4.5$ take $b=0.008$,
and for $6.40\le d\le8.26$, $|L|\le6.75$ take $b=0.00125$.
In the respective ranges,
\[
 \alpha-0.936|\beta|-0.855\beta_4\ge-0.03
 \quad\text{and}\quad
 \beta_4\le\Gamma:=b(1+e^{-L}).
\]
The first inequality leaves enough quadratic cost to complete
the square below. The second gives $m\Gamma=b(m+n)$ in either
orientation when $m$ denotes the group's own mass.
Section~\ref{sec:three-cuts} verifies the ranges of $L$ directly
from the switch locations.

\subsection{A lower bound at a fixed action mean}\label{sec:at-mean}

Fix a group with mean action $z$ and take all expectations
conditional on this group. We approximate $\widetilde V=V-z$ by
a linear function of the state and keep a square that controls
the error. Write $v=\E\widetilde V^2\le v_{\max}$ and $|\widetilde V|\le r$.
Negate the left cubic coefficient to express both sides in one
coordinate. As in Section~\ref{sec:cost-refit}, suppose the cost
per unit mass is at least $a\E[(X-V)^2]+v$ plus, for each side,
\[
 A+\alpha v+\beta\E\widetilde V^3-\beta_4\E\widetilde V^4-\eta v^2 .
\]
We give the calculation for any $a>0$ and $\eta,\beta_4\ge0$.
Choose nominal quadratic coefficients $\widehat\alpha_i$ for
the two sides as baseline values in the auxiliary bound, a reference state mean $b$ and a reference variance
$0\le u\le v_{\max}$. Assume $D=1+a+\sum_i\widehat\alpha_i>0$ and put
$\widetilde v=a(X-b)/D$, with $|\widetilde v|\le h$.
Since $\E\widetilde V=0$, we may use $X-b$ in the mixed term
of the control cost. Completing the square then gives
\[
 a\E[(X-V)^2]+(1+\textstyle\sum_i\widehat\alpha_i)v
 =\E\big[a(X-z)^2-D\widetilde v^2+D(\widetilde V-\widetilde v)^2\big].
\]
We divide the last coefficient between the sides, assigning
$(1+a)/2+\widehat\alpha_i$ to side $i$.

On each side $i$, suppress the index on the coefficients, set
$\Delta_\alpha=\alpha-\widehat\alpha$ and $\chi=\Delta_\alpha-2\eta u$,
and choose
\[
 0<\ell_i\le(1+a)/2+\alpha-|\beta|(r+2h)-2\beta_4(r+h)^2-\eta(2u+8v_{\max}).
\]
On side $i$ write $\tau_i$ for the coefficient of
$\delta=\widetilde V-\widetilde v$ and $w_i$ for the term left
after completing the square. In the notation of that side,
\begin{align*}
 \tau_i&=2\chi\widetilde v+3\beta(\widetilde v^2-u),\\
 S_i&=\chi\widetilde v^2+\beta(\widetilde v^3-3u\widetilde v)
       -2\beta_4\widetilde v^4-\tau_i^2/(4\ell_i), \quad w_i=A+\eta u^2+S_i .
\end{align*}
With $W=\E\widetilde v^2$, the resulting lower bound per unit mass is
\[
 \E[a(X-z)^2-D\widetilde v^2]
 +\sum_{i=1}^2\left\{\E\left[w_i+\ell_i
       \left(\delta+\frac{\tau_i}{2\ell_i}\right)^2\right]-2\eta_i(W-u)^2\right\}.
\]

To verify the bound, subtract $3u\beta\widetilde V$, which has
mean zero. Expanding the cubic about $\widetilde v$ leaves the
quadratic remainder $(\widetilde V+2\widetilde v)\delta^2$.
For the fourth-order terms use
$\widetilde V^4\le2\widetilde v^4+2(r+h)^2\delta^2$ and
$v^2=2uv-u^2+(v-u)^2$. To bound the last square, project
$W$ onto $[0,v_{\max}]$ to obtain $W_0$. Then $|W_0-u|\le|W-u|$ and
$|v-W_0|\le2\sqrt{v_{\max}}\,|\sqrt v-\sqrt W|\le2\sqrt{v_{\max}\E\delta^2}$
by the reverse triangle inequality in $L^2$. Hence
$(v-u)^2\le2(W-u)^2+8v_{\max}\E\delta^2$. The coefficient left on
$\delta^2$ is at least $\ell_i$, as required.

\subsection{The reference cost and the two exterior half-lines}\label{sec:terminal-cost}

Return to $a=0.04$ and set $J_0=0.16691$. We now apply
Proposition~\ref{prop:local} to the bound in Section~\ref{sec:at-mean}.
At the shared switch $q$ of $[p,q]$ and $[q,s]$ we add the endpoint
contributions $T(z,z';p,q)$ and $T(-z',-z;-s,-q)$ defined in
\eqref{eq:side-cost}. At a final switch we combine the contribution
of the last group with the cost of the discarded half-line. Any
remaining loss must be covered by the preceding pair.

\paragraph{Dividing the reference cost between the endpoints.}
We will choose a reference interval $[\ell(z),r(z)]$ and
integrand $F_z$ for each mean $z$. The reference cost $H_z$
is even, so assigning it exactly to the two endpoints amounts
to choosing an odd function $\psi$ in
\begin{equation}\label{eq:site-certificate}
 H_z:=\int_{\ell(z)}^{r(z)}F_z\,dG=\varphi(z)+\varphi(-z),
 \quad \varphi(z)=H_z/2+\psi(z),\quad \psi\ \text{odd}.
\end{equation}
The choice of $\psi$ lets us offset a loss at one switch by a gain
at the next. Start with $\psi=0$ and subtract the required lower
bound from each contribution, including its error terms. At fixed
means take the infimum over the remaining parameters. Write
$c(z,z')$ for this infimum at a pair and $c_{\mathrm{end}}(z)$ at a final mean. By \eqref{eq:side-cost}, introducing
$\psi$ adds $\psi(z)-\psi(z')$ to the pair and $\psi(z)$ at the
last switch. Thus we need
$\psi(z')-\psi(z)\le c(z,z')$ and $-\psi(z)\le c_{\mathrm{end}}(z)$.

\begin{prop}[Existence of a Bellman potential]\label{prop:boundary-split}
On a bounded symmetric interval of means, let each allowed pair
$z\to z'$ end at $z'>0$ and advance by at least a fixed positive
distance. Allow stopping only at nonnegative means and set
$c_{\mathrm{end}}=+\infty$ wherever stopping is forbidden. Suppose the costs are
bounded below and each nonnegative mean has a path of finite cost
to a stop. For $z\ge0$ let $A(z)$ be the infimum of the sum of
the pair costs and the final cost along such paths, so
\[
 A(z)=\min\{c_{\mathrm{end}}(z),\inf_{z\to z'}(c(z,z')+A(z'))\}.
\]
An odd $\psi$ satisfying both inequalities exists if and only if
$A(0)\ge0$ and $A(u)+c(-u,z')+A(z')\ge0$ for every edge
$-u\to z'$ with $u>0$.
\end{prop}
\begin{proof}
Path lengths are uniformly bounded, so $A$ is finite. Summing the
inequalities along a path to a stop gives $\psi(z)\ge-A(z)$ for
$z\ge0$. Oddness then gives both tests. Conversely, set
$\psi(z)=-A(z)$ for $z>0$ and extend by oddness. The recursion
gives the inequalities at positive starting means, including
stops. At zero use $A(0)\ge0$ and at negative starting means
use the second test.
\end{proof}

\paragraph{Matching reference intervals.}
The infima for two successive pairs can assign different locations
to the same switch. To construct $\varphi$, we instead choose reference
intervals that share their endpoints and then check the resulting
bounds at all admissible switches. Let $R>0$ be $C^2$ with
$R''>0$ and $|R'|\le\kappa_R<1$. Call $R(z)$ the reference radius at mean $z$.
For the reference interval
$I_z=[\ell(z),r(z)]$ of Proposition~\ref{prop:local}, take
$r(z)=z+R(z)$ and $\ell(z)=-r(-z)$, so $I_z$ has right radius $R(z)$
and asymmetric left radius $z-\ell(z)=R(-z)$. We call $I_z$ paired
with mean action $z$ the reference group at $z$. Both endpoints increase onto $\R$,
so $\ell(N(z))=r(z)$ defines a unique successor $N(z)>z$.
The reference spacing $\Delta(z)=N(z)-z$ is strictly convex since
\[
 N'=\frac{1+R'(z)}{1+R'(-N(z))}
 \quad\text{and}\quad
 (1+R'(-N(z)))N''=R''(z)+R''(-N(z))(N')^2>0 .
\]

Let $M(z)$ and $b(z)$ be the mass and conditional state mean on
$I_z$. For the right neighbor use the nominal risk coefficients
$(\widehat A,\widehat\alpha,\widehat\beta)(z)=(c_0,c_2,c_3)$
from \eqref{eq:price-heat} at spacing $\Delta(z)$ and log mass
ratio $\log(M(z)/M(N(z)))$. This formula applies even outside
the ranges of Section~\ref{sec:risk-coefficients}. Reflection
gives the left coefficients. Assume
$D=1+a+\widehat\alpha(z)+\widehat\alpha(-z)>0$, as verified in
Section~\extref{sup:nominal} for the radius used below.
For $h$ of mean zero on $I_z$, replacing $x-z$ by $x-b(z)$ leaves
$\int_{I_z}[Dh^2-2a(x-z)h]\,dG$ unchanged. Completing the square
gives the minimizer $\widetilde v=\kappa_v(x-b(z))$ with slope $\kappa_v=a/D$.
Use $u=\E_{I_z}\widetilde v^2$ in Section~\ref{sec:at-mean},
where $\E_{I_z}$ means conditional expectation on $I_z$.

Write $\widehat w_z$ for the function $w_i$ on the right evaluated with
the nominal coefficients, and call the resulting baseline cost built
from $(\widehat A,\widehat\alpha,\widehat\beta)$ the nominal cost. For
the actual neighbor $z'$ use the actual spacing $z'-z$ and the log
ratio of the two actual group masses to compute $w_z$. For a missing
neighbor set the risk coefficients
to zero. In both cases the correction is
$\delta_{z,z'}=w_z-\widehat w_z$. Section~\extref{sup:nominal}
specifies $\eta_i$ and $\ell_i$ in each case. With both coordinates
reflected on the left, set
\[
 F_z(x)=a(x-z)^2-D\widetilde v^2+\widehat w_z(x)+\widehat w_{-z}(-x)-J_0,
 \quad D_z(q)=\int_{r(z)}^q(x-r(z))\,dG(x).
\]
Use the transfer $\Psi_z(p,q)=a_1[D_{-z}(-p)-D_z(q)]$ in
\eqref{eq:side-cost}. It changes sign under reflection, so the
two transfers for each group cancel.

It remains to bound the error from using the reference second
moment $u$ on the actual interval $[p,q]$ of mass $m$.
With $\eta_i$ now denoting the two variance coefficients of
Section~\ref{sec:at-mean}, we need
\begin{equation}\label{eq:site-mismatch}
 2m\sum_i\eta_i(\E\widetilde v^2-u)^2\le a_0\{D_z(q)+D_{-z}(-p)\}.
\end{equation}
Since $\widetilde v^2-u$ integrates to zero on $I_z$, only the
intervals between the actual and reference endpoints contribute
to $m(\E\widetilde v^2-u)$. For each such interval of mass
$m'$ and maximum density $p_*$, \eqref{eq:initial-intervals} bounds
the corresponding endpoint penalty below by $(m')^2/(2p_*)$.
Section~\extref{sup:nominal} proves \eqref{eq:site-mismatch}
for $R(z)=2.244+\sqrt{1+((z+6.8)/21.2)^2}$ and $a_0=0.005$.
Take $a_1=0.08$ in the transfer. Integrate the bound in
Section~\ref{sec:at-mean} and set the squares aside for
Section~\ref{sec:stability}. This gives the hypothesis on $J_I(f)$
in Proposition~\ref{prop:local}, with $\eta_0,\ldots,\eta_N$ there
all zero.

\paragraph{Three reference groups.}
Starting from $z\ge0$, we can add at most three groups. Indeed,
each step starts below $17$ and advances by more than $5.80$
(Proposition~\ref{prop:retain} and Corollary~\ref{cor:retained-spacing}).
We choose the right endpoint contribution to cancel the costs of
the next three reference groups. Use the full reference cost for
the first two. In the third, keep only the constant and quadratic
risk terms from the incoming side and minimize over centered actions.
This gives
\begin{gather*}
 T_3(z)=\int_{I_z}\left[a(x-z)^2-J_0+\widehat A(-z)
 -\frac{a^2(x-b(z))^2}{1+a+\widehat\alpha(-z)}\right]dG,\\
 \varphi_0(z)=-H_{N(z)}-H_{N^2(z)}-T_3(N^3(z)),
 \quad \varphi_0^*(z)=H_z-\varphi_0(-z).
\end{gather*}
Take $\varphi(z)=\varphi_0(z)$ for $z>0$, $\varphi(z)=\varphi_0^*(z)$ for $z<0$ and
$\varphi(0)=H_0/2$. This enforces \eqref{eq:site-certificate} at every
mean. At zero we verify the bounds for both one-sided limits and
then average. Section~\extref{sup:nominal} checks positivity of
the denominators.

\paragraph{The overlap at the last switch.}
To apply Corollary~\ref{cor:stop}, we need a lower bound on the
overlap between the last group and each discarded action. Translate
the group's mean to zero. We compare its observation density with
a multiple of $\phi$ and control the error in replacing its fitted
estimator by zero. This reduces the calculation to the two-action
risk $\mathcal B$ in \eqref{eq:pair-support}.

\begin{lem}[Overlap with the last retained group]\label{lem:binary-end}
Let $\mu_{\mathrm{end}}$ have mass $m>0$ and support in $[-R,R]$,
$R>0$. Suppose its normalization has mean zero and variance $v$.
For $\lambda>0$, $t>0$ and $Rt/2\le L\le\log(m/\lambda)-v/2$,
\[
 \frac{B(\mu_{\mathrm{end}},\lambda\delta_t)}\lambda
 \ge \mathcal B(t,L)\left(1-\frac{v e^{v/2}}t
 \left[\frac R2+\frac{e^{R(t/2+L/t)}-\Phi(t/2)}R\right]\right)_+^2 .
\]
\end{lem}
\begin{proof}
By Jensen's inequality the group's observation density is at least
$m e^{-v/2}\phi(y)\ge\lambda e^L\phi(y)$. Use this lower bound
in \eqref{eq:parallel}, keeping the group's fitted estimator $g$.
Jensen's inequality then gives the lower bound
$\mathcal B(t,L)(1-\E g(y)/t)^2$ under the normalized overlap weight
in \eqref{eq:pair-support}. With $u=t(y-t/2)-L$,
\[
 \mathcal B(t,L)=t e^{L/2-t^2/8}\int K(u)\phi((u+L)/t)\,du .
\]
Pairing opposite $u$ gives $\E e^{Ru/t}\le1$ since $|Rt-L|\le L$.
Also $\Pr(y<0)\le\bar\Phi(t/2)$. Indeed, at $L=0$ the factor
$K$ reduces both tails about $t/2$, and log concavity of $K$
gives an increasing likelihood ratio in $y$ as $L$ increases.
Since $g(y)\le g(y_+)$, apply \eqref{eq:posterior-shift} at $y_+$
and use $e^{Ry_+}\le e^{Ry}+\ind_{\{y<0\}}$ to bound $\E g(y)$.
\end{proof}

\paragraph{The mass of the last group.}
Let $z$ be the last mean, $Q=z+r$ the final switch and
$m(c)=\bar G(z-c)-\bar G(Q)$ the mass of the group $[z-c,Q]$.
Center its action measure $\mu_{\mathrm{end}}$ at $z$ and write
$t=f(X)-z$ on the discarded half-line $I_+=(Q,\infty)$.
A larger $h$ strengthens the bound in Corollary~\ref{cor:stop}
but requires more mass in Lemma~\ref{lem:binary-end}. We quantify
the loss when $m(c)$ is too small for the desired action threshold $H$.

Let $L(h)$ be the required log ratio on $[h_0,H]$, with
$\inf L'>0$. For $v_{\max}\ge v$ and $M,\lambda>0$ suppose
\begin{equation}\label{eq:mass-stop}
 M\ge\lambda e^{L(H)+v_{\max}/2}
 \quad\text{and}\quad m(c)\ge\lambda e^{L(h_0)+v_{\max}/2}.
\end{equation}
Choose the largest $h\in[h_0,H]$ with
$L(h)+v_{\max}/2\le\log(m(c)/\lambda)$.
Section~\extref{sup:terminal} takes $M=m(3.18)$, checks
\eqref{eq:mass-stop} and the weight constraints, and applies
Lemma~\ref{lem:binary-end} to prove, with $A=\alpha_{\mathrm{stop}}$,
\begin{equation}\label{eq:binary-support}
 B(\mu_{\mathrm{end}},\lambda\delta_t)/\lambda\ge p+A(h-t).
\end{equation}
Here $p$ is the risk bound in Corollary~\ref{cor:stop}.
For $z<17$ we use \eqref{eq:failed-step} when the risk is below
$p=0.17$. For $z\ge17$ we take $p=0$.

If $h<H$, the mass constraint holds with equality, so
$(H-h)\inf L'\le\log(M/m(c))\le(M-m(c))/\sqrt{M m(c)}$
by $s\le\sinh s$ for $s\ge0$. Let $I$ denote the lower bound
from Section~\extref{sup:terminal} on the integral in
\eqref{eq:stop} at action threshold $H$. Keeping the weight $w$ fixed,
lowering the action threshold costs at most $A\lambda(H-h)$ because
$\int_{I_+}w\,dG\le A\lambda$. Thus
\begin{equation}\label{eq:ray-credit}
 J_g(P_{I_+})+R_+\ge I-h_{\mathrm{end}},
 \quad h_{\mathrm{end}}:=\frac{A\lambda[M-m(c)]_+}{(\inf L')\sqrt{M m(c)}} .
\end{equation}
The same section gives
$h_{\mathrm{end}}\le0.014[\bar G(z-3.18)-\bar G(z-c)]_+$.
This is the amount we must allow for at the preceding switch.
Reflection gives the left tail bound with $R_-$.

\paragraph{The cost of stopping.}
At the final switch we can now separate the dependence on
$p=z-c$ from that on $Q$. Only here do we change the lower
limit of the correction integral in \eqref{eq:side-cost} from
$p$ to $\ell(z)$. Section~\extref{sup:terminal} proves
$\int_p^{\ell(z)}\delta_{z,\varnothing}\,dG+a_1D_{-z}(-p)
\ge-\varepsilon_{z,\varnothing}$. Including the term
$-J_0\bar G(Q)$ in \eqref{eq:local-total}, the contribution from
the retained interval at this end is at least $U=U(r)$, where
\[
 U(r)=\varphi(z)+\int_{r(z)}^Q F_z\,dG+\int_{\ell(z)}^Q\delta_{z,\varnothing}\,dG
 -(a_0+a_1)D_z(Q)-\varepsilon_{z,\varnothing}-J_0\bar G(Q).
\]
Adding the bound on $J_g(P_{I_+})+R_+$ in \eqref{eq:ray-credit}
gives at least $U+I-h_{\mathrm{end}}$ at this end.
For fixed $z$ we bound $U+I$ at the reference switch $Q=r(z)$
and estimate how far it can fall as $Q$ moves. We give the
argument for several switches since we will also need it for
the three switches bounding two adjacent groups.

\paragraph{A variational bound for moving switches.}\label{sec:variational}
We replace the cost by a lower bound with known curvature.
Its minimum controls the possible decrease from a reference
point, and the remainder measures the cost of deviating from the
predicted switches. Let $F,\Psi$ be differentiable on a convex set in a real
Hilbert space, with $\Psi$ convex. At a reference point $u_0$ put
\[
 D_\Psi(u,w)=\Psi(u)-\Psi(w)-\langle\nabla\Psi(w),u-w\rangle,\quad
 L(u)=\langle\nabla F(u_0),u-u_0\rangle+D_\Psi(u,u_0).
\]

\begin{thm}[Variational comparison]\label{thm:continuous-switch}
Suppose $F-\Psi$ is convex and $h$ minimizes $L$ on the set. Then
\begin{equation}\label{eq:comparison-remainder}
 F(u)\ge F(u_0)+L(h)+D_\Psi(u,h).
\end{equation}
For a comparison using quadratic forms, let bars denote averages
with common weights $\alpha_i\ge0$ summing to one. For $D>0$ and a
vector $v$, suppose
\[
 F(u_0)/D\ge v^\top\bar M v\quad\text{and}\quad
 -L(h)/D\le v^\top\bar B^\top\bar Q^{-1}\bar Bv ,
\]
where the $M_i$ are symmetric and $Q_i\succ0$. Then
\[
 F(u)\ge D\sum_i \alpha_i v^\top (M_i-B_i^\top Q_i^{-1}B_i)v
       +D_\Psi(u,h).
\]
\end{thm}
\begin{proof}
The tangent to $F-\Psi$ at $u_0$ gives $F(u)\ge F(u_0)+L(u)$.
By first-order optimality,
$L(u)-L(h)=D_\Psi(u,h)+\langle\nabla L(h),u-h\rangle\ge D_\Psi(u,h)$.
For the averaging step put $r_i=Q_i^{-1}B_i v$ and
$r=\bar Q^{-1}\bar Bv$. The difference between the average penalty
and the penalty of the averages is
$\sum_i \alpha_i(r_i-r)^\top Q_i(r_i-r)\ge0$.
\end{proof}

Two comparisons can predict different values for the same action
or switch. To combine predictions $h_i$ with weights $\lambda_i>0$,
put $\Lambda=\sum_i\lambda_i$ and, when possible, choose $\bar h$
with $\Lambda\nabla\Psi(\bar h)=\sum_i\lambda_i\nabla\Psi(h_i)$.
Expanding the definition of $D_\Psi$ gives
\begin{equation}\label{eq:common-prediction}
 \sum_i\lambda_i D_\Psi(u,h_i)=
 \Lambda D_\Psi(u,\bar h)+\sum_i\lambda_i D_\Psi(\bar h,h_i).
\end{equation}
For actions we take $\Psi=\|\cdot\|^2$ and recover the variance
identity. For a switch at state $c$ we work in the mass coordinate
$u=G(c)$ and take $\Psi'=G^{-1}$. The predictions then average
in state coordinates.

\begin{lem}[Cost under switch displacement]\label{lem:cut-motion}
Let the switch locations $c_j$ vary in closed intervals and put
$u_j=G(c_j)$, where $G$ has continuous density $\gamma>0$.
Suppose $\nabla_u^2 J\succeq\operatorname{diag}(\lambda_j/\gamma(c_j))$
on the resulting box, with $\lambda_j>0$. In dimension one it
suffices that $J$ be $C^1$ and piecewise $C^2$ with this bound
on each piece. Choose reference switches $c_j^*$ in their allowed intervals and put
$\tau=\nabla_u J(G(c^*))$. Obtain the predicted switch $h_j$ by
projecting $c_j^*-\tau_j/\lambda_j$ onto its allowed interval. Then
\[
 J(G(c))\ge J(G(c^*))-\sum_j\frac{C_j\tau_j^2}{2\lambda_j}
       +\sum_j\lambda_j D_G(c_j,h_j),\quad
 D_G(c,h)=\int_h^c(x-h)\,dG(x),
\]
where $C_j\ge0$ bounds the average density on every interval of positive
length from $c_j^*$ to a point on the segment from $c_j^*$ to $h_j$.
If $h_j=c_j^*$, we may take $C_j=0$.
\end{lem}
\begin{proof}
In Theorem~\ref{thm:continuous-switch} use
$\Psi(u)=\sum_j\lambda_j\int^{u_j}G^{-1}(t)\,dt$.
Then $\partial_j L=\tau_j+\lambda_j(c_j-c_j^*)$, so $G(h)$ minimizes
$L$, and $D_\Psi(G(c),G(h))=\sum_j\lambda_j D_G(c_j,h_j)$.
If $h_j=c_j^*$, the decrease in this coordinate is zero.
Otherwise $\gamma>0$ implies $C_j>0$. The decrease per unit mass
at distance $t$ toward $h_j$ is at most $(|\tau_j|-\lambda_j t)_+$,
so \eqref{eq:initial-intervals} bounds the total decrease by
$C_j \tau_j^2/(2\lambda_j)$.
\end{proof}

For log-concave $\gamma$ we can use the direction of motion to
sharpen the loss estimate. In one coordinate take a supporting
slope $b$ of $\log\gamma$ at $c^*$. At fraction $t$ of the unprojected step $-\tau/\lambda$ the
density is at most $\gamma(c^*)e^{tu}$ with $u=-b\tau/\lambda$.
Projection shortens the step, so for $u<3$ the loss is bounded by
\begin{equation}\label{eq:signed-switch-debit}
 \frac{\gamma(c^*)\tau^2}{\lambda}\int_0^1(1-t)e^{tu}\,dt
 \le \frac{\gamma(c^*)\tau^2}{2(\lambda+b\tau/3)} .
\end{equation}
Indeed $3+2u+u^2/2-(3-u)e^u$ vanishes through order two at zero
and has third derivative $ue^u$, so it is nonnegative on the real line.
For $X\sim N(0,25)$ take $b=-c^*/25$.

\paragraph{Comparison at the reference switch.}
For two consecutive reference groups of masses $m,n$ and spacing
$d$, set $L=\log(m/n)$ and $\rho=L/d$.
By reflection the two constant terms from Section~\ref{sec:risk-coefficients}
sum after weighting to $mC\E_1\theta_2+ne^L C\E_1\theta_1=mdC$, the estimation
cost for the two atoms. To bound this quantity we use
\begin{equation}\label{eq:tail-overlap}
 C\le\pi\phi(d/2)e^{-L/2-\min(1,\rho^2)/2}\chi(d,\rho),\quad
 \chi(d,\rho)=\frac{4+\exp[-5\pi^2(1-\rho^2)_+/(2d^2)]}{5}.
\end{equation}
For $|\rho|\le1$ pair opposite $t$ under $K/\pi$ and bound
$\cosh(\rho t/d)$ by $e^{\rho^2t^2/(2d^2)}$. With
$b=(1-\rho^2)/(2d^2)$ this leaves $\E e^{-bt^2}\le\chi$.
Indeed Jensen under the law weighted by $t^2$ gives
$\E[t^2e^{-ut^2}]\ge\pi^2e^{-5\pi^2u}$ by the moments
$\pi^2,5\pi^4$ in Section~\ref{sec:even-kernel}. Integrate from
$0$ to $b$. For $|\rho|>1$ use $I_1^K$ at $|\rho|=1$, since the
convolution of even decreasing functions decreases on the positive
ray by integration over centered intervals.

\begin{lem}[Cost of a reference continuation]\label{lem:reference-continuation}
For a final mean $z>0$ put $z_i=N^i(z)$ for $0\le i\le3$.
Write $q=r(z)$, $s=r(z_1)$ and $d_2=z_2-z_1$.
Let $m_j^+(s)=\int_s^\infty(x-s)^j\,dG$. The two-atom
costs and the endpoint error are respectively
$B_i=M(z_i)\widehat A(z_i)+M(z_{i+1})\widehat A(-z_{i+1})$
for $0\le i\le2$ and
$E=\varepsilon_{z,\varnothing}-\int_{I_z}\delta_{z,\varnothing}\,dG
-M(z)\widehat A(z)$.
For $i=1,2$ suppose the cubic term in the nominal cost on
$I_{z_i}$ has nonpositive mean on the side facing $z_{i-1}$
and mean at most $\zeta\,\E_{I_{z_i}}\widetilde v^2$ on the side
facing $z_{i+1}$, with $0\le\zeta\le D(z_i)$. Suppose also that
$r(z_2)\ge(z_2+z_3)/2$. At $Q=q$, even if we replace the quadratic
correction in $T_3(z_3)$ by any nonpositive integral, we have
\begin{align*}
 -U(R(z))\le{}&a\int_q^\infty(x-z_1)^2\,dG+\sum_{i=0}^2 B_i
 +J_0\bar G(r(z_3))+E\\
 &-2ad_2[m_1^+(s)+(R(z_1)-d_2/2)\bar G(s)]
 -(D(z_1)-\zeta)\int_{I_{z_1}}\widetilde v^2\,dG .
\end{align*}
\end{lem}
\begin{proof}
Substituting $\varphi(z)=-H_{z_1}-H_{z_2}-T_3(z_3)$ at $Q=q$ gives the
constants $\sum_{i=0}^2 B_i+E$ and cancels the constant $J_0$ through $r(z_3)$.
In each of the first two reference groups,
$\E\widetilde v=0$ and $\E\widetilde v^2=u$. Thus the linear terms
average to zero and each side contributes
$\eta_i u^2-2\eta_i u\E\widetilde v^2=-\eta_i u^2$.
The term $-D\widetilde v^2$ covers the cubic bound. Retain its
remainder on $I_{z_1}$ and drop the nonpositive correction in $T_3$.

For $x\ge s$ switching from $z_1$ to $z_2$ saves
$2ad_2(x-s+R(z_1)-d_2/2)$. Switching again to $z_3$ beyond $r(z_2)$
can only save more by the midpoint condition. Extend the nonnegative
control cost with $z_2$ to infinity.
\end{proof}

Returning to the actual last switch, we obtain the uniform bound
\begin{equation}\label{eq:bellman-terminal}
 U+I\ge-1.46\times10^{-6}.
\end{equation}
Section~\extref{sup:nominal} gives the midpoint condition.
In Lemma~\ref{lem:tilted-tail}, differentiating the tilted
variance gives $-1/25$ times the third central moment. Thus the
moment is nonnegative on the right and nonpositive after reflection.
Section~\extref{sup:terminal} checks the incoming cubic coefficient
and the outgoing bound with $\zeta=0.012$. It applies
Lemma~\ref{lem:reference-continuation} at $Q=r(z)$ and controls
the loss from moving $Q$ by Lemma~\ref{lem:cut-motion} or
one-sided derivative bounds. By \eqref{eq:ray-credit} only
$h_{\mathrm{end}}$ remains for the last pair to cover.

\subsection{Three switches and two group means}\label{sec:three-cuts}

Fix two consecutive mean actions $z,z'=z+d$ in outward order.
Moving either outer switch changes a group mass and hence the cost
at the shared switch $q$. We bound the curvature in the coordinates
$u=(G(p),G(q),G(s))$ so that Lemma~\ref{lem:cut-motion} reduces
the comparison to the cost and gradient at one reference triple.

By Proposition~\ref{prop:retain} and Corollary~\ref{cor:retained-spacing},
$-3.75\le z\le17$, $5.80\le d\le8.26$ and $z<12$ if $d\le6.40$.
For fixed $z,d$, the switches $c=(p,q,s)$ lie in the box
\[
 z-p\in[1.90,4.40],\quad s-z'\in[2.16,4.81],\quad
 |q-z-d/2|\le0.60,\quad q-z,z'-q\in[1.90,4.81]
\]
with $-0.96\le q\le21.81$. The masses are $m=u_2-u_1$ and
$n=u_3-u_2$. Throughout this box, \exteqref{eq:physical-odds}
gives $-0.64<L=\log(m/n)<6.75$ and $L<4.5$ if $d\le6.40$.
These are the bounds needed in Section~\ref{sec:risk-coefficients}.

Orient both groups toward $q$, writing
\[
 (\zeta_i,p_i,q_i,m_i,L_i)=
 \begin{cases}
 (z,p,q,m,L),&i=1,\\
 (-z',-s,-q,n,-L),&i=2 .
 \end{cases}
\]
Let $J_i$ be the contribution of group $i$ at $q$ from
\eqref{eq:side-cost}, using $w-\widehat w$ on
$[p_i,q_i]$ with $\Gamma_i=(1+e^{-L_i})/800$ in place of
$\beta_{4,i}$. This choice suffices for $d>6.40$. For $d\le6.40$
we allow for the larger fourth-order coefficient
in Section~\ref{sec:risk-coefficients}. Since
$m_i(1+e^{-L_i})=m+n$, the pair contributes at least
$J_1+J_2-\varepsilon$, where bars denote conditional group averages and
\[
 \varepsilon=2(0.008-1/800)\ind_{\{d\le6.40\}}(m+n)
                   \sum_i\overline{\widetilde v_i^4}.
\]

If the outer group is last, then $z'\ge7.30$ and its left endpoint
is $q$. By \eqref{eq:ray-credit} the possible loss is at most
$\Theta[G(q)-G(z'-3.18)]_+$ with $\Theta=0.014$.
To cover this loss as well as $\varepsilon$, we prove
\begin{equation}\label{eq:edges-bound}
 \widetilde J_\theta=J_1+J_2-\theta[G(q)-G(z'-3.18)]\ge\varepsilon,
 \quad 0\le\theta\le\Theta\ind_{\{z'\ge7.30\}} .
\end{equation}
Taking $\theta=\Theta$ when the loss is positive and zero
otherwise gives the required bound.

\paragraph{Curvature in mass coordinates.}
Holding $L$ fixed separates the three endpoints in
\eqref{eq:side-cost}, so the Hessian in $u$ is diagonal.
Allowing $L$ to vary couples the endpoints through just one
scalar. Indeed, for any positive affine $m,n$, put $h=\nabla L$
and $b=\tfrac12\nabla\log(mn)$. Then
$\nabla^2L=-hb^\top-bh^\top$, so the chain rule gives
\[
 \nabla^2[F(u,L(u))]=F_{uu}+hw^\top+wh^\top,
 \quad w=F_{uL}+\tfrac12 F_{LL}h-F_L b .
\]
For $\widetilde J_\theta$ we have
$h=(-1/m,1/m+1/n,-1/n)^\top$. Denote the diagonal matrix
$F_{uu}$ at fixed $L$ by $D_{\mathrm{fix}}$.

The constant risk terms give the estimation cost $B$ of the two
atoms. Let $\omega_1=m\phi(y)$ and $\omega_2=n\phi(y-d)$, so
$B=d^2\int\omega_1\omega_2/(\omega_1+\omega_2)\,dy=\sum_i m_i A(d,L_i)$.
Differentiating under Gaussian domination gives
\[
 \partial_{m_i}B=A(d,L_i),\quad
 \nabla_u^2 B=-\kappa hh^\top,\quad
 \kappa=2d^2\int\frac{\omega_1^2\omega_2^2}{(\omega_1+\omega_2)^3}\,dy,
 \quad K_i=-A_{L_i}=\kappa/m_i .
\]
The remaining dependence on $L$ comes from the terms $S_i$ of
Section~\ref{sec:at-mean} on the two sides of the shared switch.

\begin{lem}[Rank-two correction for moving switches]\label{lem:rank-two}
Suppose the log ratio enters only through $B$ and integrals of
smooth functions $S_i(x,L_i)$ over the oriented groups.
Differentiate in each group's own $L_i$ and put
$e_i=S_{i,L}/K_i$, $\rho_i=(S_{i,LL}+S_{i,L})/K_i$ and
$\tilde e_i=e_i-\bar e_i$. Then
$\nabla_u^2\widetilde J_\theta=D_{\mathrm{fix}}-\kappa(ht^\top+th^\top)$,
where
\[
 t_j=h_j u_j^*,\quad u_j^*=(1-\bar \rho_1-\bar \rho_2)/2-r_{*,j},\quad
 r_*=\left(\tilde e_1(p),\frac{\tilde e_1(q)+e^L \tilde e_2(-q)}{1+e^L},\tilde e_2(-s)\right).
\]
\end{lem}
\begin{proof}
Along a line in $u$, let $E_i$ differentiate an integral through
its endpoints alone. Thus $E_1(P)=P(q)\dot u_2-P(p)\dot u_1$ and
$E_2(P)=P(-s)\dot u_3-P(-q)\dot u_2$.
The terms in its second derivative from varying $L_i$ are
\[
 2\dot L_i E_i(S_{i,L})+m_i(\bar S_{i,LL}\dot L^2+\bar S_{i,L}\ddot L_i)
 =\kappa\bar \rho_i\dot L^2+2K_i\dot L_i E_i(\tilde e_i).
\]
Indeed, $E_i(1)=\dot m_i$ and
$2\dot m_i\dot L_i/m_i+\ddot L_i=\dot L^2$. Summing over the
groups and adding $-\kappa\dot L^2$ from $B$ gives the formula.
\end{proof}

\paragraph{Uniform curvature.}
Write $D_{\mathrm{fix}}=\operatorname{diag}(D_j^{\mathrm{fix}}/\gamma(c_j))$.
To apply Lemma~\ref{lem:cut-motion} with
$\Lambda=(0.015,0.04,0.015)$, we must show that the diagonal
with entries $D_j/\gamma(c_j)$, where $D_j=D_j^{\mathrm{fix}}-\Lambda_j$,
dominates the rank-two term in Lemma~\ref{lem:rank-two}.

For $\xi>0$ put $w=\xi h+t/(2\xi)$. Subtracting
$ht^\top+th^\top$ from $ww^\top$ gives the outer product of
$\xi h-t/(2\xi)$ with itself. This bound is sharp for the largest
eigenvalue, since
$\inf_{\xi>0}\|w\|^2=h^\top t+\|h\|\|t\|=\lambda_{\max}(ht^\top+th^\top)$
by restriction to the span of $h,t$ and its orthogonal complement.
The identity also holds after rescaling both vectors by the inverse
square root of the remaining diagonal. In our case one choice
$\xi=5/8$ suffices throughout the box. The scalar bounds
\begin{equation}\label{eq:cut-loss}
 D_j>0\quad\text{and}\quad \kappa\sum_j\gamma(c_j)w_j^2/D_j\le0.99
\end{equation}
give $\nabla_u^2\widetilde J_\theta\succeq\operatorname{diag}
((\Lambda_j+0.01D_j)/\gamma(c_j))$ by weighted Cauchy--Schwarz.
Section~\extref{sup:curvature} checks \eqref{eq:cut-loss} in six
ranges of $d,L$ using the following expressions for the derivatives
in $e_i,\rho_i$.

In each orientation put $L=L_i$ and $a_d=d/2$. Use the
averages of Section~\ref{sec:risk-coefficients} and put
$R=I_1^K/I_3^K$ here. Since $r(1-r)=K(t)^2$,
$K_i=-A_L=2dS_0I_3^K$. For $j=2,3$,
\[
 -\frac{j!c_{j,L}}{K_i}=\langle H_j\rangle_3-\frac{jR}{d^2}\langle H_j\rangle_1,\quad
 -\frac{c_{j,L}+c_{j,LL}}{K_i}=\frac{\langle P_j\rangle_3}d .
\]
For the first equality differentiate
$j!c_j=\int\phi(d^2r^2H_j-2dj rH_{j-1})$ and integrate
$\int\phi r'H_{j-1}=\int\phi rH_j$ by parts. For the second use
\eqref{eq:price-heat} and $r_L+r_{LL}=-2r^2(1-r)$.
Thus for $|L|\le d$, with $M(d,L)=\frac{\pi d}4\phi(a_d+L/d)$,
\[
 (1-1/d^2)M(d,L)\le K_i\le M(d,L)\quad\text{and}\quad
 8/\sqrt{1+10/d^2}\le R=I_1^K/I_3^K\le8 .
\]

\paragraph{Reference switches.}
When $d\ne\Delta(z)$ the reference intervals do not meet at a
common endpoint. Keep $p^*=\ell(z)$ and $s^*=r(z')$, and start at
$q_0=(r(z)+\ell(z'))/2$. To compute $\tau(c)=\nabla_u\widetilde J_0(G(c))$,
add
$h(\int S_{1,L}\,dG-\int S_{2,L}\,dG)$ to the gradient at fixed
$L$, integrating over the oriented groups. The extra terms from
differentiating the two atomic coefficients cancel since
$m_iK_i=\kappa$. Section~\extref{sup:pairs} takes
$q^*=q_0-\tfrac94(P-\theta)$ with $P$ approximating $\tau_2(p^*,q_0,s^*)$.
Recomputing the gradient at $c^*=(p^*,q^*,s^*)$ removes any need
to bound the error in $P$. The last term of \eqref{eq:edges-bound} is
affine in $u$, giving $\tau^\theta=\tau(c^*)-(0,\theta,0)$.

Let $D=\gamma(z+d/2)$ be the density at the midpoint of the
means and $\delta=d-\Delta(z)$ the spacing error. With $h_j$
the predicted switches from Lemma~\ref{lem:cut-motion}, we have
$\widetilde J_\theta\ge D\mathcal L_\theta+\sum_j\Lambda_j D_G(c_j,h_j)$,
where
\[
 \mathcal L_\theta=\frac1D\left[\widetilde J_\theta(G(c^*))-
 \sum_{j=1}^2\frac{\gamma(c_j^*)(\tau^\theta_j)^2}
 {2(\Lambda_j-c_j^*\tau^\theta_j/75)}
 -\frac{\gamma(z'+2.16)(\tau^\theta_3)^2}{2\Lambda_3}\right].
\]
Here we used \eqref{eq:signed-switch-debit} at $p,q$ and
$\gamma(s)\le\gamma(z'+2.16)$. The next lemma controls all spacings
from an expansion at $\Delta(z)$ without assuming convexity in $d$.

\begin{lem}[Positivity from a cubic lower bound]\label{lem:cubic-minorant}
For $h\in[-L_-,L_+]$, $L_\pm>0$, suppose
\[
 F(h)\ge b_0+b_1h+b_2h^2+h^3Q(h),\quad |Q(h)-q_0|\le r .
\]
For $s=\pm1$ put $U_s=b_0+sb_1L_s$, $W_s=U_s+b_2L_s^2$.
Then $F>0$ if $b_0>0$ and, for both signs,
\begin{equation}\label{eq:pair-matrix}
 4b_0W_s>U_s^2\quad\text{and}\quad W_s+L_s^3(sq_0-r)>0 .
\end{equation}
\end{lem}
\begin{proof}
At $h=sL_s t$, $0\le t\le1$, the lower bound equals
\[
 (1-t)(b_0+U_st+W_st^2)+t^3\big[W_s+sL_s^3Q(h)\big].
\]
The quadratic is positive by its discriminant and the bracket is
positive by the endpoint inequality.
\end{proof}

\begin{lem}[Comparison of neighboring groups, computer-assisted]\label{lem:pair-test}
Let $-3.75\le z\le17$ and $5.80\le d\le8.26$, with the stronger
spacing bound of Corollary~\ref{cor:retained-spacing} for
$z\ge10$. Take $\theta=0$ for
$-3.75\le z\le0$ and $\theta\in\{0,\Theta\}$ for $0\le z\le17$.
At zero use the corresponding one-sided limit of $\varphi$ on each
interval. The reference switches can be chosen in the allowed
box with positive denominators in $\mathcal L_\theta$ so that,
for $u=z/17$,
\[
 \mathcal L_\theta>\lambda+\omega\delta^2,\quad
 \lambda=15\times10^{-6}(1-u^4),\quad
 \omega=0.068+0.026(1-u^2)^3 .
\]
\end{lem}
\begin{proof}
Use the expansion in Section~\ref{sec:even-kernel} to bound
$\mathcal L_\theta-\lambda-\omega\delta^2$ about $d=\Delta(z)$.
Section~\extref{sup:pairs} verifies positivity of the constant
term and both inequalities in \eqref{eq:pair-matrix} on each
side of this spacing. It also checks the switch locations and
the denominators. Lemma~\ref{lem:cubic-minorant} gives the claim.
\end{proof}

\paragraph{The last group and short spacings.}
For $z>0$, the estimates at $\theta=0,\Theta$ suffice because
$\widetilde J_\theta$ is affine in $\theta$ at the actual switches.
For $z\le0$ we use only $\theta=0$. If the last group incurs a
positive loss in this case, then $q>z'-3.18$ and
$d=z'-z\ge z'\ge7.30$. Section~\extref{sup:gain} then shows that
$D\omega\delta^2$ covers $\Theta[G(q)-G(z'-3.18)]$ and leaves at
least $0.09D\delta^2$. At $z=0$ this argument works for both
one-sided limits of $\varphi$, so we can average the two bounds.
For the remaining error at short spacings,
Section~\extref{sup:pairs} proves
\begin{equation}\label{eq:short-spacing-cost}
 0.068D\delta^2>\varepsilon+15.231\times10^{-6}
 \quad(d\le6.4).
\end{equation}
Since $\omega\ge0.068$, this proves \eqref{eq:edges-bound}. The
extra $15.231\times10^{-6}$ will exclude such short spacings at a
minimizer.

The potential can also be chosen smooth. Both one-sided formulas
give strict bounds at zero, including the allowance for the last
group. By compactness these bounds persist in a neighborhood of
zero. Only the starting mean can lie there since $z'\ge2.05$ and
the final mean is at least $7.30$. Choose a smooth increasing
cutoff $\chi$ from zero to one in this neighborhood with
$\chi(-z)=1-\chi(z)$. By linearity,
$\chi \varphi_0+(1-\chi)\varphi_0^*$ preserves both \eqref{eq:site-certificate}
and the bounds.

\subsection{Uniform spacing and stability at a minimizer}\label{sec:stability}

The preliminary lower bound in Section~\ref{sec:final} drops a
nonnegative term for every adjacent pair. Restoring even one such
term rules out short spacings. We then use the constant terms from
three consecutive pairs to improve the lower bound, keeping the
quadratic terms to control deviations from the predicted actions,
spacings and switches.

On each group of the retained interval $I$, use the two coefficients
$\tau_i$ and $\ell_i$ of Section~\ref{sec:at-mean} in the group's
original coordinates, with the actual means and masses.
Combining the two squares gives the piecewise quadratic predictor
\[
 \widehat f=z+\widetilde v-\frac{\tau_1+\tau_2}{2(\ell_1+\ell_2)} .
\]
For each adjacent pair $e$ write $c_e=(p,q,s)$ in outward
coordinates. Use $\theta=0$ except at a last pair with $z>0$
and $q>z'-3.18$, where $\theta=\Theta$. Let $h_{ej}$ be the
predictions of Lemma~\ref{lem:cut-motion} for $\widetilde J_\theta$
with $\Lambda=(0.015,0.04,0.015)$ and the reference switches of
Lemma~\ref{lem:pair-test}. At $z=0$ average the two one-sided
predictions in state coordinates by \eqref{eq:common-prediction}.

\begin{thm}[Spacing and stability, computer-assisted]\label{thm:spacing-surplus}
At every minimizer, successive mean actions retained by
Proposition~\ref{prop:retain} have spacings $d>6.4$. The two
spacings adjacent to the group selected in
Corollary~\ref{cor:middle-centers} are below $6.70$.
On each side where this group's mean in outward coordinates is
nonpositive, the first spacing lies in $(6.46,6.59)$. If the mean
is zero, this holds on both sides. Moreover,
\begin{equation}\label{eq:joint-stability}
 \begin{aligned}
 J_*-0.1669091\ \ge\ &0.65\int_I(f-\widehat f)^2\,dG\\
 &+\sum_e\left\{0.068\gamma(z+d/2)(d-\Delta(z))^2
    +\sum_{j=1}^3\Lambda_j D_G(c_{ej},h_{ej})\right\},
 \end{aligned}
\end{equation}
where $e$ ranges over all retained pairs and $z,d$ are the starting
mean and spacing of that pair.
\end{thm}
\begin{proof}
Every group has at least one retained neighbor, so
$\ell_1+\ell_2\ge0.40+0.25$ by Section~\extref{sup:nominal}.
Applying \eqref{eq:common-prediction} to the two squares in
Section~\ref{sec:at-mean} gives at least $0.65(f-\widehat f)^2$.
Let $E_{\mathrm{stab}}$ denote the integral with this coefficient and
all the switch terms in \eqref{eq:joint-stability}. Restoring
the terms dropped in the preliminary bound $B=0.16690708$ gives
\[
 J_*\ge B+E_{\mathrm{stab}}+\sum_e
 [D_e(\lambda_e+\omega_e\delta_e^2)-\varepsilon_e] .
\]
Here $D_e=\gamma(z+d/2)$, $\delta_e=d-\Delta(z)$ and
$\varepsilon_e$ is the fourth-order error in
\eqref{eq:edges-bound}. Take $\lambda_e=\lambda$ from
Lemma~\ref{lem:pair-test}. After allowing for the last group
we may take $\omega_e=\omega$ for $z>0$ and $\omega_e=0.09$ otherwise.
Each bracket is nonnegative, while the feasible policy gives
$J_*-B<15.231\times10^{-6}$. By \eqref{eq:short-spacing-cost}
a single spacing $d\le6.4$ would exceed this difference. Thus
all spacings exceed $6.4$ and all $\varepsilon_e$ vanish.

Write $-b,b$ for the two outward starting means, $0\le b\le3.75$.
Both coefficients $\omega_e$ are at least $0.09$.
Section~\extref{sup:gain} compares the two quadratic penalties
with $15.231\times10^{-6}$ to obtain the stated bounds on the first
spacings. On the side starting at $-b$, let $d_L$ be the first
spacing. The next mean $z_1=d_L-b\in[2.71,6.59]$ must have a
successor since a final mean is at least $7.30$. This gives
three consecutive pairs. On these pairs Section~\extref{sup:gain}
gives $\sum D_e>0.138$ and $\lambda_e>14.66\times10^{-6}$.
Their constant terms therefore contribute more than
$2.02\times10^{-6}$. Adding this to $B$ and using
$\omega_e\ge0.068$ on every pair proves \eqref{eq:joint-stability}.
\end{proof}

In particular $\|f-\widehat f\|_{L^2(I,dG)}<0.00451$ and
$|q-h_{e2}|<0.165$ at either switch of the selected group
(Section~\extref{sup:gain}). We can also express the spacing
bound without choosing an outward direction. The midpoint of
two successive mean actions then determines the reference spacing.

\begin{cor}[Spacing as a function of the midpoint]\label{cor:mid-law}
For any reference radius $R$ as in Section~\ref{sec:terminal-cost},
$d_{\mathrm{ref}}((z+N(z))/2)=\Delta(z)$ defines an even, strictly
convex, $2\kappa_R$-Lipschitz function on $\R$. For our choice of
$R$, let $m_e$ and $d_e$ be the midpoint and spacing of each
successive pair of retained means at a minimizer. Then
\[
 \left(\frac{\sum_e\gamma(m_e)(d_e-d_{\mathrm{ref}}(m_e))^2}
 {\sum_e\gamma(m_e)}\right)^{1/2}<0.040 .
\]
\end{cor}
\begin{proof}
The map $z\mapsto(z+N(z))/2$ increases onto $\R$.
Reflection gives $N(-N(z))=-z$, so $d_{\mathrm{ref}}$ is even.
Since $N''>0$, the derivative $2(N'-1)/(N'+1)$ is strictly
increasing and the formula for $N'$ bounds its modulus by
$2\kappa_R$. For a pair with starting mean $z$ in the outward
orientation, the actual midpoint differs from the reference midpoint
by $(d_e-\Delta(z))/2$. Hence
$|d_e-d_{\mathrm{ref}}(m_e)|\le(1+\kappa_R)|d_e-\Delta(z)|$.
Apply \eqref{eq:joint-stability} and the density sum in
Section~\extref{sup:gain}.
\end{proof}

\section{Perturbation bounds for Gaussian mixtures}\label{app:gaussian}

The comparison in Appendix~\ref{app:branch-costs} starts with an
estimator fitted to the mean actions of two adjacent groups.
How much can the receiver save by refitting to the actual actions
within each group? We bound this saving for any finite number of
groups. For two groups we also show how to compute the risk
coefficients as the distance between the means and the relative
masses vary. Throughout, $Z$ denotes standard Gaussian observation noise.

\subsection{The gain from refitting}\label{sec:refitting}

Let $\mu=\sum_i m_i\delta_{s_i}$ place mass $m_i>0$ at each of
finitely many actions $s_i$. Replace each $s_i$ by $s_i+W_i$,
where $\E W_i=0$ and $|W_i|\le b$. The new action measure is
$\nu=\sum_i m_i\operatorname{Law}(s_i+W_i)$. Write $v_i=\E W_i^2$
and $v=\max_i v_i$. For the original measure put
$\phi_i(y)=\phi(y-s_i)$ and $p(y)=\sum_i m_i\phi_i(y)$.
Given $Y=y$, the posterior probability of mixture component $i$ is
$\pi_i(y)=m_i\phi_i(y)/p(y)$. For a vector $q=(q_i)_i$ of functions of $y$, write
$Tq=\sum_i\pi_i q_i$ for the posterior average and
$\Var_\pi(q)=T(q^2)-(Tq)^2$ for the posterior variance.

The relative change $u=p_\nu/p-1$ in the observation density is
the posterior average of the relative changes in the components.
Indeed, $u=TF$ with
\[
 1+F_i(y)=\frac{\E\phi(y-s_i-W_i)}{\phi_i(y)}
          =\E\exp\{(y-s_i)W_i-W_i^2/2\}.
\]
Jensen's inequality gives $1+F_i\ge e^{-v_i/2}$, so $1+u\ge e^{-v/2}$.
With $\|h\|_p^2=\int h^2p$, \eqref{eq:relative-refit} gives
\[
 \int e_\mu\,d\nu-\mathcal R(\nu)
 =\int\frac{p(u')^2}{1+u}\,dy\le e^{v/2}\|(TF)'\|_p^2 .
\]
Both the functions $F_i$ and their posterior weights $\pi_i$ vary
with $y$. The next lemma lets us bound $\|(TF)'\|_p^2$ in terms
of the individual norms of $F_i$ and $F_i'$.

\begin{lem}[Derivative of a posterior average]\label{lem:posterior-derivative}
Let $D=\max_i s_i-\min_i s_i$ and $c_D=\max(1,D^2/4)$.
For polynomials $q_i$ put $C_i q_i=(y-s_i)q_i-q_i'$ and
$Cq=(C_i q_i)_i$. With $g=g_\mu$,
\begin{equation}\label{eq:posterior-derivative}
\begin{aligned}
 \|(Tq)'\|_p^2
 &=\sum_i m_i\|q_i'\|_{\phi_i}^2+
    \int p\big\{g'\,(Tq)^2+\Var_\pi(q)-\Var_\pi(Cq)\big\}\,dy\\
 &\le\sum_i m_i\big(\|q_i'\|_{\phi_i}^2+c_D\|q_i\|_{\phi_i}^2\big).
\end{aligned}
\end{equation}
\end{lem}
\begin{proof}
Since $(\phi_i q_i)'=-\phi_i C_i q_i$, we have
$(pTq)'=-pT(Cq)$. Substituting $p'/p=g-y$ from
\eqref{eq:score} gives $T(Cq)=(y-g)Tq-(Tq)'$.
Squaring and integrating the cross term by parts gives
\[
 \|T(Cq)\|_p^2=\|(Tq)'\|_p^2+\int p(1-g')(Tq)^2\,dy .
\]
For a single atom this becomes
$\|C_i q_i\|_{\phi_i}^2=\|q_i'\|_{\phi_i}^2+\|q_i\|_{\phi_i}^2$.
Multiply by $m_i$, sum over $i$ and subtract the preceding identity.
For $h=q,Cq$ use
$\sum_i m_i\|h_i\|_{\phi_i}^2-\|Th\|_p^2=\int p\Var_\pi(h)\,dy$
to obtain the equality in \eqref{eq:posterior-derivative}.
By \eqref{eq:score}, $g'$ is the posterior variance of the actions
$s_i$, so $g'\le D^2/4$ and
$g'\,(Tq)^2+\Var_\pi(q)\le c_D T(q^2)$.
\end{proof}

\paragraph{Why the saving is of fourth order.}
With the Hermite polynomials of Section~\ref{sec:cost-refit},
the linear term vanishes because $\E W_i=0$. Thus
\[
 F_i(y)=\sum_{j\ge2}\frac{\E W_i^j}{j!}H_j(y-s_i),
 \quad\text{with}\quad |\E W_i^j|\le v_i b^{j-2}.
\]
For an integer $r\ge2$ let $F_{\ge r}$ consist of the terms of degree at
least $r$ in each $F_i$. The factorial bound ensures convergence
of the series and its derivative in $L^2(\phi_i)$, so
\eqref{eq:posterior-derivative} applies by polynomial approximation.
Using $H_j'=jH_{j-1}$ and $\E[H_j(Z)H_\ell(Z)]=j!\,\mathbf 1_{\{j=\ell\}}$ gives
\[
 \|(TF_{\ge r})'\|_p^2
 \le\sum_i m_i\sum_{j\ge r}\frac{(j+c_D)(\E W_i^j)^2}{j!}
 \le\sum_i m_i v_i^2\sum_{j\ge r}\frac{(j+c_D)b^{2j-4}}{j!}.
\]
Since $v\le b^2$, taking $r=2$ and multiplying by $e^{v/2}$ bounds
the saving by $C(b,D)\sum_i m_i v_i^2$. Here $v_i^2$ is the fourth
power of the standard deviation in group $i$. In Lemma~\ref{lem:refit}
we take $r=5$ to retain the interaction between the two groups
in degrees two through four.

\subsection{Varying the spacing and the log mass ratio}\label{sec:even-kernel}

Let $d>0$ be the distance between the two mean actions and
$m_-,m_+>0$ the masses of the left and right groups. With
$L=\log(m_-/m_+)$ and $K(t)=(2\cosh(t/2))^{-1}$, write
\[
 \mathcal K(d,L)=\E K(dZ-L)=\frac1d\int K(t)\phi\left(\frac{t+L}{d}\right)dt,
 \quad \Omega=e^{-d^2/8-L/2}\mathcal K(d,L).
\]
By \eqref{eq:price-heat} the risk coefficients depend on $\Omega$ and
its derivatives in $L$. For instance, $c_0=d^2(\Omega+\partial_L \Omega)$.
The derivatives $\mathcal K_\ell=(-\partial_L)^\ell\mathcal K$ at one
pair $(d,L)$ determine all the $c_j$ at nearby pairs.

\paragraph{Evaluation at one pair.}
Write $K(t)=e^{-|t|/2}+Q(t)$, where
$Q(t)=-e^{-3|t|/2}/(1+e^{-|t|})$. Integrating the first term
exactly lets us use $|Q(t)|\le e^{-3|t|/2}$ to bound the Taylor remainder.
Put $s=L/d$, $a_+=d/2+s$ and $a_-=d/2-s$. Completing the square
on the positive and negative half-lines gives the contributions
$\bar\Phi(a_+)$ and $e^{-L}\bar\Phi(a_-)$ to $\Omega$, respectively.
To compute the moments of $Q$, first evaluate the transform of $K$.
For $|u|<1/2$ the substitution $r=e^t$ and Euler's beta integral give
\[
 \int e^{ut}K(t)\,dt=\int_0^\infty\frac{r^{u-1/2}}{1+r}\,dr
 =\pi\sec(\pi u).
\]
Thus $K/\pi$ has second and fourth moments $\pi^2$ and $5\pi^4$.
Subtracting the transform of $e^{-|t|/2}$ gives $\int t^{2j}Q(t)\,dt=(2j)!\,q_j$,
where $q_j=[u^{2j}](\pi\sec(\pi u)-1/(1/4-u^2))$ and $[u^j]$ denotes coefficient extraction.

In the integral against $Q$, expand $\phi(s+t/d)$ through degree $2n-1$ in $t$. Since $Q$ is even,
the odd terms integrate to zero. Using $e^{-d^2/8-L/2}\phi(s)=\phi(a_+)$
and writing $m_j=\E|Z|^j$, we obtain for $n\ge1$ and $\ell\ge0$
\begin{align*}
 \Omega&=\bar\Phi(a_+)+e^{-L}\bar\Phi(a_-)+
 \phi(a_+)\sum_{j=0}^{n-1}\frac{q_jH_{2j}(s)}{d^{2j+1}}+
 e^{-d^2/8-L/2}R_n,\\
 |\partial_L^\ell R_n|&\le
 \frac{2\phi(0)m_{2n+\ell}}{(3/2)^{2n+1}d^{2n+\ell+1}} .
\end{align*}
The Fourier integral gives $\sup|\phi^{(j)}|\le\phi(0)m_j$,
so we may differentiate under the integral. For the error bound,
apply Taylor's theorem to $d^{-\ell}\phi^{(\ell)}(s+t/d)$ and use
$\int |t|^{2n}|Q(t)|\,dt\le2(2n)!/(3/2)^{2n+1}$.

\paragraph{Evaluation at nearby pairs.}
Fix $d_0>0,L_0\in\R$ and let
$M_j=d_0^{j+1}\mathcal K_j(d_0,L_0)$ be the scaled derivatives.
Set $c=(L_0-L)/d_0$, $b=d^2/d_0^2-1$ and
$p_j=[t^j]e^{ct+bt^2/2}$. Fourier inversion gives, for $|b|<1$,
\[
 d_0^{\ell+1}\mathcal K_\ell(d,L)=\frac1{2\pi}\iint
 K(t)e^{\mathrm{i}\xi(t+L_0)/d_0-\xi^2/2}
 (-\mathrm{i}\xi)^\ell e^{-\mathrm{i}c\xi-b\xi^2/2}\,dt\,d\xi
 =\sum_{j\ge0}p_jM_{\ell+j}.
\]
The last exponential has the expansion $\sum_{j\ge0}p_j(-\mathrm{i}\xi)^j$.
The sum of absolute values is at most $e^{|c\xi|+|b|\xi^2/2}$,
which is integrable against $|\xi|^\ell e^{-\xi^2/2}$. Taking
$c=b=0$ and using $\int K=\pi$ gives $|M_j|\le\sqrt{\pi/2}\,m_j$.

\paragraph{Tail bounds for the coefficients $p_j$.}
Write $\rho=\|c\|$, $\eta=\|b\|$, using absolute values or the
coefficient norm of Section~\extref{sup:pairs}.
Differentiating the generating function gives
$jp_j=cp_{j-1}+bp_{j-2}$ for $j\ge2$, with $p_0=1,p_1=c$.
For $i\ge2$, integration by parts gives $m_i=(i-1)m_{i-2}$ and
Cauchy--Schwarz gives $m_i^2\le m_{i-1}m_{i+1}=im_{i-1}^2$.
Thus $u_j\le\alpha u_{j-1}+\beta u_{j-2}$ for $j>N\ge1$ in each row below.
\[
\begin{array}{c|cc}
 u_j&\alpha&\beta\\\midrule
 \|p_j\|&\rho/(N+1)&\eta/(N+1)\\
 \|p_j\|m_{\ell+j}& \rho\sqrt{N+1+\ell}/(N+1)&
 \eta\max\{1,(N+\ell)/(N+1)\}.
\end{array}
\]
Summing the recurrence when $\alpha+\beta<1$ gives
\[
 \sum_{j>N}u_j\le\frac{(\alpha+\beta)u_N+\beta u_{N-1}}{1-\alpha-\beta}.
\]
For the error in $d_0^{\ell+1}\mathcal K_\ell$, multiply the weighted
bound by $\sqrt{\pi/2}$. For the moments in Section~\extref{sup:pairs},
divide the unweighted bound by $N+r+2$ since
$\int_0^1t^{j+r}\,dt=1/(j+r+1)$ for $r\ge0$.

\end{document}